\documentclass[11pt]{amsart}
\usepackage[utf8]{inputenc}
\IfFileExists{fourier.sty}{\usepackage{fourier}}{}
\usepackage{graphicx}
\IfFileExists{physics.sty}{\usepackage{physics}}{}
\usepackage{color, amsmath, amssymb}
\IfFileExists{dsfont.sty}{\usepackage{dsfont}}{}
\usepackage{listings}
\usepackage{tikz-cd}
\usetikzlibrary{trees}

\usepackage{amsthm}
\IfFileExists{matlab-prettifier.sty}{\usepackage{matlab-prettifier}}{}
\usepackage{comment}
\usepackage[margin=1in]{geometry}
\usepackage{hyperref}
\hypersetup{
    colorlinks=true,
    linkcolor=blue,
    filecolor=magenta,      
    urlcolor=cyan,
    pdftitle={Dimensions and dimension spectra of multidimensional continued fractions},
    pdfpagemode=UseNone,
    }

\IfFileExists{algorithm.sty}{\usepackage{algorithm}}{}
\IfFileExists{algorithmic.sty}{\usepackage{algorithmic}}{}

\numberwithin{equation}{section}
\newtheorem{theorem}{Theorem}[section]
\newtheorem{lemma}[theorem]{Lemma}
\newtheorem{proposition}[theorem]{Proposition}

\theoremstyle{remark}

\newcommand{\R}{\mathbb R}
\newcommand{\Z}{\mathbb Z}
\newcommand{\N}{\mathbb N}
\newcommand{\e}{\mathbf{e}}
\newcommand{\zero}{\mathbf{0}}
\newcommand{\dimh}{\dim_{\mathcal H}}
\DeclareMathOperator{\Int}{Int}
\newcommand{\DS}{\operatorname{DS}}
\providecommand{\norm}[1]{\left\lVert#1\right\rVert}

\title[Asymptotic dimension and dimension spectrum of continued fractions]
{Asymptotic dimension and dimension spectrum of multidimensional continued fractions}
\author{Vasileios Chousionis}
\address{Department of Mathematics, University of Connecticut}
\email{vasileios.chousionis@uconn.edu}

\author{Dmitriy Leykekhman}
\address{Department of Mathematics, University of Connecticut}
\email{dmitriy.leykekhman@uconn.edu}

\author{Mariusz Urba\'nski}
\address{Department of Mathematics, University of North Texas}
\email{mariusz.urbanski@unt.edu}

\thanks{V.~C.\ was supported by  NSF grant 2247117. V.C. and D.L. were supported by NSF grant 2513639. M.U. was supported by Simons Foundation Collaboration grant 581668.}
\date{\today}
\begin{document}
\begin{abstract}
We study the multidimensional continued-fraction system with digit
alphabet $E_d=\N\times\Z^{d-1}$ and maps
$\phi_e(x)=(x+e)/|x+e|^2$.
Writing $h_d$ for the Hausdorff dimension of its limit set, we
prove that $h_d/d\to1/2$ as $d\to\infty$. We also prove that,
for every integer $d\ge3$, each value in $[0,h_d]$ is the
Hausdorff dimension of a subsystem obtained by restricting the
digit alphabet. The asymptotic result follows from lattice
counts and pressure estimates. The proof of full dimension
spectrum uses an exact derivative identity to compare the
pressures of subsystems under digit replacement. The required
inequalities are established by uniform estimates for $d\ge42$
and finite computations using exact rational arithmetic for
$3\le d\le41$.
\end{abstract}
\maketitle
\raggedbottom
\setcounter{tocdepth}{2}
\tableofcontents

\section{Introduction}\label{sec:introduction}

For a nonempty set $E\subseteq\N$, consider the set
\[
 J_E:=\{[0;a_1,a_2,\ldots]:a_j\in E\text{ for every }j\ge1\},
\]
where $[0;a_1,a_2,\ldots]$ denotes the usual continued-fraction
expansion. This is the limit set generated by the maps
$x\mapsto(a+x)^{-1}$, $a\in E$, on $[0,1]$.
The Hausdorff dimensions of these sets and their dependence on the
allowed digits have been studied extensively; see
\cite{KZ2006,MU1996,MU1999,MU2003} and the references therein.
In this paper we study two related questions for multidimensional
continued fractions: the growth of the Hausdorff dimension with the
ambient dimension, and the dimensions obtained by restricting the
 alphabet.

To describe the systems, let $d\ge3$ be an integer, let $\e_1$
be the first standard basis vector of $\R^d$, and put
\[
 E_d:=\N\times\Z^{d-1},\qquad
 X_d:=\overline B\left(\frac{\e_1}{2},\frac12\right).
\]
The $d$-dimensional continued-fraction system consists of the maps
\[
 \mathcal S_d:=\{\phi_e:X_d\to X_d:e\in E_d\},\qquad
 \phi_e(x):=\frac{x+e}{|x+e|^2},
\]
where $|\cdot|$ denotes the Euclidean norm. Thus each map is inversion
in the unit sphere composed with a lattice translation. The digit
maps are not uniformly contracting, but their compositions in pairs
are uniformly contracting and generate the same limit set. This
allows us to use the theory of infinite conformal iterated function
systems developed by Mauldin and Urba\'nski in \cite{MU1996,MU2003}.
We denote the limit set by $J_d$ and write $h_d:=\dimh J_d$, where $\dimh$ denotes Hausdorff dimension.

Chousionis and Urba\'nski in \cite{CUtopology} performed a comprehensive
topological and geometric study of the closures $\overline J_d$,
including local connectedness, topological dimension, H\"older
parametrizations, and homology. Moreover, in the forthcoming paper \cite{BCLU}, written jointly with Brown,
we develop a rigorous computational method for these continued-fraction
systems. We obtain certified upper and lower bounds for the
Hausdorff dimensions of the full limit sets in dimensions two through
five, improving the rigorous three-dimensional estimates in
\cite{CLUW}.

The numerical estimates in \cite{BCLU} suggest that the ratio $h_d/d$
tends to $1/2$ as $d\to\infty$. Our first theorem confirms this
asymptotic behavior.

\begin{theorem}\label{thm:asymptotic}
Let $h_d$ be the Hausdorff dimension of the limit set $J_d$ of the
continued-fraction system $\mathcal S_d$. Then
\[
 \lim_{d\to\infty}\frac{h_d}{d}=\frac12.
\]
\end{theorem}

We also investigate the dimension spectrum of the system $\mathcal S_d$. Recall that if $\mathcal S=\{\psi_i:X\to X\}_{i\in I}$ is a  family of uniformly contracting maps on a compact set
$X\subseteq\R^m$ the \textit{dimension spectrum of $\mathcal S$} is defined as
\[
 \DS(\mathcal S):=
 \{\dimh J_A:\varnothing\ne A\subseteq I\},
\]
where $J_A$ is the limit set of the subsystem $\mathcal S_A=\{\psi_i:i\in A\}$. For a finite alphabet $\DS(\mathcal S)$ is a finite set. Infinite alphabets
give a much richer collection of possibilities: the spectrum can
be an interval, but it can also have gaps; see \cite{KZ2006,CLU}.
We say that $\mathcal S$ has \emph{full dimension spectrum} if
$\DS(\mathcal S)=[0,\dimh J_I]$.

The study of dimension spectra began with the work of Mauldin and
Urba\'nski \cite{MU1999}. For an infinite conformal IFS satisfying the open set condition, they proved
that the spectrum contains $[0,\theta)$, where $$\theta:=\inf \left\{t \geq 0:\sum_{i\in I}\norm{D\psi_i}_\infty^t <+\infty \right\}.$$
In \cite{CLU},
we proved that the dimension spectrum of any CIFS which satisfies the open set condition is compact. Combined with the earlier result of Mauldin and
Urba\'nski our result adds $\theta$ to the spectrum; namely the closed interval $[0,\theta]$ belongs to the spectrum. 

Kesseb\"ohmer and Zhu \cite{KZ2006} proved that real continued fractions have full dimension spectrum, resolving the
Texan conjecture which was posed independently by Hensley \cite{hentex} and Mauldin-Urbanski \cite{MU1999}. Their result tells us that for $x \in [0,1]$ there is $A_x \subset \N$ such that $x$ is the
Hausdorff dimension of the set of continued fractions with digits
restricted to $A_x$. 
Partly inspired by the work of Kesseb\"ohmer and Zhu, in
\cite{CLU,CLU2020} we introduced a bootstrapping method together
with a rigorous computational approach for studying dimension
spectra. These methods allowed us to prove full spectrum results
for various subsystems of real continued fractions and for complex
continued fractions, and we subsequently applied them to the
infinitely generated Apollonian gasket in \cite{CLUWApollonian}.

In this paper we prove that $\mathcal S_d$ has full dimension spectrum for all $d \geq 3$.
\begin{theorem}[Full spectrum in every dimension]\label{thm:main}
For every integer \(d\ge3\),
\[
 \DS\bigl(\{\phi_e\}_{e\in E_d}\bigr)=[0,h_d].
\]
\end{theorem}

We now discuss the main ideas of the proofs. For
Theorem~\ref{thm:asymptotic}, we first reduce the upper bound
for $h_d$ to an estimate for the one-step partition sum
\[
 Z_1(t,d):=\sum_{e\in E_d}\norm{D\phi_e}_\infty^t.
\]
Using Bowen's formula and some well known facts from thermodynamic formalism,  we see that for all $1/2<\alpha<1$,
\[
 h_d\le\alpha d+\frac{2}{\log2}\log Z_1(\alpha d,d).
\]
Since $h_d\ge d/2$ (this is a well known fact which we also included for the convenience of the reader, see Proposition \ref{prop:threshold}), it suffices to show that
\begin{equation}
\label{eq:introz1od}
\log Z_1(\alpha d,d)=o(d)
\end{equation}
and  let $\alpha\downarrow1/2$.

Proving \eqref{eq:introz1od} crucially depends on effective lattice counts, since
\[
 Z_1(t,d)\asymp_t\sum_{e\in E_d}|e|^{-2t}
 =\sum_{s=1}^\infty s^{-t}\Delta(d,s),
\]
where 
$$\Delta(d,s):=\#\{e\in E_d:|e|^2=s\}.$$
We use Rouse's estimates \cite{rouse2012explicit} for
$\Delta(d,s)$, whose explicit dependence on both $d$ and $s$
makes them particularly useful for our purposes.

Fix a large parameter $\Gamma$ and a sufficiently large cutoff
$S$, independent of $d$, so that every digit $e\in E_d$ with
$s=|e|^2\ge S$ satisfies
\[
 \norm{D\phi_e}_\infty^{\alpha d}
 \le e^{d/\Gamma}s^{-\alpha d}.
\]
We split $\sum_{s\ge1}s^{-\alpha d}\Delta(d,s)$ into the ranges
$s<S$, $S\le s<d/\Gamma$, and $s\ge d/\Gamma$.
In the last range, the decay of $s^{-\alpha d}$ dominates the
growth of $\Delta(d,s)$, and the corresponding sum tends to zero
faster than any fixed exponential in $d$. In the intermediate
range, Rouse's estimate bounds the contribution by
$2e^{d/(2\Gamma)}$ for large $d$. For the finitely many $s<S$,
a recurrence obtained by fixing the last coordinate shows that
$\Delta(d,s)$ grows at most polynomially in $d$.
Combining these estimates and letting $\Gamma\to\infty$
gives \eqref{eq:introz1od}.

For Theorem~\ref{thm:main}, we first note that the interval
$[0,d/2]\subset DS(\mathcal S_d)$. This follows by applying the general spectrum results recalled above in subsystem $\mathcal{S}_d'$ obtained  by removing the digit $\e_1$.
This subsystem is uniformly contracting and has the same
finiteness threshold $d/2$ as $\mathcal S_d$. Therefore, $[0,d/2] \subset 
DS(\mathcal S_d')\subset DS(\mathcal S_d)$.

To obtain the remaining dimensions $d/2<t<h_d$, we combine
ideas of Kesseb\"ohmer and Zhu~\cite{KZ2006} with the alphabet
comparisons from our earlier work in~\cite{CLU}. We enumerate
the digits as $E_d=\{e^{(k)}:k\ge1\}$ in nonincreasing order of
$\norm{D\phi_e}_\infty$. We first reduce the problem to finding
a single finite initial alphabet
$H=\{e^{(1)},\ldots,e^{(m)}\}$ satisfying the following two conditions.
\begin{enumerate}
 \item \label{eq:cond1} $h_H<d/2$.
 \item \label{eq:cond2} For every $k>m$, every $u\in\overline B(\e_1,1)$, and
 every $0<t\le d$,
 \[
  \sum_{j>k}|e^{(j)}+u|^{-2t}
  \ge |e^{(k)}+u|^{-2t}.
 \]
\end{enumerate}
Once these two conditions hold, Proposition~\ref{prop:greedy}
gives, for each $t\in(d/2,h_d)$, an alphabet
$H\subseteq F_t\subseteq E_d$ with $h_{F_t}=t$.

The key new element in the proof of this reduction is a  formula for the
derivative of a word when one digit varies. To be more precise, for fixed finite
words $\omega,\tau$ and $x\in X_d$, Lemma~\ref{lem:context}
gives $\norm{D\phi_{\omega e\tau}(x)}=C|e+u|^{-2}$ where $C>0$ and $u\in X_d+X_d=\overline B(\e_1,1)$
depend only on the surrounding words $\omega,\tau$ and $x$, and are independent of  $e$. 

We now explain why conditions \eqref{eq:cond1} and \eqref{eq:cond2} allow us to
construct a subsystem of any prescribed dimension $d/2<t<h_d$,
as asserted in Proposition~\ref{prop:greedy}. Starting with $H$,
we examine the remaining digits in order and accept a digit
whenever adjoining it keeps the dimension at most $t$.
Finite approximation shows that the alphabet $F$ of all accepted
digits satisfies $h_F\le t$. If $h_F<t$, the pressure estimate forces all sufficiently late
digits to be accepted. Replacing the last rejected digit by
the accepted tail then gives $h_F>t$, a contradiction.
Thus $h_F=t$.

The remaining, and main, part of the work is to verify the two
conditions on $H$. In Proposition~\ref{prop:tail}, we prove that
the replacement inequality in condition~\eqref{eq:cond2} holds
for every digit outside a finite initial segment of our ordering.
The proof bounds the sum over an explicitly chosen finite set
of later digits from below. To bound $h_H$, we seek
a positive continuous function $g$ on $X_d$ for which the transfer
operator of the subsystem satisfies
\[
 \mathcal L_{H,d/2}g\le\kappa g
 \qquad\text{for some }0<\kappa<1.
\]
This implies negative pressure at $d/2$ and hence $h_H<d/2$.
The choice of $g$ is useful because the digit $\e_1$ has derivative
supremum norm one, so simply summing the individual supremum norms
cannot give the required strict inequality.

For $d\ge42$, we take $H$ to be the initial segment supplied by
Proposition~\ref{prop:tail}. Condition~\eqref{eq:cond2} then holds
for every digit outside $H$.
A test function separating $\e_1$ from the other digits then
reduces the bound for $h_H$ to a lattice sum. We count the digits with squared norms between $2$ and $7$
directly and use the theta series to estimate the contribution
from larger squared norms. The combined estimate is strong
enough at $d=42$ and improves as $d$ increases, yielding
$h_H<d/2$ for every $d\ge42$.

For $3\le d\le41$, we choose a smaller initial alphabet $H$
separately in each dimension and a test function for which
inversion simplifies the transfer operator. One of the key ideas in this case is to use sign and permutation symmetries
of lattice shells in order to reduce the required upper bound to an inequality
in two real variables. We verify $\mathcal L_{H,d/2}g\le\kappa g$ by covering the
two-variable domain with rectangles and computing exact rational
bounds on each rectangle, subdividing when necessary.
For the remaining replacement inequalities, we group later
digits by their first coordinate and squared norm and bound
the resulting finite sums from below. All computations use exact
integer and rational arithmetic, and the complete program is
included in the paper.

We also mention that our forthcoming paper with Brown\cite{BCLU} also establishes full dimension
spectrum in dimension three using the bootstrapping
method developed in \cite{CLU}.

Section~\ref{sec:preliminaries} discusses some basic properties of the system $\mathcal S_d$ and collects some preliminary results from thermodynamic formalism which are used in the following sections.
Section~\ref{sec:asymptotic} proves Theorem~\ref{thm:asymptotic}.
Section~\ref{sec:spectrum} proves Theorem~\ref{thm:main}, and
Appendix~\ref{app:verifier} contains the complete exact verification
program used in Section~\ref{sec:spectrum}.

\section*{Acknowledgements}
We would like to thank Keith Conrad for several useful discussions
related to lattice counts and especially for bringing to our
attention the work of Rouse~\cite{rouse2012explicit}.

\section{Preliminaries}\label{sec:preliminaries}
In this section we introduce the required notation and we collect some useful facts for the following.

\subsection{The continued fraction system}
Fix an integer $d\ge3$. Let $\e_1,\ldots,\e_d$ be the standard basis of $\R^d$ and put
\[
 \zero=(0,\ldots,0),\qquad v_{1/2}=\frac12\e_1,
 \qquad X_d=\overline B(v_{1/2},1/2),\qquad
 E_d=\N\times\Z^{d-1}.
\]
Let $S$ denote inversion in the unit sphere, extended to
$\widehat{\R}^d=\R^d\cup\{\infty\}$ by
\[
 S(y)=\frac{y}{|y|^2}, \quad y\ne\zero,\qquad
 S(\zero)=\infty,\qquad S(\infty)=\zero.
\]
When the dimension needs to be specified, we write $S_d$. Note that for 
$y,z\in\R^d \setminus \{\zero\}$
\[
 |S(z)-S(y)|^2
 =\frac1{|z|^2}+\frac1{|y|^2}
  -\frac{2\langle z,y\rangle}{|z|^2|y|^2}
 =\frac{|z-y|^2}{|z|^2|y|^2},
\]
thus
\begin{equation}
\label{eq:invlipid}
|S(z)-S(y)|=\frac{|z-y|}{|z||y|}.
\end{equation}
Consequently, for every unit vector $h$,
\[
 |DS(y)h|
 =\lim_{t\to0}\frac{|S(y+th)-S(y)|}{|t|}
 \overset{\eqref{eq:invlipid}}{=}\lim_{t\to0}\frac1{|y+th|\,|y|}
 =|y|^{-2}.
\]
Taking the supremum over $|h|=1$ yields
\begin{equation}
\label{eq:invopnorm}
\norm{DS(y)}=|y|^{-2}.
\end{equation}
Therefore $DS(y)$ is a similarity,
and inversion is conformal.

We will consider the system 
\[
 \mathcal S_d=\{\phi_e:X_d\to X_d\}_{e \in E_d}\mbox{ where }
 \phi_e(x)=S(x+e)=\frac{x+e}{|x+e|^2}.
\]
Note that
$\phi_e=S\circ T_e$, where $T_e(x)=x+e$ is a translation.
Since $DT_e(x)=\operatorname{id}$, the chain rule gives
\[
 D\phi_e(x)=DS(x+e)\circ DT_e(x)=DS(x+e).
\]
Therefore, \eqref{eq:invopnorm} implies that
\begin{equation}
\label{eq:dfenorm}
 \norm{D\phi_e(x)}=|x+e|^{-2}.
\end{equation}

For every $y\in\R^d\setminus\{\zero\}$, direct calculation gives
\begin{equation}\label{eq:asym-inversion-ball}
 |S(y)-v_{1/2}|^2=\frac14+\frac{1-y_1}{|y|^2}.
\end{equation}
Since $x_1\ge0$ for $x\in X_d$ and $e_1\ge1$, this identity implies
$\phi_e(X_d)\subseteq X_d$ and
$\phi_e(\Int X_d)\subseteq\Int X_d$.
The open set condition for the system $\mathcal{S}_d$ holds by
\cite[Lemma~5.5]{CLUW}.

We let
\[
E_d^*:=\bigcup_{n=0}^{\infty}E_d^n,\qquad
 E_d^0:=\{\emptyset\}.
\]
For a finite word $\omega\in E_d^n$, $n\in\N_0$, we let $|\omega|=n$; in particular, $|\emptyset|=0$. Thus, slightly abusing notation, $|\cdot|$ denotes Euclidean norm for vectors and length for words.
For $\omega\in E_d^*\cup E_d^\N$ and $n\in\N_0$, with
$n\le|\omega|$ when $\omega$ is finite, we let
$\omega|_n=\omega_1\cdots\omega_n$ and $\omega|_0=\emptyset$. For $\tau\in E_d^*$ and $\omega\in E_d^*\cup E_d^{\N}$,
$\tau\omega$ denotes concatenation.  

For $\omega\in E_d^n$, $n\ge1$, we set
\[
\phi_\omega=\phi_{\omega_1}\circ\cdots\circ\phi_{\omega_n},
 \qquad \phi_\emptyset=\operatorname{id}_{X_d},
\]
and we let
\[
 \norm{D\phi_\omega}_\infty
 :=\sup_{x\in X_d}\norm{D\phi_\omega(x)}
 =\operatorname{Lip}(\phi_\omega|_{X_d}),\qquad
 \norm{D\phi_\emptyset}_\infty=1.
\]
For $e \in E_d$, we set
\[
\rho_e:=|e+v_{1/2}|,
\]
and we note that  $\rho_e
 \ge e_1+\frac12
 \ge\frac32$. 
 
As in the real continued-fraction case, we introduce the quantities
$v(\omega)$ and $b(\omega)$ to obtain a formula for the derivative
norm of a finite composition; see the next proposition.
Using the inversion $S$ defined above, define a vector-valued function $v$ and a
positive scalar-valued function $b$ on the set of nonempty words:
\[
v(\omega)=\bigl(v_1(\omega),\ldots,v_d(\omega)\bigr)\in\R^d,\qquad b(\omega)>0.
\]
For $e \in E_d$, set
\[
 v(e)=e,\qquad b(e)=1\qquad(e\in E_d),
\]
and, for every nonempty word $\omega$ and digit $e\in E_d$, define
\begin{equation}\label{eq:word-recursion}
 v(\omega e)=e+S(v(\omega)),\qquad
 b(\omega e)=b(\omega)|v(\omega)|^2.
\end{equation}
Since $e_1\ge1$ for every $e \in E_d$, induction gives
\[
 v_1(\omega e)=e_1+\frac{v_1(\omega)}{|v(\omega)|^2}\ge1.
\]
Thus every $v(\omega)$ is nonzero, every $b(\omega)$ is positive, and
the recursion is well defined. 

For $A\subseteq\R^d$ and $\delta>0$ we denote
$A_\delta=\{x\in\R^d:\operatorname{dist}(x,A)\le\delta\}$.

\begin{proposition}[Distortion and contraction estimates]
\label{prop:distortion-contraction}
The following estimates hold.
\begin{enumerate}
 \item[(i)] For every $e\in E_d$,
 \begin{equation}\label{eq:digit-supremum}
  \norm{D\phi_e}_\infty=(\rho_e-1/2)^{-2}.
 \end{equation}

 \item[(ii)] For every nonempty word $\omega\in E_d^*$ and every
 $x\in\R^d$ with $x_1>-1$,
 \begin{equation}\label{eq:normal}
  \norm{D\phi_\omega(x)}
  =\frac{1}{b(\omega)|x+v(\omega)|^2}.
 \end{equation}

 \item[(iii)] For every $e,f\in E_d$,
 \begin{equation}\label{eq:pair-neighborhood-contraction}
  \sup_{x\in(X_d)_{1/2}}\norm{D\phi_{ef}(x)}\le\frac12.
 \end{equation}
 \item[(iv)] Every finite word $\omega\in E_d^*$ satisfies the
 bounded distortion estimate
 \begin{equation}\label{eq:bdp}
  \frac{\sup_{y\in X_d}\norm{D\phi_\omega(y)}}
       {\inf_{y\in X_d}\norm{D\phi_\omega(y)}}\le4.
 \end{equation}

 \item[(v)] For every finite word $\omega\in E_d^*$,
 \begin{equation}\label{eq:2ldist}
  \norm{D\phi_\omega}_\infty
  \le4^{-\lfloor|\omega|/2\rfloor}.
 \end{equation}
\end{enumerate}
\end{proposition}
\begin{proof}
\noindent\textit{(i)}
For every $x\in X_d$,
\begin{equation}
\label{eq:x+eineq}
 |x+e|
 \ge |e+v_{1/2}|-|x-v_{1/2}|
 \ge \rho_e-\frac12.
\end{equation}
Equality in \eqref{eq:x+eineq} is attained at
\[
 x_*=v_{1/2}-\frac{e+v_{1/2}}{2\rho_e}\in X_d,
\]
because $|x_*-v_{1/2}|=1/2$ and since $\rho_e\ge3/2$
$$|x_*+e|=\left(1-\frac1{2\rho_e}\right)|e+v_{1/2}|
 =\left(1-\frac1{2\rho_e}\right)\rho_e
 =\rho_e-\frac12.$$
Therefore, we obtain
\[
 \norm{D\phi_e}_\infty
 =\sup_{x\in X_d}\norm{D\phi_e(x)}
 \overset{\eqref{eq:dfenorm}}{=}\left(\min_{x\in X_d}|x+e|\right)^{-2}
 =(\rho_e-1/2)^{-2}.
\]

\smallskip
\noindent\textit{(ii)}
We first note that for nonzero vectors $z,y$, we have the identity
\begin{equation}
\label{eq:inv}
|z|^2|S(z)+y|^2=|y|^2|z+S(y)|^2.
\end{equation}
Indeed,
\[
\begin{aligned}
 |z|^2|S(z)+y|^2
 &=|z|^2\left(\frac1{|z|^2}
   +\frac{2\langle z,y\rangle}{|z|^2}+|y|^2\right)\\
 &=1+2\langle z,y\rangle+|z|^2|y|^2\\
  &=|y|^2\left(|z|^2
   +\frac{2\langle z,y\rangle}{|y|^2}+\frac1{|y|^2}\right)\\
&= |y|^2|z+S(y)|^2.
\end{aligned}
\]

We also observe that for $x\in\R^d$ with $x_1>-1$ and $e\in E_d$, we have
$x_1+e_1>0$. Thus $\phi_e(x)$ is well defined and
$(\phi_e(x))_1>0$. Consequently, every nonempty finite composition
$\phi_\omega$ is well defined on $\{x\in\R^d:x_1>-1\}$. Fix $e\in E_d$ and $x\in\R^d$ with $x_1>-1$.
By \eqref{eq:invopnorm},
\[
 \norm{D\phi_e(x)}
 =|x+e|^{-2}
 =\frac{1}{b(e)|x+v(e)|^2},
\]
where the last equality uses $v(e)=e$ and $b(e)=1$.
This proves \eqref{eq:normal} for every one-letter word. Now assume that, for some integer $n\ge1$,
\[
 \norm{D\phi_\omega(x)}
 =\frac{1}{b(\omega)|x+v(\omega)|^2}
\]
for every word $\omega\in E_d^n$ and every $x\in\R^d$
with $x_1>-1$. We will prove the same formula for every
word $\omega e$ of length $n+1$ and every $x\in\R^d$
with $x_1>-1$. Since $(\phi_e(x))_1>0$, the induction hypothesis
applies at $\phi_e(x)$. By the chain rule
\begin{align*}
 \norm{D\phi_{\omega e}(x)}
 &=\norm{D\phi_\omega(\phi_e(x))}
   \norm{D\phi_e(x)}\\
 &=\frac{1}
 {b(\omega)|x+e|^2|S(x+e)+v(\omega)|^2}\\
 &\overset{\eqref{eq:inv}}{=}
 \frac{1}
 {b(\omega)|v(\omega)|^2|x+e+S(v(\omega))|^2}\\
 &\overset{\eqref{eq:word-recursion}}{=}
 \frac{1}{b(\omega e)|x+v(\omega e)|^2}.
\end{align*}
And this is just \eqref{eq:normal} for $\omega e$.

\smallskip
\noindent\textit{(iii)} Fix $e,f\in E_d$ and
$x\in(X_d)_{1/2}=\overline B(v_{1/2},1)$.
Then $x_1\ge-1/2$, so (ii) applies to the word $ef$.
The recursion \eqref{eq:word-recursion} gives
\[
 v(ef)=f+S(e),\qquad b(ef)=|e|^2.
\]
Substituting into \eqref{eq:normal}, we obtain
\begin{equation}\label{eq:asym-pair-derivative}
 \norm{D\phi_{ef}(x)}
 =\frac1{|e|^2|x+f+S(e)|^2}.
\end{equation}
Since $x_1+f_1\ge1/2$, we can estimate the denominator as follows:
\[
 |e|\,|x+f+S(e)|
 \ge |e|(x_1+f_1)+\frac{e_1}{|e|}
 \ge\frac{|e|}{2}+\frac1{|e|}
 \ge 2 \sqrt{\frac{|e|}{2}\frac1{|e|}}=\sqrt2,
\]
where the last inequality is the arithmetic--geometric mean
inequality. Substituting into \eqref{eq:asym-pair-derivative}
gives \eqref{eq:pair-neighborhood-contraction}.

\smallskip
\noindent\textit{(iv)}
For the empty word the derivative norm is identically one, so the
distortion ratio is one. Fix a nonempty word $\omega$ and put
\[
 L:=|v(\omega)+v_{1/2}|.
\]
Since $v_1(\omega)\ge1$, we have
\begin{equation}
\label{eq:L32}
 L\ge v_1(\omega)+\frac12\ge\frac32,
\end{equation}
therefore for every $x\in X_d$
\begin{equation}
\label{eq:distattained}
 L-\frac12
 \le |x+v(\omega)|
 \le L+\frac12.
\end{equation}
Hence \eqref{eq:normal} implies
\[
 \frac{1}{b(\omega)(L+1/2)^2}
 \le \norm{D\phi_\omega(x)}
 \le \frac{1}{b(\omega)(L-1/2)^2}.
\]
Both distance bounds in \eqref{eq:distattained} are attained. Indeed, let
\[
 x_\pm
 :=v_{1/2}\pm\frac{v(\omega)+v_{1/2}}{2L} \in X_d,
\]
and note that
\[
 x_\pm+v(\omega)
 =\left(1\pm\frac{1}{2L}\right)
   \bigl(v(\omega)+v_{1/2}\bigr).
\]
Since $L\ge3/2$, both scalar factors are positive, and therefore
\[
 |x_\pm+v(\omega)|
 =\left(1\pm\frac{1}{2L}\right)L
 =L\pm\frac12.
\]
Consequently,
\[
 \sup_{x\in X_d}\norm{D\phi_\omega(x)}
 =\frac{1}{b(\omega)(L-1/2)^2},
 \qquad
 \inf_{x\in X_d}\norm{D\phi_\omega(x)}
 =\frac{1}{b(\omega)(L+1/2)^2},
\]
and
\[
 \frac{\sup_{x\in X_d}\norm{D\phi_\omega(x)}}
      {\inf_{x\in X_d}\norm{D\phi_\omega(x)}}
 =\left(\frac{L+1/2}{L-1/2}\right)^2
 =\left(1+\frac{1}{L-1/2}\right)^2
 \overset{\eqref{eq:L32}}{\le}4.
\]

The constant $4$ is sharp. For the one-letter word
$\omega=(\e_1)$, we have $v(\omega)=\e_1$, $b(\omega)=1$,
and $L=3/2$. In this case $x_-=\zero$ and $x_+=\e_1$, and
\[
 \sup_{x\in X_d}\norm{D\phi_{\e_1}(x)}
 =\norm{D\phi_{\e_1}(\zero)}=1,
 \qquad
 \inf_{x\in X_d}\norm{D\phi_{\e_1}(x)}
 =\norm{D\phi_{\e_1}(\e_1)}=\frac14.
\]
Thus the distortion ratio equals $4$, so no smaller uniform
constant is possible.

\smallskip
\noindent\textit{(v)}
Fix $e,f\in E_d$ and
$x\in X_d$. We use the pair derivative identity
\eqref{eq:asym-pair-derivative}, proved in (iii) on $(X_d)_{1/2}$.
Because $x\in X_d$, its first coordinate satisfies $x_1\ge0$.
Also $e_1,f_1\ge1$, so the first coordinate of $x+f+S(e)$ is
\[
 x_1+f_1+\frac{e_1}{|e|^2}\ge1+\frac{e_1}{|e|^2}>0.
\]
Hence,
\begin{equation*}
 |e|^2|x+f+S(e)|^2
 \ge |e|^2\left(1+\frac{e_1}{|e|^2}\right)^2
 =|e|^2+2e_1+\frac{e_1^2}{|e|^2} =\left(|e|-\frac{e_1}{|e|}\right)^2+4e_1
 \ge4e_1\ge4.
\end{equation*}
Thus, for every $e,f\in E_d$ and $x\in X_d$,
\[
 \norm{D\phi_{ef}(x)}
 \le\frac1{|e|^2+2e_1+e_1^2/|e|^2}\le\frac14.
\]
Now write $\omega=(\omega_1,\ldots,\omega_n)$, where
$n=|\omega|$, and put $m=\lfloor n/2\rfloor$.
If $n=2m$, then
\[
 \phi_\omega
 =\phi_{\omega_1\omega_2}\circ\cdots\circ
   \phi_{\omega_{2m-1}\omega_{2m}}.
\]
There are $m$ two-letter factors, each with derivative norm at most
$1/4$ on $X_d$. By the chain rule
\[
  \norm{D\phi_\omega}_\infty
 \le \prod_{j=1}^{m}
        \norm{D\phi_{\omega_{2j-1}\omega_{2j}}}_\infty
 \le \left(\frac14\right)^m.
\]
If $n=2m+1$, the same factorization has one additional single-letter
factor $\phi_{\omega_{2m+1}}$ on the right. Its derivative norm is at
most $1$, so
\[
  \norm{D\phi_\omega}_\infty
 \le \left(\prod_{j=1}^{m}
        \norm{D\phi_{\omega_{2j-1}\omega_{2j}}}_\infty\right)
        \norm{D\phi_{\omega_{2m+1}}}_\infty
 \le \left(\frac14\right)^m\cdot1.
\]
For $n=1$, the product is empty and is understood to equal $1$.
This proves \eqref{eq:2ldist} for every nonempty word.
For the empty word, the bound is equality because
$\phi_\emptyset=\operatorname{id}_{X_d}$.
\end{proof}

Let 
$$\mathcal S_d^{(2)}=\{\phi_{ef}:e,f\in E_d\}.$$ The system $\mathcal S_d^{(2)}$ has a common conformal extension domain
$W=B(v_{1/2},1)=\Int ((X_d)_{1/2})$. Indeed, if
$x\in (X_d)_{1/2}$, then $x_1+f_1\ge1/2$, so $\phi_f(x)$ has
positive first coordinate. Now set $y=e+\phi_f(x)$. Since $e_1\ge1$ and
$\bigl(\phi_f(x)\bigr)_1>0$, we have
\begin{equation}
\label{eq:y1>1}
 y_1=e_1+\bigl(\phi_f(x)\bigr)_1>1.
\end{equation}
Since
$\phi_{ef}(x)=S(e+\phi_f(x))=S(y)$, applying
\eqref{eq:asym-inversion-ball} gives
\[
\begin{aligned}
 |\phi_{ef}(x)-v_{1/2}|^2
 &=|S(y)-v_{1/2}|^2=\frac14+\frac{1-y_1}{|y|^2}
 \overset{\eqref{eq:y1>1}}{<}\frac14.
\end{aligned}
\]
The denominators $|x+f|^2$ and $|e+\phi_f(x)|^2$ are positive
for $x\in W$ and $e,f\in E_d$. Thus the formula
\[
 \phi_{ef}(x)=\frac{e+\phi_f(x)}{|e+\phi_f(x)|^2}
\]
defines a conformal diffeomorphism of $W$ onto its image, with
$\phi_{ef}(W)\subseteq\Int X_d\subset W$. By
Proposition~\ref{prop:distortion-contraction}(iii) and convexity of $W$, it is
$1/2$-Lipschitz on $W$. The open set condition for paired maps is established in
\cite[Section~5.1, discussion following Lemma~5.5]{CLUW}.

Proposition~\ref{prop:distortion-contraction}(iv) gives bounded
distortion with constant $4$ for every digit word and hence for
the paired system. Together with the properties verified above,
this shows that $\mathcal S_d^{(2)}$ is a conformal iterated
function system in the sense of \cite[Section~2]{MU1996}.

Define the coding map $\pi_d:E_d^\N\to X_d$ by
\[
 \{\pi_d(\omega)\}
 =\bigcap_{n=1}^{\infty}\phi_{\omega|_n}(X_d),
 \qquad \omega\in E_d^\N.
\]
This intersection consists of exactly one point: its defining
sets are nonempty, compact and nested, and
\eqref{eq:2ldist} gives
\[
\operatorname{diam}\bigl(\phi_{\omega|_n}(X_d)\bigr)
 \le 4^{-\lfloor n/2\rfloor}\operatorname{diam}(X_d)
 \longrightarrow0.
\]
We set
\[
 J_A:=\pi_d(A^\N),\qquad J_d:=J_{E_d}=\pi_d(E_d^\N).
\]
For every nonempty alphabet $A\subseteq E_d$, put
\[
 h_A:=\dimh(J_A),\qquad h_d:=h_{E_d}.
\]
Thus $J_d$ consists of the coded points, and $\overline J_d$ denotes
its closure. Let $\sigma:E_d^\N\to E_d^\N$ be the left shift,
\[
 \sigma(\omega_1,\omega_2,\ldots)=(\omega_2,\omega_3,\ldots).
\]
Pairing successive letters identifies $A^\N$ with $(A^2)^\N$
and preserves coded points. In particular, the system indexed by
$A^2$ has limit set $J_A$ and dimension $h_A$.
For a Borel probability $\sigma$-invariant measure $\mu$ on $E_d^\N$,
the two-step Lyapunov quantity, possibly $+\infty$, satisfies
\begin{equation}\label{eq:asym-lyapunov}
 \chi_\mu^{(2)}
 :=-\int_{E_d^\N}\log\norm{D\phi_{\omega_1\omega_2}
   (\pi_d(\sigma^2\omega))}\,d\mu(\omega)\ge\log2.
\end{equation}
The corresponding exponent per letter is $\chi_\mu^{(2)}/2$.

\subsection{Partition sums and pressure}\label{subsec:partition-pressure}
For $\varnothing\ne A\subseteq E_d$, $t\ge0$, and $n\ge1$, set
\[
 Z_n(A,t)=\sum_{\omega\in A^n} \norm{D\phi_\omega}_\infty^t,
 \qquad P_A(t)=\lim_{n\to\infty}\frac1n\log Z_n(A,t),
 \qquad \lambda_A(t)=\exp(P_A(t)).
\]
We also let $Z_0(A,t)=1$. For the standard existence and finiteness
properties of pressure, applied through the paired system, see
\cite[Section~19.4]{URM2022},
\cite[Section~2.1, Lemmas~2.1.1--2.1.2 and equation~(2.1)]{MU2003},
and \cite[Section~3, discussion preceding Proposition~3.3]{MU1996}. 
We write
\[
Z_n(t,d)=Z_n(E_d,t),\qquad P_d(t)=P_{E_d}(t).
\]
For each nonempty $A\subseteq E_d$, let $P_A^{(2)}$ denote the
pressure of the paired subsystem $\{\phi_e\circ\phi_f:e,f\in A\}$,
whose alphabet is $A^2$.

\begin{samepage}
\begin{proposition}[Partition sums and pressure]
Let $\varnothing\ne A\subseteq E_d$. The following estimates hold for $t\ge0$.
\label{prop:partition-pressure}
\begin{enumerate}
 \item[(i)] For $m,n\ge1$ and $t\ge0$,
 \begin{equation}\label{eq:zn+m}
  4^{-t}Z_n(A,t)Z_m(A,t)
  \le Z_{n+m}(A,t)\le Z_n(A,t)Z_m(A,t).
 \end{equation}
 In particular,
 \begin{equation}\label{eq:pdz1bd}
  P_A(t)\le\log Z_1(A,t).
 \end{equation}

 \item[(ii)] For $t\ge0$,
 \begin{equation}\label{eq:paired-pressure}
  P_A^{(2)}(t)=\lim_{m\to\infty}\frac1m\log Z_{2m}(A,t)=2P_A(t).
 \end{equation}

 \item[(iii)] The functions $t\mapsto Z_n(A,t)$ and
 $t\mapsto P_A(t)$ are nonincreasing. For $t>s\ge0$ and $n\ge1$,
 \[
  Z_n(A,t)\le4^{-(t-s)\lfloor n/2\rfloor}Z_n(A,s),
 \]
 and hence
 \begin{equation}\label{eq:slope}
  P_A(t)\le P_A(s)-(t-s)\log2.
 \end{equation}

 \item[(iv)] When $\lambda_A(t)$ is finite,
 \begin{equation}\label{eq:partitionbound}
  Z_n(A,t)\le4^t\lambda_A(t)^n\qquad(n\ge1).
 \end{equation}

 \item[(v)] For the full alphabet, for every $m\ge1$ and $t\ge0$,
 \begin{equation}\label{eq:zmlowerbd}
  Z_m(t,d)\ge\left(\sum_{e\in E_d}(|e|+1)^{-2t}\right)^m.
 \end{equation}
\end{enumerate}
\end{proposition}
\end{samepage}
\begin{proof}
\noindent\textit{(i)}
For $m,n\in\N$ and $t\ge0$,
\[
\begin{aligned}
 Z_{n+m}(A,t)
 &=\sum_{\omega\in A^n}\sum_{\tau\in A^m}
   \norm{D\phi_{\omega\tau}}_\infty^t\le
 \sum_{\omega\in A^n}\sum_{\tau\in A^m}
   \norm{D\phi_\omega}_\infty^t
   \norm{D\phi_\tau}_\infty^t\\
   &=
 \left(\sum_{\omega\in A^n}
   \norm{D\phi_\omega}_\infty^t\right)
 \left(\sum_{\tau\in A^m}
   \norm{D\phi_\tau}_\infty^t\right)=Z_n(A,t)Z_m(A,t).
\end{aligned}
\]
Bounded distortion gives the lower bound in \eqref{eq:zn+m}.
Note that \eqref{eq:zn+m} implies that for all $m \in \N$
\[
 \frac1m\log Z_m(A,t)
 \le\frac1m\log\bigl(Z_1(A,t)^m\bigr)
 =\log Z_1(A,t).
\]
The left side converges to $P_A(t)$ by definition. Therefore,
\[
 P_A(t)\le\log Z_1(A,t).
\]

\noindent\textit{(ii)}
Grouping each word of length $2m$ into $m$ consecutive pairs gives
the first equality in \eqref{eq:paired-pressure}. The second follows
from the definition of $P_A(t)$.

\noindent\textit{(iii)}
For the standard pressure properties, see
\cite[Proposition~19.4.6]{URM2022}, applied to the paired system
and using \eqref{eq:paired-pressure}.
For every word $\omega\in A^n$, \eqref{eq:2ldist} and $t-s>0$ give
\[
  \norm{D\phi_\omega}_\infty^t
 = \norm{D\phi_\omega}_\infty^s
    \norm{D\phi_\omega}_\infty^{t-s}
 \le4^{-(t-s)\lfloor n/2\rfloor}
    \norm{D\phi_\omega}_\infty^s.
\]
Summing over all words of length $n$ in $A$, we obtain
\[
 Z_n(A,t)
 =\sum_{\omega\in A^n} \norm{D\phi_\omega}_\infty^t
 \le4^{-(t-s)\lfloor n/2\rfloor}Z_n(A,s).
\]
If $P_A(s)=+\infty$, the inequality below is automatic. Otherwise,
taking logarithms and dividing by $n$ yields
\[
 \frac1n\log Z_n(A,t)
 \le\frac1n\log Z_n(A,s)
 -(t-s)\frac{\lfloor n/2\rfloor}{n}\log4.
\]
By definition, $P_A(u)=\lim_{n\to\infty}n^{-1}\log Z_n(A,u)$.
Since $\lfloor n/2\rfloor/n\to1/2$ and $\tfrac12\log4=\log2$,
passing to the limit gives
\[
 P_A(t)\le P_A(s)-(t-s)\log2.
\]

\noindent\textit{(iv)}
Fix $n\ge1$ and concatenate $k$ blocks, each of length $n$.
There are $k-1$ concatenations, so repeated application of the
lower bound in \eqref{eq:zn+m} gives, by induction on $k$,
\[
 Z_{kn}(A,t)\ge4^{-t(k-1)}Z_n(A,t)^k.
\]
Recall from the definition of pressure that
\[
 Z_N(A,t)^{1/N}
 =\exp\!\left(\frac1N\log Z_N(A,t)\right)
 \longrightarrow \exp(P_A(t))=\lambda_A(t).
\]
The assumption $\lambda_A(t)<\infty$ ensures that every $Z_n(A,t)$ is
finite. Otherwise, the preceding lower bound would force
$Z_{kn}(A,t)=+\infty$ for every $k$, contradicting this limit.
Taking $kn$-th roots of the lower bound, we obtain
\[
 Z_{kn}(A,t)^{1/(kn)}
 \ge4^{-\frac{t(k-1)}{kn}}Z_n(A,t)^{1/n}.
\]
As $k\to\infty$, the left side converges to $\lambda_A(t)$, and
$(k-1)/(kn)\to1/n$. Hence
\[
 \lambda_A(t)\ge4^{-t/n}Z_n(A,t)^{1/n}.
\]
Raising to the $n$-th power yields
$\lambda_A(t)^n\ge4^{-t}Z_n(A,t)$, which is
\eqref{eq:partitionbound}.

\noindent\textit{(v)}
Note that for
$x\in X_d$
\[
\norm{D\phi_e(x)}=|x+e|^{-2}\ge(|e|+1)^{-2}.
\]
Moreover, if for $\omega\in E_d^m$ and $x\in X_d$ we set
\[
y_j:=\phi_{\omega_{j+1}\cdots\omega_m}(x),
 \quad1\le j<m,\qquad y_m:=x,
\]
then $y_j\in X_d$ by invariance, so conformality and the chain rule give
\[
 \norm{D\phi_\omega(x)}
 =\prod_{j=1}^m\norm{D\phi_{\omega_j}(y_j)}
 \ge\prod_{j=1}^m(|\omega_j|+1)^{-2}.
\]
Therefore, for every
$m\ge1$ and $t\ge0$,
\[
\begin{aligned}
 Z_m(t,d)
 &=\sum_{\omega\in E_d^m}\norm{D\phi_\omega}_\infty^t\ge
 \sum_{\omega_1\in E_d}\cdots\sum_{\omega_m\in E_d}
\prod_{j=1}^m(|\omega_j|+1)^{-2t}\\
 &=\prod_{j=1}^m
 \left(\sum_{\omega_j\in E_d}(|\omega_j|+1)^{-2t}\right)=\left(\sum_{e\in E_d}(|e|+1)^{-2t}\right)^m.
\end{aligned}
\]
\end{proof}

\begin{theorem}[Bowen's formula and finite approximation]\label{thm:prelim-bowen}
For every nonempty alphabet $A\subseteq E_d$,
\begin{equation}\label{eq:common-bowen}
\begin{aligned}
 h_A=\dimh(J_A)
 &=\inf\{t\ge0:P_A(t)\le0\}
 =\sup_{\substack{\varnothing\ne B\subseteq A\\B\text{ finite}}}h_B,\\
 P_A(t)
 &=\sup_{\substack{\varnothing\ne B\subseteq A\\B\text{ finite}}}P_B(t).
\end{aligned}
\end{equation}
In particular, for the full alphabet,
\begin{equation}\label{eq:full-bowen}
 h_d=\dimh(J_d)=\inf\{t\ge0:P_d(t)\le0\}.
\end{equation}
\end{theorem}
\begin{proof}
Apply Bowen's formula and finite approximation to the uniformly
contracting paired system, using \eqref{eq:paired-pressure};
see \cite[Theorem~19.6.4]{URM2022} and
\cite[Theorems~2.1.5 and~4.2.13]{MU2003}.
To pass from finite paired alphabets to finite digit alphabets,
let $F\subseteq A^2$ be finite and nonempty, and let $B\subseteq A$
be the finite set of digits appearing in its pairs. Every infinite
sequence of pairs from $F$ gives a sequence of digits from $B$
defining the same point. Hence the limit set of the paired
subsystem is contained in $J_B$. Conversely, for every finite nonempty $B\subseteq A$, the system
$\{\phi_e\circ\phi_f:e,f\in B\}$ has limit set $J_B$, since
grouping consecutive digits into pairs does not change the
point defined by an infinite digit sequence. Thus the supremum of the dimensions over finite
paired alphabets equals the supremum over finite digit alphabets.
Since every finite set $F\subseteq A^2$ is contained in such a finite
$B^2$, the supremum of pressures over finite paired alphabets also
equals the supremum over alphabets of the form $B^2$.
Together with \eqref{eq:paired-pressure}, this gives the pressure
identity in \eqref{eq:common-bowen}.
\end{proof}

We also define the finiteness threshold 
\[
 \theta_d:=\inf\{t\ge0:Z_1(t,d)<\infty\}.
\]
The following result is well known. We include a proof for completeness.
\begin{proposition}\label{prop:threshold}
For every integer $d\ge3$,
\[
 \theta_d=\frac d2<h_d\le d.
\]
Moreover, $P_d(t)=+\infty$ for $0\le t\le d/2$ and
$P_d(t)\in\R$ for $t>d/2$.
\end{proposition}
\begin{proof}
We first verify that $\theta_d=d/2$. Note first that
\begin{equation}
\label{eq:diviff}
 \sum_{e\in E_d}|e|^{-2t}<\infty
 \quad\text{if and only if }2t>d.
\end{equation}
First, assume that $2t>d$. For each integer $k\ge0$, let
\[
 \mathcal A_k
 :=\{e\in E_d:2^k\le |e|<2^{k+1}\}.
\]
Every $e\in\mathcal A_k$ satisfies $|e_i|<2^{k+1}$ for
$i=1,\ldots,d$. Each coordinate therefore has at most
$2^{k+2}+1$ possible integer values, so
\[
 \#\mathcal A_k
 \le(2^{k+2}+1)^d
 \le(5\cdot2^k)^d
 =5^d2^{kd}.
\]
Since $|e|\ge1$ for every $e\in E_d$, the sets $\mathcal A_k$,
$k\ge0$, form a disjoint partition of $E_d$. Hence, if $2t>d$,
\[
 \sum_{e\in E_d}|e|^{-2t}
 =\sum_{k=0}^{\infty}\sum_{e\in\mathcal A_k}|e|^{-2t}
 \le\sum_{k=0}^{\infty}\#\mathcal A_k\,2^{-2kt}
 \le5^d\sum_{k=0}^{\infty}2^{k(d-2t)}
 <\infty,
\]
because the last series is geometric with ratio
$2^{d-2t}<1$.

Conversely, suppose that $0\le t\le d/2$. For each integer $k\ge0$, let
\[
 \mathcal B_k
 :=\left\{e\in E_d:
 2^k\le e_1<2^{k+1},\quad
 |e_i|\le2^k\ \text{for }i=2,\ldots,d
 \right\}.
\]
These sets are pairwise disjoint because their first coordinates
belong to disjoint intervals. There are $2^k$ choices for $e_1$
and $2^{k+1}+1$ choices for each remaining coordinate. Hence
\[
 \#\mathcal B_k
 =2^k(2^{k+1}+1)^{d-1}\ge2^{kd}.
\]
Every $e\in\mathcal B_k$ satisfies
\[
 |e|^2
 \le(2^{k+1})^2+(d-1)(2^k)^2
 =(d+3)2^{2k}.
\]
Therefore,
\[
 \sum_{e\in\mathcal B_k}|e|^{-2t}
 \ge\#\mathcal B_k\,(d+3)^{-t}2^{-2kt}
 \ge(d+3)^{-t}2^{k(d-2t)}.
\]
Since $d-2t\ge0$, every such sum is at least the same positive
number $(d+3)^{-t}$. Summing over the disjoint sets $\mathcal B_k$
gives
\begin{equation}
\label{eq:sumdiv}
 \sum_{e\in E_d}|e|^{-2t}
 \ge\sum_{k=0}^{\infty}\sum_{e\in\mathcal B_k}|e|^{-2t}
 \ge\sum_{k=0}^{\infty}(d+3)^{-t}
 =+\infty.
\end{equation}

To obtain the same convergence criterion for $Z_1(t,d)$, note that
\[
 \rho_e^2=|e+v_{1/2}|^2=|e|^2+e_1+\frac14\ge|e|^2.
\]
Since $|e|\ge1$, this gives
$\rho_e-1/2\ge|e|-1/2\ge|e|/2$. Also $\zero\in X_d$.
The one-letter derivative formula and its supremum, established above,
therefore give
\[
 |e|^{-2}
 =\norm{D\phi_e(\zero)}
 \le\norm{D\phi_e}_\infty
 =(\rho_e-1/2)^{-2}
 \le4|e|^{-2}.
\]
Raising to $t\ge0$ and summing over $e\in E_d$, we obtain
\[
 \sum_{e\in E_d}|e|^{-2t}
 \le Z_1(t,d)
 \le4^t\sum_{e\in E_d}|e|^{-2t}.
\]
Thus $Z_1(t,d)<\infty$ if and only if $2t>d$, proving
$\theta_d=d/2$.

We will now check the finiteness threshold for the pressure $P_d$.
Since $|e|+1\le2|e|$, \eqref{eq:sumdiv} implies that the sum in
\eqref{eq:zmlowerbd} diverges for
$0\le t\le d/2$. Hence $P_d(t)=+\infty$ throughout this range.
For $t>d/2$, 
\[
 P_d(t)
 \overset{\eqref{eq:zmlowerbd}}{\ge}\log\left(\sum_{e\in E_d}(|e|+1)^{-2t}\right)
 \ge-t\log4> -\infty,
\]
where the second inequality follows from the single digit $e=\e_1$.
On the other hand, for $t>d/2$, \eqref{eq:pdz1bd} implies that $P_d(t)<+\infty$. Thus $P_d(t) \in \R$ for
$t>d/2$.

We can now also verify $d/2<h_d$. As $t\downarrow d/2$, $(|e|+1)^{-2t}$ increases
to $(|e|+1)^{-d}$. Thus monotone convergence and \eqref{eq:diviff} imply that
\[
\begin{aligned}
 \lim_{t\downarrow d/2}
 \sum_{e\in E_d}(|e|+1)^{-2t}
 &=\sum_{e\in E_d}(|e|+1)^{-d}\ge2^{-d}\sum_{e\in E_d}|e|^{-d}
 =+\infty.
\end{aligned}
\]
Choosing $u>d/2$ for which this sum exceeds one we see that
\[
 P_d(u)\overset{\eqref{eq:zmlowerbd}}{\ge}
 \log\left(\sum_{e\in E_d}(|e|+1)^{-2u}\right)>0.
\]
By the standard monotonicity of pressure cited above,
$P_d(t)\ge P_d(u)>0$ for $0\le t\le u$.
By Bowen's formula \eqref{eq:common-bowen},
we conclude that $h_d\ge u>d/2$. The upper bound $h_d\le d$ follows from $J_{E_d}\subseteq\R^d$.
\end{proof}

Since $h_d>d/2$, the pressure is finite and continuous at $h_d$; see
\cite[Proposition~19.4.6]{URM2022} and \eqref{eq:paired-pressure}.
Moreover, \eqref{eq:slope} shows that it is strictly decreasing on
$(d/2,\infty)$.
Consequently, \eqref{eq:full-bowen} gives
\[
 P_d(h_d)=0.
\]
Thus $h_d=\dimh(J_d)$ is the unique zero of $P_d$.

\subsection{Transfer operators and positive test functions}
Let $\varnothing\ne A\subseteq E_d$ and $t\ge0$ satisfy
$Z_1(A,t)<\infty$. The \textit{transfer operator}
$\mathcal L_{A,t}:C(X_d)\to C(X_d)$ is defined by
\[
 (\mathcal L_{A,t}g)(x)
 =\sum_{e\in A}|x+e|^{-2t}g(\phi_e(x)),
 \qquad g\in C(X_d),\quad x\in X_d.
\]
The summability assumption gives absolute and uniform convergence
on $X_d$ for every $g\in C(X_d)$, so this is a bounded positive
operator on the space of continuous real-valued functions.
The assumption holds for every finite $A$ and, by
Proposition~\ref{prop:threshold}, for every $A$ when $t>d/2$.
We write $\mathbf1$ for the constant function with value one.

\begin{lemma}[Positive-function criterion]\label{lem:positive}
Let \(A\subseteq E_d\) be finite and nonempty, let \(t>0\), and suppose there exists
\(g\in C(X_d), g>0,\) which satisfies
\[
 \mathcal L_{A,t}g\le\kappa g\qquad\text{on }X_d,\qquad 0<\kappa<1.
\]
Then \(P_A(t)\le\log\kappa<0\) and \(h_A<t\).
\end{lemma}
\begin{proof}
Since $X_d$ is compact and $g\in C(X_d)$ is strictly positive, the numbers
\[
 m_g:=\min_{x\in X_d}g(x)>0,\qquad
 M_g:=\max_{x\in X_d}g(x)<\infty
\]
are well defined.
The operator $\mathcal L_{A,t}$ preserves pointwise inequalities:
if $f\le h$ on $X_d$, then
$\mathcal L_{A,t}f\le\mathcal L_{A,t}h$, since all its weights
are nonnegative. Thus
\[
 \mathcal L_{A,t}^2g
 \le\kappa\mathcal L_{A,t}g
 \le\kappa^2g,
\]
and induction gives
\[
 \mathcal L_{A,t}^Ng\le\kappa^Ng
 \qquad(N\ge1).
\]
Moreover, $g\ge m_g>0$ implies $\mathbf1\le m_g^{-1}g$.
Applying $\mathcal L_{A,t}^N$ and using $g\le M_g$, we obtain
\begin{equation}
\label{eq:ltanbd}
 \mathcal L_{A,t}^N\mathbf1(x)
 \le m_g^{-1}\mathcal L_{A,t}^Ng(x)
 \le m_g^{-1}\kappa^Ng(x)
 \le\frac{M_g}{m_g}\kappa^N.
\end{equation}

By conformality and the chain rule,
\begin{align*}
 \mathcal L_{A,t}^N\mathbf1(x)
 &=\sum_{(e_1,\ldots,e_N)\in A^N}
 \norm{D(\phi_{e_N}\circ\cdots\circ\phi_{e_1})(x)}^t=\sum_{\omega\in A^N}\norm{D\phi_\omega(x)}^t.
\end{align*}
For every integer $N\ge1$, the bounded distortion estimate
\eqref{eq:bdp} gives
\begin{equation}
\label{eq:latnznat}
 \mathcal L_{A,t}^N\mathbf1(x)=\sum_{\omega\in A^N}\|D\phi_\omega(x)\|^t\ge 4^{-t}
       \sum_{\omega\in A^N} \norm{D\phi_\omega}_\infty^t=4^{-t}Z_N(A,t).
\end{equation}
Therefore,
\[
 Z_N(A,t) \overset{\eqref{eq:ltanbd} \wedge \eqref{eq:latnznat}}{\le}4^t\frac{M_g}{m_g}\kappa^N.
\]
Taking logarithms and dividing by $N$ yields
\[
 \frac1N\log Z_N(A,t)
 \le\log\kappa+
 \frac{t\log4+\log(M_g/m_g)}{N}.
\]
Letting $N\to\infty$, we conclude that
\[
 P_A(t)\le\log\kappa<0.
\]

To obtain the strict dimension bound, we show that the
pressure is still negative at an exponent slightly below $t$.
Since $A$ is finite there exists
a constant $0<a_A<1$ such that
\[
 a_A\le\norm{D\phi_e(x)}\le1
 \qquad(e\in A,\ x\in X_d),
\]
and by conformality and the chain rule
\[
a_A^N\le \norm{D\phi_\omega}_\infty\le1
 \qquad(\omega\in A^N).
\]
Therefore, for $0<\varepsilon<t$, we have that
\[
  \norm{D\phi_\omega}_\infty^{t-\varepsilon}
 = \norm{D\phi_\omega}_\infty^t
   \norm{D\phi_\omega}_\infty^{-\varepsilon}
 \le a_A^{-N\varepsilon}
       \norm{D\phi_\omega}_\infty^t,
\]
and summing over $\omega\in A^N$ we obtain
\[
 Z_N(A,t-\varepsilon)
 \le a_A^{-N\varepsilon}Z_N(A,t).
\]
Taking logarithms, dividing by $N$, and passing to the limit,
we obtain
\[
 P_A(t-\varepsilon)
 \le P_A(t)-\varepsilon\log a_A
 \le\log\kappa+\varepsilon|\log a_A|.
\]
Choose
\[
 0<\varepsilon<
 \min\left\{t,\frac{-\log\kappa}{2|\log a_A|}\right\}.
\]
Then
$
 P_A(t-\varepsilon)
 <\frac12\log\kappa<0,
$ and Bowen's formula \eqref{eq:common-bowen} gives
$
 h_A\le t-\varepsilon<t,
$
as required.
\end{proof}

\section{Asymptotic Hausdorff dimension}\label{sec:asymptotic}
We prove Theorem~\ref{thm:asymptotic} by estimating the one-step
partition sum at $t=\alpha d$, where $1/2<\alpha<1$. We begin with
lattice counts, then pass to the derivative weights, and finally use
contraction of pairs to obtain the required pressure bound.

For the full digit alphabet, the one-step partition sum is
\begin{equation}\label{eq:asym-Z1}
Z_1(t,d)=\sum_{e \in E_d}  \norm{D\phi_e}_\infty^t=\sum_{e \in E_d} \left(\min_{x\in X_d}|x+e|\right)^{-2t}=\sum_{e \in E_d} \left(|e+v_{1/2}|-1/2\right)^{-2t}.
\end{equation}

By \eqref{eq:common-bowen},
\begin{equation}\label{eq:asym-bowen}
 h_d=\inf\{t\ge0:P_d(t)\le0\}.
\end{equation}
Here Bowen's formula is justified through the uniformly contracting
paired system; the digit maps themselves need not be uniformly contracting.
To estimate $Z_1(t,d)$, we group the digits by their squared
Euclidean norm. We let
\begin{equation}\label{eq:asym-delta}
\Delta(d,s)=\sharp \{\beta \in \Z^d: \beta_1 \geq 1 \mbox{ and }|\beta|^2=s\}    
\end{equation}
denote the number of alphabet points in $E_d$ on the sphere of radius $\sqrt{s}$.
For $t\ge0$, grouping the nonnegative terms by $s=|e|^2$ gives
\[
 \tilde Z_1(t,d):=\sum_{e\in E_d}|e|^{-2t}
 =\sum_{s=1}^{\infty}s^{-t}\Delta(d,s).
\]
By \eqref{eq:diviff}, this sum is finite exactly when $t>d/2$.
For the contribution from squared norms in $[p,q]$, we write
\[
 \tilde Z_1(t,d;p,q):=\sum_{\substack{s\in\N\\p\le s\le q}}
 s^{-t}\Delta(d,s).
\]
For $|e|>1$ and $t>0$, the triangle inequality gives
\begin{equation}
\label{ashd:z1tdcomparability}
(|e|+1)^{-2t}
\leq\left(|e+v_{1/2}|-\frac12\right)^{-2t}
\leq(|e|-1)^{-2t}.
\end{equation}
Thus $Z_1(t,d)$ and $\tilde Z_1(t,d)=\sum_{e\in E_d}|e|^{-2t}$
have the same convergence threshold for each fixed $d$. The estimates
below supply the control needed when $t$ grows with $d$.
We begin with a number-theoretic estimate for the lattice counts.
By the bound for sums of squares in \cite[Lemma~3.1(3)]{rouse2012explicit}
(which estimates all lattice points of radius $\sqrt{s}$, not just those in $E_d$),
\begin{equation}\label{eq:rouse}\Delta(d,s) \leq \frac{3}{25} \frac{(4.11)^d}{\sqrt{d!}} (d+s)^{d/2-1}, \quad \mbox{ for }d\geq 6.
\end{equation}
By \emph{A Remark on Stirling's Formula} \cite{Robbins1955remark}, for 
$d \in \N$:
\begin{equation*}
   d! \geq \sqrt{2\pi}\, d^{\,d+\tfrac12} \exp(-d)
    \exp\!\left(\frac{1}{12d+1}\right).
    \end{equation*}
Thus,
\begin{equation}\label{eq:robbins2}\sqrt{d!} >\frac{d^{d/2}}{\exp(d/2)}\end{equation}
Therefore, for $d \geq 6$:
\begin{equation*}
\Delta(d,s) \leq (4.11)^d (d+s)^{-1} \frac{d^{d/2}}{\sqrt{d!}} \left(1+\frac{s}{d}\right)^{d/2} \overset{\eqref{eq:robbins2}}{<} (4.11 \sqrt{\mathrm e})^d(d+s)^{-1} \left(1+\frac{s}{d}\right)^{d/2}.
\end{equation*}
Setting $M_0=4.11 \sqrt{\mathrm e}$ we have for all $d \geq 6$
\begin{equation}
\label{eq:rouserobins}
\Delta(d,s) \leq M_0^d (d+s)^{-1}\left(1+\frac{s}{d}\right)^{d/2}.
\end{equation}
We will also require the following recursive result.
\begin{lemma}\label{ashd-indlemma}
$$
\Delta(d+1,s)=\Delta(d,s)+2\sum_{1\leq k<\sqrt{s}} \Delta(d,s-k^2).
$$
\end{lemma}
\begin{proof}
Let 
$$
N(d,s)=\{\beta \in \Z^d: \beta_1 \geq 1 \mbox{ and }|\beta|^2=s\}
$$
be the set of alphabet points in $E_d$ on the sphere of radius $\sqrt{s}$.
Then
\begin{equation*}
\begin{aligned}
N(d+1,s)&=\{\beta \in \Z^{d+1}: \beta_1 \geq 1, \beta_{d+1}=0 \mbox{ and }|\beta|^2=s\} \\
&\quad \cup \{\beta \in \Z^{d+1}: \beta_1 \geq 1, \beta_{d+1}\neq 0 \mbox{ and }|\beta|^2=s\} \\
&=N_1\cup N_2.
\end{aligned}
\end{equation*}
Clearly $\sharp N_1= \Delta (d,s)$. For $N_2$ note that if $\beta_{d+1} \neq 0$ then $|\beta_{d+1}|=k$ for some positive integer $k$. Since $\beta_1\geq1$, only $k^2<s$ can contribute. For such a $k$ we have to count the vectors $\beta:=(\beta_1,\dots, \beta_d) \in \Z^d$ such that $\beta_1 \geq 1$ and $|\beta|^2=s-k^2$. Therefore:
$$
\sharp N_2=2 \sum_{1\leq k<\sqrt{s}}\sharp \{\beta \in \Z^d: \beta_1 \geq 1 \mbox{ and }|\beta|^2=s-k^2\}=2 \sum_{1\leq k<\sqrt{s}}\Delta (d, s-k^2).
$$
\end{proof}

We first use these counts to estimate the auxiliary sum with weights
$s^{-\alpha d}$. The proof separates large, intermediate, and bounded
values of $s$. The bound \eqref{eq:rouserobins} controls the first two
ranges, while Lemma~\ref{ashd-indlemma} controls the last.
\begin{proposition}\label{prop:zkey}
For any $\alpha \in (1/2,1)$,
$$
\limsup_{d \to \infty} \frac{\log \tilde{Z}_1 (\alpha d, d)}{d} \leq 0.
$$
\end{proposition}
\begin{proof}
We fix $\alpha \in (1/2,1)$ and $\Gamma>0$. All sums below are over integral
values of $s$, so inequalities at nonintegral endpoints are understood using
the appropriate floor or ceiling. Since only the limit as $d\to\infty$ is
relevant, we may also assume that $d/\Gamma>M_0^{1/\alpha}$. We consider the
following three cases:

\textbf{Case 1 :} $s \geq d/ \Gamma$. This is equivalent to $1+\frac{s}{d} \leq (1+\Gamma)\frac{s}{d}$. We then estimate:
\begin{equation}
\begin{split}
s^{-\alpha d} \Delta (d,s)&\overset{\eqref{eq:rouserobins}} {\leq} M_0^d (d+s)^{-1}(1+s/d)^{d/2}s^{-\alpha d} \\
& \leq M_0^d (d+s)^{-1} (1+\Gamma)^{d/2} (s/d)^{d/2} s^{-\alpha d} \\
&=M_0^d (d+s)^{-1}   (1+\Gamma)^{d/2} d^{-d/2}s^{(1/2-\alpha) d} \\
& \leq M_0^d s^{(1/2-\alpha) d-1} d^{-d/2} (1+\Gamma)^{d/2}.
\end{split}
\end{equation}
Thus
$$\tilde{Z}_1(\alpha d, d; d/\Gamma, +\infty) \leq M_0^d (1+ \Gamma)^{d/2} d ^{-d/2} \sum_{ s \geq d/\Gamma} s^{(1/2-\alpha)d-1}.$$
Since the function $f(s)=s^{(1/2-\alpha)d-1}$ is nonnegative and decreasing, by the integral test we get:
\begin{equation*}
\begin{split}
\sum_{s \geq d/\Gamma} s^{(1/2-\alpha)d-1}&\leq (d/\Gamma)^{(1/2-\alpha)d-1}+\int_{d/\Gamma}^\infty x^{(1/2-\alpha)d-1} dx\\
&=(d/\Gamma)^{(1/2-\alpha)d-1}+\frac{(d/\Gamma)^{(1/2-\alpha)d}}{(\alpha-1/2)d}.
\end{split}
\end{equation*}
Thus,
\begin{equation}
\begin{split}\tilde{Z}_1(\alpha d, d; d/\Gamma, +\infty) &\leq M_0^d (1+ \Gamma)^{d/2} d ^{-d/2}(d/\Gamma)^{(1/2-\alpha)d-1} \\
&\quad\quad\quad+M_0^d (1+ \Gamma)^{d/2} d ^{-d/2}\frac{(d/\Gamma)^{(1/2-\alpha)d}}{(\alpha-1/2)d} \\
&:=I_1(d)+I_2(d).
\end{split}
\end{equation}
For $I_1$:
\begin{equation}
\begin{split}
I_1(d)&=M_0^d (1+\Gamma)^{d/2} (d/ \Gamma)^{-1}  \Gamma^{(\alpha-1/2) d} d^{-\alpha d} \leq  M_0^d (1+ \Gamma)^{d/2} \Gamma^{(\alpha-1/2)d+1}d^{- \alpha d}
\end{split}
\end{equation}
For $I_2(d)$, letting $C_{\alpha}=(\alpha-1/2)^{-1}$, we have
\begin{equation}
I_2(d) \leq C_\alpha \, (M_0 (1+ \Gamma)^{1/2} \Gamma^{(\alpha-1/2)})^d d^{-\alpha d}.
\end{equation}
Note that
$$\frac{\log I_2(d)}{d} \leq \frac{\log C_\alpha}{d}+\log (M_0 (1+ \Gamma)^{1/2} \Gamma^{(\alpha-1/2)}) -\alpha \log d,$$
thus
\begin{equation}
\label{asyhd-i2d}\lim_{d \to \infty} \frac{\log I_2(d)}{d}=-\infty.
\end{equation}
Arguing in a similar manner, we also obtain that
\begin{equation}
\label{asyhd-i1d}
\lim_{d \to \infty} \frac{\log I_1(d)}{d}=-\infty.
\end{equation}
Since, $\tilde{Z}_1(\alpha d, d; d/\Gamma, +\infty) \leq 2 \max\{I_1(d),I_2(d)\}$ we see that
\begin{equation}
\label{ashd:tildez11}
\lim_{d \to \infty}\frac{\log\tilde{Z}_1(\alpha d, d; d/\Gamma, +\infty)}{d}=-\infty.
\end{equation}

\textbf{Case 2 :} $M_0^{1/\alpha}\leq s \leq d/ \Gamma$. First, since $s/d \leq \Gamma^{-1}$:
$$s^{-\alpha d} \Delta (d,s) \overset{\eqref{eq:rouserobins}}{\leq} s^{-\alpha d} M_0^d (d+s)^{-1} (1+1/\Gamma)^{d/2} \leq M_0^d (1+1/\Gamma)^{d/2} s^{-\alpha d -1}.$$
For clarity, if $f$ is nonnegative and decreasing and $A\le B$,
set $N=\lceil A\rceil$ and $K=\lfloor B\rfloor$. If $N\le K$, then
\[
 \sum_{\substack{s\in\N\\A\le s\le B}}f(s)
 \le f(N)+\int_N^K f(x)\,dx
 \le f(A)+\int_A^B f(x)\,dx.
\]
The same upper bound is automatic when the sum is empty.
Applying this integral estimate gives
\begin{equation}
\begin{split}
\tilde{Z}_1 (\alpha d, d; M_0^{1/\alpha},d/\Gamma) &\leq M_0^d (1+1/\Gamma)^{d/2} \sum_{s=M_0^{1/\alpha}}^{d/\Gamma}s^{-\alpha d -1} \\
&\leq M_0^d (1+1/\Gamma)^{d/2} \left( \frac{1}{M_0^{1/\alpha}}(M_0^{1/\alpha})^{-\alpha d} +\frac{1}{ \alpha d} \big((M_0^{1/\alpha})^{-\alpha d}- (d/\Gamma)^{-\alpha d}\big) \right) \\
&\leq M_0^d (1+1/\Gamma)^{d/2} \left( \frac{1}{M_0^{1/\alpha}}(M_0^{1/\alpha})^{-\alpha d} +\frac{1}{ \alpha d} (M_0^{1/\alpha})^{-\alpha d} \right) \\
&\leq M_0^d (1+1/\Gamma)^{d/2} 2 (M_0^{1/\alpha})^{-\alpha d} \\
&=2 (1+1/\Gamma)^{d/2}.
\end{split}
\end{equation}
Thus,
\begin{equation}
\label{ashd-tildez12}
\begin{split}
\limsup_{d \to \infty} \frac{\log \tilde{Z}_1 (\alpha d, d; M_0^{1/\alpha},d/\Gamma)}{d}
&\leq \limsup_{d \to \infty} \left( \frac{\log 2}{d}+ \frac{d \log (1+1/\Gamma)}{2 d}\right)\\
&=\frac{\log (1+1/\Gamma)} {2} \leq \frac{1}{2 \Gamma}.\end{split}
\end{equation}

\textbf{Case 3:} $1 \leq s \leq M_0^{1/\alpha}$. We will first show that there exists a constant $D=D_\Gamma$ such that for all $d \in \N$,
\begin{equation}
\label{ashd-ind1}
s^{-\alpha d} \Delta(d,s) \leq D_\Gamma (1+ 1/\Gamma)^d \mbox{ for all }s \in \N \cap [1, M_0^{1/\alpha}].
\end{equation}
Since $0<1-M_0^{-1/\alpha}<1$, there exists $\ell_{\Gamma}\in\N$ such that
\begin{equation}
\label{ashd-ind2}
2M_0^{1/(2\alpha)} (1-M_0^{-1/\alpha})^{\alpha d} \leq \frac{1}{\Gamma} \mbox{ for }d\geq \ell_{\Gamma}.
\end{equation}
Setting,
$$D_{\Gamma}=\max_{\substack{1 \leq s \leq M_0^{1/\alpha}\\1 \leq  d \leq \ell_\Gamma}} \left\{ (1+1/\Gamma)^{-d} s^{-\alpha d} \Delta (d,s)\right\},$$
we see that \eqref{ashd-ind1} is satisfied for $d \leq \ell_\Gamma$ by the definition of $D_{\Gamma}$. We will now argue by induction on $d$. Assume that \eqref{ashd-ind1} holds for some $d \geq \ell_\Gamma$ and let $s \in \N \cap [1, M_0^{1/\alpha}]$. Then, by Lemma \ref{ashd-indlemma}
\begin{equation*}
\begin{split}
s^{-\alpha (d+1)} \Delta (d+1,s)&=s^{-\alpha (d+1)} \left(\Delta(d,s)+\sum_{1\leq k<\sqrt{s}}2 \Delta(d,s-k^2)\right)\\
&=s^{-\alpha} \left(s^{-\alpha d}\Delta(d,s)+\sum_{1\leq k<\sqrt{s}}2 (s-k^2)^{\alpha d} s^{-\alpha d}  (s-k^2)^{-\alpha d}\Delta(d,s-k^2)\right) \\
&\leq s^{-\alpha} \left(D_{\Gamma} (1+1/\Gamma)^{d}+2 D_{\Gamma} (1+1/\Gamma)^{d} \sum_{1\leq k<\sqrt{s}} \left(1-\frac{k^2}{s}\right)^{\alpha d} \right) \\
&\overset{s^{-\alpha} \leq 1}{\leq}D_{\Gamma} (1+1/\Gamma)^{d} \left( 1+2 \sum_{1\leq k<\sqrt{s}} \left(1-s^{-1}\right)^{\alpha d}\right) \\
&\leq D_{\Gamma} (1+1/\Gamma)^{d} (1+2 \sqrt{s} (1-s^{-1})^{\alpha d}) \\
&\overset{\sqrt{s} \leq M_0^{1/(2\alpha)}}{\leq} D_{\Gamma} (1+1/\Gamma)^{d} (1+2 M_0^{\frac{1}{2\alpha}} (1-s^{-1})^{\alpha d})\\
&\overset{s^{-1} \geq M_0^{-1/\alpha}}{\leq}D_{\Gamma} (1+1/\Gamma)^{d} (1+2 M_0^{\frac{1}{2\alpha}} (1-M_0^{-1/\alpha})^{\alpha d}) \\
&\overset{\eqref{ashd-ind2}}{\leq}D_{\Gamma} (1+1/\Gamma)^{d+1}.
\end{split}
\end{equation*}
So, \eqref{ashd-ind1} has been proven.

Therefore,
\begin{equation*}
\begin{split}
\tilde{Z}_1 (\alpha d, d; 1,M_0^{1/\alpha})=\sum_{s=1}^{M_0^{1/\alpha}}s^{-\alpha d} \Delta(d,s) \overset{\eqref{ashd-ind1}}{\leq} M_0^{1/\alpha} D_\Gamma (1+1/\Gamma)^d. 
\end{split}
\end{equation*}
Hence,
\begin{equation}
\label{ashd-tildez13}
\begin{split}
\limsup_{d \to \infty} \frac{\log \tilde{Z}_1 (\alpha d, d; 1, M_0^{1/\alpha})}{d}
&\leq \limsup_{d \to \infty} \left( \frac{\log M_0^{1/\alpha} +\log D_\Gamma+d \log (1+1/\Gamma)}{d}\right) \\
&=\log (1+1/\Gamma)\leq \frac{1}{\Gamma}.\end{split}
\end{equation}
Since,
\begin{equation}
\label{ashd-tildez1split}
\begin{split}
\tilde{Z}_1 (\alpha d, d; 1,+\infty)&\leq\tilde{Z}_1 (\alpha d, d; 1, M_0^{1/\alpha})+\tilde{Z}_1 (\alpha d, d; M_0^{1/\alpha},d/\Gamma)+\tilde{Z}_1 (\alpha d, d; d/\Gamma, +\infty)\\
&\leq 3 \max \{\tilde{Z}_1 (\alpha d, d; 1, M_0^{1/\alpha}),\tilde{Z}_1 (\alpha d, d; M_0^{1/\alpha},d/\Gamma),\tilde{Z}_1 (\alpha d, d; d/\Gamma, +\infty)\}
\end{split}
\end{equation}
Therefore,
\begin{equation*}
\limsup_{d \to \infty} \frac{\log \tilde{Z}_1 (\alpha d, d)}{d} \overset{\eqref{ashd:tildez11} \wedge \eqref{ashd-tildez12} \wedge  \eqref{ashd-tildez13}\wedge \eqref{ashd-tildez1split} }{\leq} 1/\Gamma.
\end{equation*}
Since $\Gamma$ can be chosen arbitrarily large, we deduce that
\begin{equation}
\label{ashd-logtiz1}
\limsup_{d \to \infty} \frac{\log \tilde{Z}_1 (\alpha d, d)}{d} \leq 0.
\end{equation}
\end{proof}
We next pass from the radial weights $s^{-t}$ to the derivative
weights in \eqref{eq:asym-Z1}. We keep the finitely many small
squared norms separate and compare the remaining weights with those
in Proposition~\ref{prop:zkey}.
\begin{proposition}\label{prop:asym-Z1}
For any $\alpha \in (1/2,1)$,
$$
\limsup_{d \to \infty} \frac{\log {Z}_1 (\alpha d, d)}{d} \leq 0.
$$
\end{proposition}
\begin{proof}
    First, we notice that since $e_1\geq 1$, then for $|e|^2=s$,
    $$
    |e+v_{1/2}|^2 = (e_1+1/2)^2+e_2^2+\cdots+e_d^2 = |e|^2+e_1+\frac{1}{4}\geq s+\frac{5}{4}.
    $$
Therefore,
$$
\left(|e+v_{1/2}|-\frac{1}{2}\right)^{-2}\le \left(\sqrt{s+\frac{5}{4}}-\frac{1}{2}\right)^{-2}.
$$
Define 
$$
b_s:=\left(\sqrt{s+\frac{5}{4}}-\frac{1}{2}\right)^{-2}.
$$
Notice,
$$
b_1=1,\quad b_s<1\quad \text{for} \ s\geq 2\quad \text{and}\quad \lim_{s\to\infty}sb_s=1.
$$
Choose $\varepsilon>0$. Fix an integer $S_\varepsilon\geq2$ so large that
\begin{equation}\label{eq:asym-bs}
b_s<\frac{1+\varepsilon}{s}\quad \text{for all}\quad s\geq S_\varepsilon.
\end{equation}
Using the definitions of $\Delta(d,s)$ in \eqref{eq:asym-delta} and \eqref{eq:asym-Z1}, for any $\alpha \in (1/2,1)$,
$$
\begin{aligned}
Z_1(\alpha d,d)=\sum_{e \in E_d} \left(|e+v_{1/2}|-1/2\right)^{-2\alpha d}&\le \sum_{s=1}^\infty \Delta(d,s)b_s^{\alpha d}\\
&=\sum_{s=1}^{S_\varepsilon-1} \Delta(d,s)b_s^{\alpha d}+\sum_{s=S_\varepsilon}^\infty \Delta(d,s)b_s^{\alpha d}\\
&:=T_1+T_2.
\end{aligned}
$$
Using \eqref{eq:asym-bs} and the definition of $\tilde{Z}_1(t,d)$, the second term we can estimate as
$$
T_2\le (1+\varepsilon)^{\alpha d}\sum_{s=S_\varepsilon}^\infty \Delta(d,s)s^{-\alpha d}\le (1+\varepsilon)^{\alpha d}\tilde{Z}_1(\alpha d,d).
$$
Using Proposition \ref{prop:zkey},
$$
\limsup_{d \to \infty}\frac{\log{T_2}}{d}\le \limsup_{d \to \infty} \frac{\log \tilde{Z}_1 (\alpha d, d)}{d} +\alpha\log{(1+\varepsilon)}\leq \alpha\log{(1+\varepsilon)}.
$$
Now consider $T_1$. Since $S_\varepsilon$ is fixed, there are only finitely many terms in $T_1$. In addition, $\Delta(d,1)=1$ since there is only one vector with $|e|^2=1$ and $e_1\geq 1$, namely $(1,0,\dots,0)$. Lemma \ref{ashd-indlemma} shows that for fixed $s$, $\Delta(d,s)$ grows at most polynomially in $d$ (or just notice that for $|e|^2=s$ then at most $s$ coordinates are nonzero and each coordinate lies in $\{-\lfloor \sqrt{s}\rfloor,\dots, \lfloor \sqrt{s}\rfloor\}$). Thus, there exists $C_s$ such that 
$$
\Delta(d,s)\le C_sd^s. 
$$
Since $b_s<1$ for $s\geq 2$,
$$
\Delta(d,s)b_s^{\alpha d}\le  C_sd^sb_s^{\alpha d}\to 0 \quad \text{as}\quad d\to\infty.  
$$
The term corresponding to $s=1$ is equal to $1$, while all the remaining
finitely many terms tend to zero. Therefore,
$$
T_1\longrightarrow 1
\quad\text{and hence}\quad
\lim_{d \to \infty}\frac{\log{T_1}}{d}=0.
$$
Since $T_1+T_2\leq2\max\{T_1,T_2\}$, combining the results for $T_1$ and
$T_2$ and then letting $\varepsilon\downarrow0$ concludes the proof.
\end{proof}

It remains to convert this estimate into a bound for the Hausdorff
dimension. Contraction of pairs gives a uniform rate of decrease for
the pressure, which we combine with Proposition~\ref{prop:asym-Z1}
and Bowen's formula.
\begin{proof}[Proof of Theorem \ref{thm:asymptotic}]
By Proposition~\ref{prop:threshold}, $h_d\ge d/2$ and
$Z_1(t,d)<\infty$ for $t>d/2$.
We next use the $1/2$ contraction on $(X_d)_{1/2}$ to record a pressure estimate that does not require differentiability of
the pressure. By Proposition~\ref{prop:distortion-contraction}(iii) and the chain rule, for every
$n\geq1$ and every $\omega\in E_d^{2n}$,
$$
 \norm{D\phi_\omega}_\infty\leq 2^{-n}.
$$
Consequently, if $u>t>d/2$, then
$$
Z_{2n}(u,d)
=\sum_{\omega\in E_d^{2n}} \norm{D\phi_\omega}_\infty^u
\leq 2^{-n(u-t)}Z_{2n}(t,d).
$$
After taking logarithms, dividing by $2n$, and letting $n\to\infty$, we obtain
\begin{equation}\label{eq:asym-pressure-slope}
P_d(u)\leq P_d(t)-\frac{u-t}{2}\log2.
\end{equation}
Fix $\alpha\in(1/2,1)$ and put $t=\alpha d$. Since the branch
$e=(1,0,\ldots,0)$ has $ \norm{D\phi_e}_\infty=1$, we have
$Z_1(t,d)\geq1$. For any $\delta>0$, set
$$
u=t+\frac{2\log Z_1(t,d)}{\log2}+\delta>t.
$$
Using \eqref{eq:asym-pressure-slope} and
$P_d(t)\leq\log Z_1(t,d)$, we obtain
$$
P_d(u)\leq-\frac{\delta}{2}\log2<0.
$$
It follows from \eqref{eq:asym-bowen} that $h_d\leq u$.
Letting $\delta\downarrow0$ gives the uniform bound
\begin{equation}\label{eq:preslowerbd}
\frac{h_d}{d}\leq\alpha+
\frac{2\log Z_1(\alpha d,d)}{d\log2}.
\end{equation}
Proposition \ref{prop:asym-Z1} now yields
$$
\limsup_{d\to\infty}\frac{h_d}{d}\leq\alpha.
$$
Letting $\alpha\downarrow1/2$ proves
$$
\limsup_{d\to\infty}\frac{h_d}{d}\leq\frac12.
$$
And this completes the proof, since by Proposition~\ref{prop:threshold} we know that $d/2<h_d\le d$.
\end{proof}


\section{Full dimension spectrum}\label{sec:spectrum}

Recall that the dimension spectrum of the system $\mathcal S_d$ is
\[
 \DS(\mathcal S_d)
 =\{h_A:\varnothing\ne A\subseteq E_d\}.
\]
Recall that by Proposition~\ref{prop:threshold} we have $\theta_d=d/2<h_d\le d$.
To obtain the lower part of the spectrum, put
\[
 E_d':=E_d\setminus\{\e_1\},\qquad
 \mathcal S_d':=\{\phi_e:e\in E_d'\}.
\]
For every $e\in E_d'$, we have $|e|^2 \geq 2$, therefore
\[
\rho_e^2=|e|^2+e_1+\frac14\ge\frac{13}{4},
\]
and by \eqref{eq:digit-supremum}
\[
 \norm{D\phi_e}_\infty
 =(\rho_e-1/2)^{-2}
 \le\frac{4}{(\sqrt{13}-1)^2}<1.
\]
Thus $\mathcal S_d'$ is uniformly contracting. The maps extend
conformally to the common neighborhood $U=B(v_{1/2},3/4)$, where
\[
 \norm{D\phi_e(x)}
 \le\left(\frac{\sqrt{13}}2-\frac34\right)^{-2}<1
 \mbox{ for }e\in E_d', x\in U.
\]
Together with $\phi_e(X_d)\subseteq X_d$, this implies
$\phi_e(U)\subseteq U$. The open set condition follows from
Section~\ref{sec:preliminaries}.
Consequently, $\mathcal S_d'$ is a conformal iterated function system.

By \cite[Proposition~19.4.4(b)]{URM2022} $\mathcal S_d'$
has finiteness parameter $\theta_d=d/2$. Applying
\cite[Section~6]{MU1999} and \cite[Theorem~1.2]{CLU} to
$\mathcal S_d'$ therefore gives
\begin{equation}\label{eq:lower-spectrum}
 [0,\theta_d]=[0,d/2]\subseteq\DS(\mathcal S_d')
 \subseteq\DS(\mathcal S_d).
\end{equation}
The last inclusion holds because every subset of $E_d'$ is
also a subset of $E_d$.
It remains to realize each $d/2<t<h_d$, since the full alphabet
attains $h_d$.
\subsection{Replacement estimates and subsystems of prescribed dimension}
\label{sec:replacement}
In this subsection, we prove estimates for the pressure
of subsystems when adding or replacing digits.
We then use these estimates to construct subsystems with
prescribed Hausdorff dimension. More precisely, the main goal of this subsection is to prove Proposition \ref{prop:greedy}.
Our argument is inspired by, and is a natural continuation of,
our results in \cite[Section~6]{CLU}. The main difference is that here we use the exact derivative formula to compare a digit with its
replacements inside any finite composition, without introducing
a factor arising from the bounded distortion of the system.

\begin{lemma}\label{lem:context}
For any words $\omega,\tau\in E_d^*$ and any $x\in X_d$, there are
$u=u(\omega,\tau,x)\in X_d+X_d=\overline B({\e_1},1)$ and
$C=C(\omega,\tau,x)>0$, independent of the digit $e$,
such that, for every $e\in E_d$,
\begin{equation}\label{eq:context}
 \norm{D\phi_{\omega e\tau}(x)}=C|e+u|^{-2}.
\end{equation}
The empty prefix and empty suffix are allowed.
\end{lemma}
\begin{proof}
Let $z=\phi_\tau(x)\in X_d$. If $\tau=\emptyset$, this means $z=x$.
Since $\phi_{\omega e\tau}=\phi_{\omega e}\circ\phi_\tau$,
conformality and the chain rule give
\[
 \norm{D\phi_{\omega e\tau}(x)}
 =\norm{D\phi_{\omega e}(z)}\,\norm{D\phi_\tau(x)}.
\]
For a nonempty prefix $\omega$, apply the normal form
\eqref{eq:normal} to the word $\omega e$ and use
\eqref{eq:word-recursion}:
\[
\begin{aligned}
 \norm{D\phi_{\omega e}(z)}
 &=\frac1{b(\omega e)|z+v(\omega e)|^2}\\
 &=b(\omega)^{-1}|v(\omega)|^{-2}
   |e+z+S(v(\omega))|^{-2}.
\end{aligned}
\]
Substituting this expression into the preceding product gives
\[
 \norm{D\phi_{\omega e\tau}(x)}
 =b(\omega)^{-1}|v(\omega)|^{-2}\norm{D\phi_\tau(x)}
 |e+z+S(v(\omega))|^{-2}.
\]
Moreover,
\[
 |S(v(\omega))-v_{1/2}|^2
 =\frac14+\frac{1-v_1(\omega)}{|v(\omega)|^2}\le\frac14,
\]
so $S(v(\omega))\in X_d$. Take $u=z+S(v(\omega))$ and
$C=b(\omega)^{-1}|v(\omega)|^{-2}\norm{D\phi_\tau(x)}$.
For the empty prefix $\omega=\emptyset$, take $u=z$, since $\zero\in X_d$,
and $C=\norm{D\phi_\tau(x)}$.
\end{proof}

As in \cite{CLU} we will enumerate $E_d$. Recalling that
$
 \rho_e=|e+v_{1/2}|$ and $v_{1/2}=1/2\e_1,
$
we fix an enumeration $E_d=\{e^{(k)}:k\ge1\}$ satisfying
\begin{equation}
\label{eq:enumer}
 \rho_{e^{(1)}}\le\rho_{e^{(2)}}\le\cdots,
\end{equation}
with an arbitrary but fixed ordering among digits having the
same value of $\rho_e$. Since
$\norm{D\phi_e}_\infty=(\rho_e-1/2)^{-2}$, this is equivalent
to the ordering by nonincreasing derivative supremum norms
used in \cite{CLU}. For every $R>0$, there are only finitely many digits $e\in E_d$
with $\rho_e\le R$, since these satisfy $|e|\le R+1/2$.
As the enumeration is nondecreasing in $\rho_e$, it follows that
$\rho_{e^{(k)}}\to\infty$ as $k\to\infty$. Therefore,
\begin{equation}
\label{eq:dfekto0}
 \norm{D\phi_{e^{(k)}}}_\infty
 \overset{\eqref{eq:digit-supremum}}{=}
 \bigl(\rho_{e^{(k)}}-1/2\bigr)^{-2}
 \longrightarrow0.
\end{equation}

For each $k\ge1$, define
\[
 T_k:=\{e^{(j)}:j>k\}
     =E_d\setminus\{e^{(1)},\ldots,e^{(k)}\}.
\]
Hence, $T_k$ consists of all digits after $e^{(k)}$ in our enumeration.

\begin{lemma}\label{lem:replace}
Fix $t>0$ and $k$. If
\begin{equation}\label{eq:replacement}
 \sum_{f\in T_k}|f+u|^{-2t}\ge |e^{(k)}+u|^{-2t}
 \qquad\text{for every }u\in\overline B({\e_1},1),
\end{equation}
then for every finite $B\subset\{e^{(1)},\ldots,e^{(k-1)}\}$,
\begin{equation}\label{eq:pressure-replace}
 P_{B\cup T_k}(t)\ge P_{B\cup\{e^{(k)}\}}(t).
\end{equation}
\end{lemma}
\begin{proof}
We use the ideas from \cite[Section~6]{CLU}.
Set $A_-=B\cup\{e^{(k)}\}$ and $A_+=B\cup T_k$.
Fix $n\ge1$ and $x\in X_d$, and define
\[
 M_j(x)=\sum_{\omega\in A_+^j}\sum_{\tau\in A_-^{n-j}}
 \norm{D\phi_{\omega\tau}(x)}^t,\qquad 0\le j\le n,
\]
where $A^0=\{\emptyset\}$. Thus $M_j(x)$ sums the weights of all
length-$n$ words whose first $j$ digits lie in $A_+$ and whose
remaining digits lie in $A_-$. In particular, 
\[
 M_n(x)=\sum_{\omega\in A_+^n}
        \norm{D\phi_\omega(x)}^t.
\]

Fix $j\in\{1,\ldots,n\}$ and choose words
$\omega\in A_+^{j-1}$ and $\tau\in A_-^{n-j}$.
Keep these two words, and the point $x$, unchanged while varying
only the digit $f$ in position $j$. The resulting word is then
\[
 \omega f\tau
 =(\omega_1,\ldots,\omega_{j-1},f,\tau_1,\ldots,\tau_{n-j}).
\]
By Lemma~\ref{lem:context} there exist $C=C(\omega,\tau,x)>0$ and
$u=u(\omega,\tau,x)\in X_d+X_d=\overline B({\e_1},1)$, independent of $f$.
Taking $t$-th powers gives
\[
 \norm{D\phi_{\omega f\tau}(x)}^t
 =C^t|f+u|^{-2t}\mbox{ for }f\in E_d.
\]
The decompositions $A_+=B\cup T_k$ and $A_-=B\cup\{e^{(k)}\}$
are disjoint unions, since $B\cap T_k=\varnothing$ and
$e^{(k)}\notin B$. Therefore, 
\[
\begin{aligned}
 \sum_{f\in A_+}\norm{D\phi_{\omega f\tau}(x)}^t
 &=C^t\left(\sum_{f\in B}|f+u|^{-2t}
             +\sum_{f\in T_k}|f+u|^{-2t}\right)\\
 &\overset{\eqref{eq:replacement}}{\ge} C^t\left(\sum_{f\in B}|f+u|^{-2t}
             +|e^{(k)}+u|^{-2t}\right)\\
 &=\sum_{f\in A_-}\norm{D\phi_{\omega f\tau}(x)}^t.
\end{aligned}
\]

Consequently, by Tonelli's theorem
\[
\begin{aligned}
 M_{j-1}(x)
 &=\sum_{\omega\in A_+^{j-1}}\sum_{\tau\in A_-^{n-j}}
      \sum_{f\in A_-}\norm{D\phi_{\omega f\tau}(x)}^t\\
 &\le\sum_{\omega\in A_+^{j-1}}\sum_{\tau\in A_-^{n-j}}
      \sum_{f\in A_+}\norm{D\phi_{\omega f\tau}(x)}^t\\
 &=M_j(x),
\end{aligned}
\]
and as a result $M_0(x)\le M_n(x)$. Therefore,
\[
 Z_n(A_+,t)\ge M_n(x)\ge M_0(x)
 \overset{\eqref{eq:bdp}}{\ge}4^{-t}Z_n(A_-,t).
\]
Taking logarithms and dividing by $n$ we obtain
\[
 \frac1n\log Z_n(A_+,t)
 \ge\frac1n\log Z_n(A_-,t)-\frac{t\log4}{n}.
\]
Letting $n\to\infty$, the last term tends to zero and the definitions
of pressure give \eqref{eq:pressure-replace}.
\end{proof}

\begin{proposition}\label{prop:tail}
For every $d\ge2$, every $e^{(k)}$ with $\rho_{e^{(k)}}\ge R_d=2(d+4)$, and every
$0<t\le d$, inequality \eqref{eq:replacement} holds.
\end{proposition}
\begin{proof}
Put $\rho=\rho_{e^{(k)}}\ge2(d+4)\ge12$. Let
\begin{equation}\label{eq:box}
 F_{\rho}=
 \left\{
 f=(f_1,\ldots,f_d)\in E_d:
 \lceil \rho\rceil\le f_1\le\lfloor2\rho\rfloor,\quad
 |f_j|\le\lfloor \rho\rfloor\ \text{for }2\le j\le d
 \right\}.
\end{equation}
Note that every $f\in F_{\rho}$ equals $e^{(j)}$ for some $j>k$, since $\rho_f\ge f_1+1/2>\rho$ and consequently $F_{\rho} \subset T_k$.
Moreover,
\begin{equation*}
\# F_{\rho} \geq (\rho-1)(2\rho-1)^{d-1}.
\end{equation*}
Since $\rho\ge12$, we have that  $\rho-1\ge \rho/2$ and $2\rho-1\ge \rho$, therefore
\begin{equation}\label{eq:frcard}
 (\rho-1)(2\rho-1)^{d-1}
 \ge \frac \rho2\,\rho^{d-1}
 =\frac{\rho^d}{2}.
\end{equation}

If $u\in\overline B({\e_1},1)$, then $|u|\le2$ and $|u-v_{1/2}|\le3/2$.
Since $\rho=|e^{(k)}+v_{1/2}|$, the reverse triangle inequality gives
\[
 \begin{aligned}
 |e^{(k)}+u| \ge \rho-\frac32.
 \end{aligned}
\]
Moreover, $\rho\ge2(d+4)\ge12$, so $3/2\le \rho/8$. Consequently,
\begin{equation}\label{eq:eku}
 |e^{(k)}+u|\ge \rho-\frac32
 \ge \rho-\frac \rho8=\frac78\rho.
\end{equation}

We next obtain an upper bound for $|f+u|$.
By the definition of $F_\rho$ in \eqref{eq:box}, every
$f\in F_\rho$ satisfies
\[
|f|^2=f_1^2+\sum_{j=2}^d f_j^2
 \le4\rho^2+(d-1)\rho^2=(d+3)\rho^2.
\]
The triangle inequality therefore yields
 \begin{equation}
 \label{eq:pro2.3-1}
 |f+u|\le |f|+|u|\le\sqrt{d+3}\,\rho+2.
\end{equation}
Since $\rho\ge2(d+4)$ and $d\ge2$ we get
 \begin{equation*}
 \rho\bigl(\sqrt{d+4}-\sqrt{d+3}\bigr)
 =\frac{\rho}{\sqrt{d+4}+\sqrt{d+3}}\ge\frac{\rho}{2\sqrt{d+4}}\ge\frac{2(d+4)}{2\sqrt{d+4}}
 =\sqrt{d+4}>2,
 \end{equation*}
and after rearranging 
\begin{equation}
\label{eq:ratiodiff}
\sqrt{d+3}\,\rho+2\le\sqrt{d+4}\,\rho.
\end{equation}
Therefore,
\begin{equation}\label{eq:f+u}
|f+u|\overset{\eqref{eq:pro2.3-1},\,\eqref{eq:ratiodiff}}{\le}\sqrt{d+4} \,\rho.
\end{equation}
Hence, for every $f\in F_{\rho}$,
\[
 \frac{|e^{(k)}+u|}{|f+u|}
 \overset{\eqref{eq:eku},\,\eqref{eq:f+u}}{\ge}
 \frac{(7/8)\rho}{\sqrt{d+4}\,\rho}
 =\frac{7}{8\sqrt{d+4}}.
\]
Since $t>0$, raising both sides to the power $2t$ preserves
the inequality. Moreover,
\[
 0<\frac{7}{8\sqrt{d+4}}<1,
\]
so $t\le d$ implies
\[
 \left(\frac{|e^{(k)}+u|}{|f+u|}\right)^{2t}
 \ge
 \left(\frac{7}{8\sqrt{d+4}}\right)^{2t}
 \ge
 \left(\frac{7}{8\sqrt{d+4}}\right)^{2d}.
\]

Since all summands are positive and \(F_{\rho}\subset T_k\), we can estimate
\begin{equation}
\begin{split}
\label{eq:sumbeforerho}
 \sum_{f\in T_k}
 \left(\frac{|e^{(k)}+u|}{|f+u|}\right)^{2t}
 &\ge
 \sum_{f\in F_{\rho}}
 \left(\frac{|e^{(k)}+u|}{|f+u|}\right)^{2t}\ge
 \#F_{\rho}\left(\frac{7}{8\sqrt{d+4}}\right)^{2d}\overset{\eqref{eq:frcard}}{\ge}
 \frac{\rho^d}{2}
 \left(\frac{7}{8\sqrt{d+4}}\right)^{2d}.
\end{split}
\end{equation}
Using \(\rho\ge2(d+4)\) and $d \geq 2$
\begin{equation}
\label{eq:rhodnumest}
 \frac{\rho^d}{2}
 \left(\frac{7}{8\sqrt{d+4}}\right)^{2d}
 =\frac12\left(\frac{49\rho}{64(d+4)}\right)^d\ge\frac12
 \left(\frac{49\cdot2(d+4)}{64(d+4)}\right)^d=\frac12\left(\frac{49}{32}\right)^d\ge\frac12\left(\frac{49}{32}\right)^2>1.
\end{equation}
The claim now follows by \eqref{eq:sumbeforerho} and \eqref{eq:rhodnumest}.
\end{proof}

\begin{lemma}\label{lem:addition}
Let $t\ge0$, let $B \subset E_d$ be finite and nonempty, and let
$e\in E_d\setminus B$. With $\norm{D\phi_e}_\infty$ as defined above, one has
\begin{equation}\label{eq:addition}
 \lambda_{B\cup\{e\}}(t)\le\lambda_B(t)+4^t \norm{D\phi_e}_\infty^t.
\end{equation}
\end{lemma}
\begin{proof}
Fix $n\ge1$ and $j\in\{0,\ldots,n\}$. Every word $\omega\in(B\cup\{e\})^n$ containing
exactly $j$ occurrences of $e$ has a unique decomposition
\[
 \omega=\tau_0e\tau_1e\cdots e\tau_j,
\]
where each $\tau_i$ is a word over $B$, possibly empty.
Writing $n_i=|\tau_i|$, we have
\[
 n_0+\cdots+n_j=n-j,\qquad n_i\ge0.
\]
By the chain rule
\[
  \norm{D\phi_\omega}_\infty^t
 \le \norm{D\phi_e}_\infty^{tj}\prod_{i=0}^j \norm{D\phi_{\tau_i}}_\infty^t.
\]
Fix nonnegative integers $n_0,\ldots,n_j$ satisfying
$n_0+\cdots+n_j=n-j$. Using the previous
inequality we see that
\begin{equation}
\label{eq:lemadd1}
\begin{aligned}
 \sum_{\tau_0\in B^{n_0}}\cdots\sum_{\tau_j\in B^{n_j}}
 \norm{D\phi_{\tau_0e\tau_1e\cdots e\tau_j}}_\infty^t&\le \norm{D\phi_e}_\infty^{tj}
 \sum_{\tau_0\in B^{n_0}}\cdots\sum_{\tau_j\in B^{n_j}}
\prod_{i=0}^j \norm{D\phi_{\tau_i}}_\infty^t\quad\\
&= \norm{D\phi_e}_\infty^{tj}
 \prod_{i=0}^j
 \left(
 \sum_{\tau_i\in B^{n_i}} \norm{D\phi_{\tau_i}}_\infty^t
 \right)= \norm{D\phi_e}_\infty^{tj}\prod_{i=0}^j Z_{n_i}(B,t).
\end{aligned}
\end{equation}
Since $B$ is finite, \eqref{eq:partitionbound} gives
\[
 Z_{n_i}(B,t)\le4^t\lambda_B(t)^{n_i}
 \mbox{ for }n_i\ge1,
\]
and the same bound holds when $n_i=0$, because
$Z_0(B,t)=1\le4^t$. Hence,
\begin{equation}
\label{eq:lemadd2}
 \prod_{i=0}^j Z_{n_i}(B,t)
 \le4^{t(j+1)}
      \lambda_B(t)^{n_0+\cdots+n_j}
 =4^{t(j+1)}\lambda_B(t)^{n-j}.
\end{equation}

There are $\binom nj$ possible tuples
$(n_0,\ldots,n_j)$: choosing the $j$ positions occupied by $e$
uniquely determines the lengths of the intervening blocks,
and conversely. Thus,
\begin{align*}
 Z_n(B\cup\{e\},t)&=\sum_{j=0}^n  \sum_{\substack{n_0,\ldots,n_j\ge0\\
                  n_0+\cdots+n_j=n-j}}\sum_{\tau_0\in B^{n_0}}\cdots\sum_{\tau_j\in B^{n_j}}
  \norm{D\phi_{\tau_0e\tau_1e\cdots e\tau_j}}_\infty^t\\
 &\overset{\eqref{eq:lemadd1}}{\le}\sum_{j=0}^n \norm{D\phi_e}_\infty^{tj}
 \sum_{\substack{n_0,\ldots,n_j\ge0\\
                  n_0+\cdots+n_j=n-j}}
 \prod_{i=0}^j Z_{n_i}(B,t)\\
 &\overset{\eqref{eq:lemadd2}}{\le}\sum_{j=0}^n
       \binom nj4^{t(j+1)}
       \lambda_B(t)^{n-j} \norm{D\phi_e}_\infty^{tj}\\
 &=4^t\sum_{j=0}^n
       \binom nj\lambda_B(t)^{n-j}(4^t \norm{D\phi_e}_\infty^t)^j\\
 &=4^t\bigl(\lambda_B(t)+4^t \norm{D\phi_e}_\infty^t\bigr)^n.
\end{align*}
Taking $n$th roots gives
\[
 Z_n(B\cup\{e\},t)^{1/n}
 \le4^{t/n}\bigl(\lambda_B(t)+4^t \norm{D\phi_e}_\infty^t\bigr).
\]
As $n\to\infty$, the left side converges to
$\lambda_{B\cup\{e\}}(t)$ and $4^{t/n}\to1$. Therefore
\[
 \lambda_{B\cup\{e\}}(t)
 \le\lambda_B(t)+4^t \norm{D\phi_e}_\infty^t,
\]
as claimed.
\end{proof}
For the next proposition recall that if $A \subset E_d$ we denote $h_A=\dim_{\mathcal H}J_A$.
\begin{proposition}\label{prop:greedy}
Let $m\ge1$ be an integer, and put
\[
 H=\{e^{(1)},\ldots,e^{(m)}\}.
\]
Fix $t$ with $h_H<t<h_{E_d}$. Suppose that, for every
integer $k>m$ and every $u\in\overline B({\e_1},1)$,
\begin{equation}
\label{eq:rephyp}
 \sum_{j=k+1}^{\infty}|e^{(j)}+u|^{-2t}
 \ge |e^{(k)}+u|^{-2t}.
\end{equation}
Then there exists an alphabet $H\subseteq F\subseteq E_d$
with $h_F=t$.
\end{proposition}

\begin{proof}
We construct an increasing sequence of finite alphabets.
Start with $B_0=H$. For each $N\ge1$, let
\[
 A_N=B_{N-1}\cup\{e^{(m+N)}\},
\]
and define
\[
 B_N=
 \begin{cases}
 A_N,&\text{if }h_{A_N}\le t,\\
 B_{N-1},&\text{if }h_{A_N}>t.
 \end{cases}
\]
Thus the digit $e^{(m+N)}$ is accepted exactly when adjoining
it keeps the dimension at most $t$. Each digit outside $H$
is examined once. Set
\[
 F=\bigcup_{N=0}^{\infty}B_N.
\]
By construction, for all $N \ge 0$
\[
 H=B_0\subseteq B_1\subseteq B_2\subseteq\cdots,
 \qquad h_{B_N}\le t.
\]
Therefore every finite set contained in $F$ is contained in some
$B_N$ and
\[
 h_F\overset{\eqref{eq:common-bowen}}{=}
 \sup_{N\ge0}h_{B_N}\le t.
\]

It remains to rule out $h_F<t$. Suppose, towards a contradiction, that $h_F<t$.
Since $h_F<t$, Bowen's formula and \eqref{eq:slope} imply
$P_F(t)<0$. Thus, setting $\eta:=\lambda_F(t)$, we have
\[
 \lambda_F(t)=\eta<1.
\]
For every nonempty alphabet $B\subseteq F$, it holds that
$Z_n(B,t)\le Z_n(F,t)$ for all $n$, and hence
\begin{equation}
\label{eq:prop33-1}
 \lambda_B(t)\le\lambda_F(t)\le\eta.
\end{equation}

Since $\norm{D\phi_{e^{(k)}}}_\infty\overset{\eqref{eq:dfekto0}}{\to}0$ there exists an integer
$K>m$ such that
\[
 4^t \norm{D\phi_{e^{(k)}}}_\infty^t<1-\eta
 \mbox{ for }k\ge K.
\]
Therefore for an $N$ such that $m+N\ge K$,
Lemma~\ref{lem:addition} gives
\[
 \begin{aligned}
 \lambda_{A_N}(t)
 &\le\lambda_{B_{N-1}}(t)
       +4^t \norm{D\phi_{e^{(m+N)}}}_\infty^t\overset{\eqref{eq:prop33-1}}{\le}\eta+4^t \norm{D\phi_{e^{(m+N)}}}_\infty^t
 <1.
 \end{aligned}
\]
Thus $P_{A_N}(t)<0$, so Bowen's formula implies
$h_{A_N}\le t$. According to the selection rule, the digit
$e^{(m+N)}$ must therefore be accepted.

We have proved that every digit with index at least $K$
is accepted. Hence only finitely many digits are rejected.
If no digit is rejected, then $F=E_d$, contradicting
$h_F\le t<h_{E_d}$. Therefore, there is a last rejected digit, say $e^{(k)}$,
where $k>m$. Let
\[
 B=B_{k-m-1}
\]
be the accepted set immediately before this digit
was examined. Then
\[
 B\subseteq\{e^{(1)},\ldots,e^{(k-1)}\}.
\]
Since $e^{(k)}$ was rejected,
\[
 h_{B\cup\{e^{(k)}\}}>t,
\]
and therefore
\[
 P_{B\cup\{e^{(k)}\}}(t)>0.
\]

Every digit with index greater than $k$ is accepted, so
\[
 F=B\cup T_k,
 \qquad T_k=\{e^{(j)}:j>k\}.
\]
Since $k>m$, the replacement hypothesis \eqref{eq:rephyp} holds for $k$ and consequently
Lemma~\ref{lem:replace} implies that
\[
 0<P_{B\cup\{e^{(k)}\}}(t)
 \le P_{B\cup T_k}(t)
 =P_F(t)
 \le\log\eta<0,
\]
a contradiction. Thus $h_F<t$ is impossible. Combining
this with $h_F\le t$ proves $h_F=t$.
\end{proof}

\subsection{A general framework for proving that \texorpdfstring{$[d/2,h_d] \subset \DS(\mathcal S_d)$}{[d/2, h\_d] is contained in DS(S\_d)}}
\label{sec:framework}

Fix an integer $d\ge3$. In view of \eqref{eq:lower-spectrum} and
$h_{E_d}=h_d$, it remains to find a subsystem of dimension $t$ for
each $d/2<t<h_d$. To apply Proposition~\ref{prop:greedy}, we seek
a finite initial alphabet
\[
 H=\{e^{(1)},\ldots,e^{(m)}\},\qquad m\ge1,
\]
with the following two properties.
\begin{enumerate}
 \item \label{eq:prope1}$h_H<d/2$;
 \item \label{eq:prope2} for every $k>m$, every $u\in\overline B({\e_1},1)$,
 and every $0<t\le d$,
 \[
  \sum_{j=k+1}^{\infty}|e^{(j)}+u|^{-2t}
  \ge |e^{(k)}+u|^{-2t}.
 \]
\end{enumerate}
Property \eqref{eq:prope2} is the replacement inequality
\eqref{eq:replacement} required by Proposition~\ref{prop:greedy}
for every digit outside $H$ and although the construction uses it only for $d/2<t<h_d$, we prove it for all $0<t\le d$. Assuming that \eqref{eq:prope1} and \eqref{eq:prope2} have been shown, then for any
$t\in(d/2,h_d)$ we have
$
 h_H<d/2<t<h_d,
$
and the replacement inequality holds
at this exponent for every digit outside $H$.
Therefore, by Proposition~\ref{prop:greedy},  there exists an alphabet
\[
 H\subseteq F_t\subseteq E_d
 \qquad\text{with}\qquad h_{F_t}=t.
\]

We obtain \eqref{eq:prope1} from Lemma~\ref{lem:positive},
applied at exponent $d/2$. Specifically, we want a function
$g\in C(X_d)$ with $g>0$ on $X_d$ and a constant $0<\kappa<1$ such that
\begin{equation}\label{eq:framework-operator}
 \mathcal L_{H,d/2}g(x)\le\kappa g(x)
 \mbox{ for }x\in X_d.
\end{equation}
Thus Lemma~\ref{lem:positive} applies to
\eqref{eq:framework-operator} and yields
\[
 h_H<d/2.
\]
By Proposition~\ref{prop:tail}, \eqref{eq:replacement} (i.e. property \eqref{eq:prope2}) holds
 for every digit $e^{(k)}$ satisfying
\[
 \rho_{e^{(k)}}=|e^{(k)}+v_{1/2}|\ge R_d,
 \qquad R_d:=2(d+4),
\]
simultaneously for all $0<t\le d$. 
In particular, if we choose
\[
 H=H_d:=\{e\in E_d:\rho_e<R_d\},
\]
then \eqref{eq:prope2} holds for every digit outside $H$.
If we choose a smaller initial alphabet $H\subset H_d$,
we must additionally verify \eqref{eq:prope2} for the finitely many
digits in $H_d\setminus H$.

In the following subsections we implement this framework with
different choices of $H$ and $g$.
For $d\ge42$, we take $H=H_d$ and
$g(x)=1+|x+\e_1|^{-d}$; it then remains to establish \eqref{eq:framework-operator}, since \eqref{eq:prope2} holds.
For $3\le d\le41$, we use smaller initial alphabets
$H=A_C\subset H_d$, defined in \eqref{all:eq:alphabet}, and positive
functions of the form
\[
 g(x)=\left(\frac{s}{|x+s\e_1|}\right)^d,
 \qquad s>0.
\]
The parameters $C$ and $s$ are chosen separately in each dimension.
In that range, we need to verify both \eqref{eq:framework-operator}
and the additional finitely many inequalities from \eqref{eq:prope2}
for the digits in $H_d\setminus A_C$.

\subsection{The case \texorpdfstring{\(d\ge42\)}{d >= 42}}\label{sec:large}

\noindent
Fix an integer $d\ge42$ and consider the finite initial alphabet
\[
 H_d=\{e\in E_d:\rho_e<2(d+4)\}.
\]
Write $m_d=\#H_d$, so that
$H_d=\{e^{(1)},\ldots,e^{(m_d)}\}$.
By Proposition~\ref{prop:tail} we know that 
\eqref{eq:replacement} holds for every $k>m_d$ and every $0<t\le d$.
Thus, to apply Proposition~\ref{prop:greedy}, it remains to prove
\[
 h_{H_d}<d/2.
\]

We obtain this dimension bound from
Lemma~\ref{lem:positive}, applied at exponent $d/2$.
Specifically, we will use the positive continuous function
\[
 g(x)=1+|x+\e_1|^{-d},\qquad x\in X_d,
\]
and prove that
$\mathcal L_{H_d,d/2}g\le\kappa_d g$ on $X_d$
for some $0<\kappa_d<1$.
Note that, since $x_1\ge0$ for $x\in X_d$, we have $|x+\e_1|\ge1$, and therefore
\[
 1\le g(x)\le2, \mbox{ for }x\in X_d.
\]

We will treat the digit ${\e_1}\in H_d$ separately because
$\norm{D\phi_{\e_1}}_\infty=1$. For $x\in X_d$,
\begin{equation*}
\begin{split}
 \mathcal L_{\{\e_1\},d/2}g(x)
 &=|x+\e_1|^{-d}g(\phi_{\e_1}(x))\\
 &=|x+\e_1|^{-d}
  +|x+\e_1|^{-d}|\phi_{\e_1}(x)+\e_1|^{-d}.
  \end{split}
\end{equation*}
The second term equals $\|D\phi_{\e_1\e_1}(x)\|^{d/2}$ because, by the chain rule,
\begin{align*}
 \|D\phi_{\e_1\e_1}(x)\|=\|D\phi_{\e_1}(\phi_{\e_1}(x))\|\,\|D\phi_{\e_1}(x)\|=|\phi_{\e_1}(x)+\e_1|^{-2}|x+\e_1|^{-2}.
\end{align*}
Thus,
\begin{equation}
\label{eq:transfonlya}
 \mathcal L_{\{\e_1\},d/2}g(x)
 =|x+\e_1|^{-d}+\|D\phi_{\e_1\e_1}(x)\|^{d/2} \overset{\eqref{eq:2ldist}}{\le}|x+\e_1|^{-d}+2^{-d}.
\end{equation}
Moreover,
\begin{equation}
\label{eq:lhddstmasddef}
\begin{split}
 \mathcal L_{H_d\setminus\{\e_1\},d/2}g(x)
 &=\sum_{e\in H_d\setminus\{\e_1\}}
   |x+e|^{-d}g(\phi_e(x))
 \le2\sum_{e\in H_d\setminus\{\e_1\}}\norm{D\phi_e}_\infty^{d/2}=2 \Sigma_d,
\end{split}
\end{equation}
where $\Sigma_d:=\sum_{e\in H_d\setminus\{\e_1\}}\norm{D\phi_e}_\infty^{d/2}$.

Combining the two parts of the transfer operator gives
\begin{equation}
\begin{split}
\label{eq:lhdd2}
 \mathcal L_{H_d,d/2}g(x)
 &=\mathcal L_{\{\e_1\},d/2}g(x)
   +\mathcal L_{H_d\setminus\{\e_1\},d/2}g(x)\\
 &\overset{\eqref{eq:transfonlya} \wedge 
\eqref{eq:lhddstmasddef}}{\le} |x+\e_1|^{-d}+2^{-d}+2\Sigma_d\\
 &=\bigl(1+|x+\e_1|^{-d}\bigr)
   -\bigl(1-2^{-d}-2\Sigma_d\bigr)\\
 &=g(x)-\delta_d,
 \end{split}
\end{equation}
where 
\[
 \delta_d:=1-2^{-d}-2\Sigma_d.
\]
Assume for the moment that $\delta_d>0$, and let
$\kappa_d:=1-\delta_d/2$. Since $g(x)\le2$ and $\delta_d>0$,
\begin{equation}
\label{eq:gkgbd}
 g(x)-\delta_d
 \le g(x)-\frac{\delta_d}{2}g(x)
 =\left(1-\frac{\delta_d}{2}\right)g(x).
\end{equation}
Consequently, 
we obtain
\[
 \mathcal L_{H_d,d/2}g \overset{\eqref{eq:lhdd2} \wedge \eqref{eq:gkgbd}}{\le}\kappa_d g.
\]
Moreover,
\[
 0<\delta_d
 =1-2^{-d}-2\Sigma_d
 \le1-2^{-d}<1,
\]
and hence
\[
 \frac12<\kappa_d<1.
\]
Under the assumption $\delta_d>0$, Lemma~\ref{lem:positive}
therefore yields $h_{H_d}<d/2$. It consequently suffices to
prove that $\delta_d>0$.

In this section we will prove that for $d \geq 42$
\begin{equation}
\label{eq:sdbound}
 \Sigma_d=\sum_{e\in H_d\setminus\{\e_1\}}\norm{D\phi_e}_\infty^{d/2}<\frac{23}{50}.
\end{equation}
Once this estimate is established, it implies
$\delta_d>2/25-2^{-d}>0$ (and thus $h_{H_d}<d/2$) and we are done.

First note that for $q=|e|^2, e \in E_d$, we have
$|e+v_{1/2}|^2=q+e_1+1/4$ and hence
\[
\begin{aligned}
 |e+v_{1/2}|^2-\left(\frac12+2\sqrt{\frac q5}\right)^2
 &=q+e_1+\frac14
   -\left(\frac14+2\sqrt{\frac q5}+\frac{4q}{5}\right)\\
 &=\frac q5-2\sqrt{\frac q5}+e_1\\
 &=\left(\sqrt{\frac q5}-1\right)^2+(e_1-1)\ge0,
\end{aligned}
\]
thus
\[
 |e+v_{1/2}|-\frac12\ge2\sqrt{\frac q5}>0.
\]
Consequently,
\begin{equation}
\label{eq:rebd}
 \norm{D\phi_e}_\infty^{d/2}
 =\left(|e+v_{1/2}|-\frac12\right)^{-d}
 \le\left(2\sqrt{\frac q5}\right)^{-d}
 =\left(\frac5{4q}\right)^{d/2}.
\end{equation}

To prove \eqref{eq:sdbound}, we group the digits
$e\in H_d\setminus\{\e_1\}$ according to their squared norm $q=|e|^2$.
The only digit in $E_d$ with squared norm one is ${\e_1}$, so all
digits in this sum have $q\ge2$. We consider the cases
$2\le q\le7$ and $q\ge8$ separately.
For fixed small $q$, direct counting gives a polynomial bound in $d$
for the number of digits, which can be combined with the exponential
decay in \eqref{eq:rebd}. As $q$ increases, this counting bound becomes
too large, so we use a theta function estimate to bound the contribution
of each squared norm uniformly in $q$. The latter estimate is too weak for the smallest values of $q$,
and $q=8$ provides a convenient cutoff.

\subsubsection{The terms \texorpdfstring{$2\le q\le7$}{2 <= q <= 7}}

Fix an integer $2\le q\le7$. We seek an upper bound for
\[
 M_d(q):=\#\{e\in H_d:|e|^2=q\}.
\]
Write
\[
 e=(e_1,z),\qquad
 z=(z_1,\ldots,z_{d-1})\in\mathbb Z^{d-1}.
\]
Since $e_1\ge1$ and
\[
 e_1^2+|z|^2=q\le7,
\]
we have $1\le e_1\le\sqrt7<3$. Thus $e_1$ has at most two
possible values, namely $1$ and $2$.

For each fixed $e_1\in\{1,2\}$ and every digit
$e=(e_1,z)\in H_d$ with $|e|^2=q$, we have
$
 |z|^2=q-e_1^2\le q-1
$
and consequently
\[
 \|z\|_1:=\sum_{i=1}^{d-1}|z_i|
 \le\sum_{i=1}^{d-1}z_i^2
 =|z|^2
 \le q-1.
\]
Let $\varepsilon_1,\ldots,\varepsilon_{d-1}$ be the standard
basis vectors of $\mathbb R^{d-1}$, and put
\[
 \mathcal V:=\{0,\pm\varepsilon_1,\ldots,\pm\varepsilon_{d-1}\}.
\]
Then
\[
 \#\mathcal V=1+2(d-1)=2d-1.
\]
Define
\[
 D_q:=\{z\in\mathbb Z^{d-1}:\|z\|_1\le q-1\}.
\]
We construct a function
\[
 \Psi:D_q\longrightarrow\mathcal V^{q-1}
\]
as follows.

For $z\in D_q$, $\Psi(z)$ consists  of consecutive blocks indexed
by $i=1,\ldots,d-1$. The $i$th block consists of $|z_i|$
copies of $\operatorname{sgn}(z_i)\varepsilon_i$ and is empty
when $z_i=0$. Hence the sum of all entries written so far is
\[
 \sum_{i=1}^{d-1}z_i\varepsilon_i=z,
\]
and their number is
\[
 \sum_{i=1}^{d-1}|z_i|=\|z\|_1\le q-1.
\]
We then append $q-1-\|z\|_1$ zero vectors, obtaining a sequence
of exactly $q-1$ entries, and we define
\[
 \Psi(z):=(s_1(z),\ldots,s_{q-1}(z)).
\]
The prescribed order and the 
number of zeros determine $\Psi(z)$ uniquely. For example, if
\[
 e=(1,2,-1,0,\ldots,0),
\]
then $q=|e|^2=1+4+1=6$. If we want to find $\Psi (z)$ for $z=(2,-1,0,\ldots,0)$, we see that
$\Psi (2,-1,0,\ldots,0)=(\varepsilon_1,\varepsilon_1,-\varepsilon_2,0,0),$
because we appended two zeros  since $q-1=5$. 

For every $z\in D_q$,
\[
 \sum_{\ell=1}^{q-1}s_{\ell}(z)=z.
\]
Consequently, if $\Psi(z)=\Psi(w)$, then
\[
 z=\sum_{\ell=1}^{q-1}s_{\ell}(z)
  =\sum_{\ell=1}^{q-1}s_{\ell}(w)=w.
\]
Thus $\Psi$ is injective.

Each position in a sequence from $\mathcal V^{q-1}$ has
$2d-1$ possible entries, so
$
 \#\mathcal V^{q-1}=(2d-1)^{q-1}.
$
Note also that,
\[
 \{e\in H_d:|e|^2=q\}\subseteq\{1,2\}\times D_q.
\]
Moreover, the function
\[
 \Phi:\{1,2\}\times D_q
       \longrightarrow\{1,2\}\times\mathcal V^{q-1},
 \qquad
 \Phi(k,z):=(k,\Psi(z)),
\]
is injective because $\Psi$ is injective. Since
\[
 \{e\in H_d:|e|^2=q\}\subseteq\{1,2\}\times D_q
\]
and $\Psi:D_q\to\mathcal V^{q-1}$ is injective, we have
\[
 M_d(q)
 \le\#\bigl(\{1,2\}\times\mathcal V^{q-1}\bigr)
 =2(2d-1)^{q-1}
 \le2(2d)^{q-1}.
\]
Therefore,
\begin{equation}\label{eq:L}
\begin{aligned}
 \sum_{\substack{e\in H_d\\2\le |e|^2\le7}}\norm{D\phi_e}_\infty^{d/2}
 &\overset{\eqref{eq:rebd}}{\le}\sum_{q=2}^{7}M_d(q)
       \left(\frac5{4q}\right)^{d/2}\\
 &\le\sum_{q=2}^{7}2(2d)^{q-1}
       \left(\frac5{4q}\right)^{d/2}
 =:L_d.
\end{aligned}
\end{equation}

\subsubsection{The terms \texorpdfstring{$q\ge8$}{q >= 8}}
For every integer $q\ge0$, let
\[
 C_d(q)=\#\{z\in\mathbb Z^d:|z|^2=q\},
\]
and, for $s>0$, define
\[
 \Theta(s):=\sum_{k\in\mathbb Z}\exp(-s k^2).
\]
This series converges for every $s>0$, since
$\exp(-s k^2)\le\exp(-s|k|)$ for every integer $k$.
Expanding the product of $d$ copies of this series gives
\begin{align*}
 \Theta(s)^d
 &=\prod_{i=1}^d
   \left(\sum_{z_i\in\mathbb Z}\exp(-s z_i^2)\right)=\sum_{(z_1,\ldots,z_d)\in\mathbb Z^d}
   \exp\left(-s\sum_{i=1}^d z_i^2\right)\\
 &=\sum_{m=0}^{\infty}C_d(m)\exp(-sm).
\end{align*}
All terms are nonnegative, so keeping only the term with $m=q$
yields
\[
 \Theta(s)^d\ge C_d(q)\exp(-sq).
\]
Consequently,
\begin{equation}
\label{eq:ndqbd}
 C_d(q)\le\exp(sq)\Theta(s)^d
 \mbox{ for }s>0.
\end{equation}

Now fix an integer $q\ge8$. There are at most $C_d(q)$ digits
in $H_d$ with squared norm $q$. Hence
\begin{align*}
 \sum_{\substack{e\in H_d\\|e|^2=q}}\norm{D\phi_e}_\infty^{d/2}
 &\overset{\eqref{eq:rebd}}{\le} C_d(q)
       \left(\frac{5}{4q}\right)^{d/2}\overset{\eqref{eq:ndqbd}}{\le} \exp(sq)\Theta(s)^d
       \left(\frac{5}{4q}\right)^{d/2}.
\end{align*}
Letting $s=\frac{d}{2q}$ we obtain
\begin{equation}\label{eq:theta-coeff}
 \begin{aligned}
 \sum_{\substack{e\in H_d\\|e|^2=q}}\norm{D\phi_e}_\infty^{d/2}
 &\le \exp(d/2)
       \left(\frac{5}{4q}\right)^{d/2}
       \Theta\!\left(\frac{d}{2q}\right)^d=\left[
     \sqrt{\frac{5\mathrm e}{4q}}\,
     \Theta\!\left(\frac{d}{2q}\right)
   \right]^d.
 \end{aligned}
\end{equation}

We will use the following estimates for $\Theta$:
\begin{equation}\label{eq:theta}
 \Theta(s)<\begin{cases}\frac{11}{10}\sqrt{\frac{\pi}{s}}&\mbox{ for }0<s\le\pi \\
 \frac{11}{10}&\mbox{ for }s\ge\pi.
 \end{cases}
\end{equation}
First, $\Theta$ is strictly decreasing: if $0<s_1<s_2$, then
\[
 \Theta(s_1)-\Theta(s_2)
 =2\sum_{k=1}^{\infty}
   \bigl(\exp(-s_1k^2)-\exp(-s_2k^2)\bigr)
 \ge2\bigl(\exp(-s_1)-\exp(-s_2)\bigr)>0.
\]
For $s\ge\pi$, monotonicity and $k^2\ge k$ for $k\ge1$ give
\[
 \Theta(s)\le\Theta(\pi)
 \le1+2\sum_{k=1}^{\infty}\exp(-\pi k)
 =1+\frac{2}{\exp(\pi)-1}
 <\frac{11}{10}
 \mbox{ for } s\ge\pi,
\]
where the last inequality uses $\exp(\pi)>21$.
For $0<s\le\pi$, the Jacobi transformation formula
\cite[Theorem~3.8, p.~38]{BD} then gives
\[
 \Theta(s)
 =\sqrt{\frac{\pi}{s}}\,
   \Theta\!\left(\frac{\pi^2}{s}\right)
 <\frac{11}{10}\sqrt{\frac{\pi}{s}},
\]
because $\pi^2/s\ge\pi$.

We will now use \eqref{eq:theta} to show that for $s=d/(2q)$ and $q\ge8$,
\begin{equation}
\label{eq:541thetas}
 \frac{5\mathrm e}{4q}\Theta(s)^2<\frac58.
\end{equation}
If $s\ge\pi$, then $\Theta(s)<11/10$. Since $q\ge8$ and
$\mathrm e<11/4$,
\begin{align*}
 \frac{5\mathrm e}{4q}\Theta(s)^2
 &<\frac{5(11/4)}{4\cdot8}\frac{121}{100}
 =\frac{6655}{12800}<\frac58.
\end{align*}
If $s\le\pi$, then
$\Theta(s)<(11/10)\sqrt{\pi/s}$. Substituting
$s=d/(2q)$ and using that $\mathrm e<11/4$, $\pi<22/7$, and $d\ge42$ we get
\begin{align*}
 \frac{5\mathrm e}{4q}\Theta(s)^2
 &<\frac{5\mathrm e}{4q}\frac{121}{100}
   \frac{2\pi q}{d}
 =\frac{121\mathrm e\pi}{40d}<\frac58.
\end{align*}
Therefore,
\[
 \sum_{\substack{e\in H_d\\|e|^2=q}}\norm{D\phi_e}_\infty^{d/2}
 \overset{\eqref{eq:theta-coeff} \wedge \eqref{eq:541thetas}}{\le}\left(\frac58\right)^{d/2}
 \mbox{ for }q\ge8.
\]

It remains to bound the number of values of $q$ that can occur. Recall that
\[
 H_d=\{e\in E_d:|e+v_{1/2}|<R_d\},
 \qquad R_d=2(d+4).
\]
Since $v_{1/2}=(1/2,0,\ldots,0)$ and $e_1\ge1$, we have
\[
 |e+v_{1/2}|^2=|e|^2+e_1+\frac14>|e|^2.
\]
Hence every $e\in H_d$ satisfies
\[
 q=|e|^2<|e+v_{1/2}|^2<R_d^2
 <(2d+9)^2.
\]
In particular, any integer $q\ge8$ occurring in the sum belongs
to
\[
 \{8,9,\ldots,(2d+9)^2-1\},
\]
a set containing $(2d+9)^2-8$ integers. Summing the preceding
bound over these possible values of $q$, we conclude that
\begin{equation}\label{eq:U}
 \begin{aligned}
 \sum_{\substack{e\in H_d\\|e|^2\ge8}}\norm{D\phi_e}_\infty^{d/2}
 &=\sum_{q=8}^{(2d+9)^2-1}
   \sum_{\substack{e\in H_d\\|e|^2=q}}\norm{D\phi_e}_\infty^{d/2}\le\bigl((2d+9)^2-8\bigr)
      \left(\frac58\right)^{d/2}\\
 &\le(2d+9)^2\left(\frac58\right)^{d/2}
 =:U_d.
 \end{aligned}
\end{equation}

\subsubsection{The resulting strict bound}
We first show that $L_d$ and $U_d$ decrease with $d$.
Their defining formulas also make sense for real $d>0$; we use
these real extensions to prove monotonicity.
Recall that the logarithmic derivative of a positive differentiable
function $F$ is $(\log F)'=F'/F$, and it has the same sign as $F'$ because $F>0$. In particular,
\[
 (\log F)'(x)=\frac{F'(x)}{F(x)}<0
 \quad\Longrightarrow\quad
 F'(x)<0.
\]
We'll use logarithmic derivatives to simplify calculations. 

For each $q\in\{2,\ldots,7\}$, define
\[
 F_q(x):=2(2x)^{q-1}
          \left(\frac{5}{4q}\right)^{x/2},
 \qquad x>0.
\]
Thus, recalling \eqref{eq:L},
\[
 L_d=\sum_{q=2}^7 F_q(d).
\]
Taking logarithms and differentiating, we obtain
\begin{align*}
 \log F_q(x)
 &=\log2+(q-1)\log(2x)+\frac{x}{2}\log\frac{5}{4q},\\
 \frac{F_q'(x)}{F_q(x)}
 &=\frac{q-1}{x}+\frac12\log\frac{5}{4q}.
\end{align*}
Since $2\le q\le7$, we have $q-1\le6$ and $5/(4q)\le5/8$.
The inequality $\log y\le y-1$ for $y>0$ gives
\[
 \log\frac58\le\frac58-1=-\frac38.
\]
Therefore, for $x\ge42$,
\begin{equation*}
\begin{split}
 \frac{F_q'(x)}{F_q(x)}
 &\le\frac6x+\frac12\log\frac58
 \le\frac6x-\frac3{16}
 \le\frac6{42}-\frac3{16}
 =-\frac5{112}<0.
 \end{split}
\end{equation*}
Since $F_q(x)>0$, it follows that $F_q'(x)<0$.
Thus every summand in $L_d$ decreases on $[42,\infty)$, and hence
so does their sum. In particular,
\[
 L_d\le L_{42}\mbox{ for }d\ge42.
\]

Similarly, define
\[
 U(x):=(2x+9)^2\left(\frac58\right)^{x/2},
 \qquad x>0,
\]
so that $U(d)=U_d$ by \eqref{eq:U}. We have
\[
 \log U(x)=2\log(2x+9)+\frac{x}{2}\log\frac58,
\]
and therefore
\[
 \frac{U'(x)}{U(x)}
 =\frac4{2x+9}+\frac12\log\frac58.
\]

Using $4/(2x+9)\le2/x$ and the preceding bound for
$\log(5/8)$, we obtain, for $x\ge42$,
\[
 \frac{U'(x)}{U(x)}
 \le\frac2x-\frac3{16}
 \le\frac2{42}-\frac3{16}
 =-\frac{47}{336}<0.
\]
Thus $U$ also decreases on $[42,\infty)$, and
\[
 U_d\le U_{42}\qquad(d\ge42).
\]

At $d=42$, 
\begin{equation}\label{eq:rational}
 L_{42}=\sum_{q=2}^7 2\cdot84^{q-1}
\left(\frac5{4q}\right)^{21}<\frac1{100},
 \mbox{ and }
U_{42}=93^2\left(\frac58\right)^{21}<\frac9{20}.
\end{equation}
Therefore, for $d \geq 42$
\begin{equation*}
 \Sigma_d
\le L_d+U_d\le L_{42}+U_{42}\overset{\eqref{eq:rational}}{<}\frac1{100}+\frac9{20}
 =\frac{23}{50},
\end{equation*}
and this proves \eqref{eq:sdbound}. 

Thus $h_{H_d}<d/2$, and the argument of Subsection~\ref{sec:framework}
gives $\DS(\mathcal S_d)=[0,h_d]$ for every $d\ge42$.

\subsection{The case \texorpdfstring{\(3\le d\le41\)}{3 <= d <= 41}}\label{sec:finite}\label{subsec:lattice-counts}
For each dimension $3\le d\le41$, we choose a finite initial
alphabet $A_C$ and use a suitable positive function to prove
$h_{A_C}<d/2$.
We then verify the replacement inequalities for all digits outside
$A_C$, using Proposition~\ref{prop:tail} for sufficiently large
digits and finite computations with exact arithmetic for the
remaining cases.
The symmetries of the lattice reduce the required estimates to
inequalities in one or two real variables.
Proposition~\ref{prop:greedy} then completes the proof of full spectrum.

We let
\[
 \nu(e)=k^2+k+|z|^2\mbox{ for }e=(k,z)\in\N\times\Z^{d-1}.
\]
Recalling that $\rho_e=|e+v_{1/2}|$ and
$v_{1/2}=(1/2,0,\ldots,0)$, for $e=(k,z)\in E_d$ we have
\[
 \begin{aligned}
 \rho_e^2
 &=|e+v_{1/2}|^2
   =\left(k+\frac12\right)^2+|z|^2\\
 &=k^2+k+|z|^2+\frac14
   =\nu(e)+\frac14.
 \end{aligned}
\]
Thus the enumeration defined in \eqref{eq:enumer} is also
nondecreasing in $\nu(e)$, with the same fixed ordering among
digits having equal values of $\nu(e)$. Put
\begin{equation}\label{all:eq:alphabet}
 A_C=\{e:\nu(e)<C\},\qquad n=d-1.
\end{equation}
By the discussion above, each $A_C$ is a finite initial segment.

Recall that for nonnegative integers $n$ and $q$ we let
\[
 C_n(q):=\#\{z\in\mathbb Z^n:|z|^2=q\}.
\]
The set $\mathbb Z^0$ consists of a single empty tuple, whose
squared norm is the empty sum, equal to zero. Thus
$C_0(0)=1$ and $C_0(q)=0$ for $q>0$. For $ z \in \mathbb Z^{n+1}$ we write
\[
 z=(y,m),\qquad y\in\mathbb Z^n,\quad m\in\mathbb Z.
\]
Then
\[
 |z|^2=q
 \quad\Longleftrightarrow\quad
 |y|^2+m^2=q.
\]
Since $|y|^2\ge0$, the last coordinate must satisfy
\[
 |m|\le\lfloor\sqrt q\rfloor.
\]
For each fixed such $m$
\[
 |y|^2=q-m^2,
\]
so there are exactly $C_n(q-m^2)$ choices for $y$.
Different values of $m$ give disjoint sets of vectors. Therefore,
\[
 C_{n+1}(q)
 =\sum_{m=-\lfloor\sqrt q\rfloor}^{\lfloor\sqrt q\rfloor}
   C_n(q-m^2)=C_n(q)+
   2\sum_{\ell=1}^{\lfloor\sqrt q\rfloor}C_n(q-\ell^2).
\]
When $q=0$, the sum is empty and equals zero, giving
$C_{n+1}(0)=C_n(0)=1$.
We stress that $\Delta(d,s)$, defined in \eqref{eq:asym-delta},
counts the vectors $e\in E_d=\N\times\Z^{d-1}$ with
$|e|^2=s$, while $C_{d-1}(q)$ counts all vectors
$z\in\Z^{d-1}$ with $|z|^2=q$.

\subsubsection{Positive test functions and pressure}
For $s>0$ and $t>0$ define
\begin{equation}\label{all:eq:test}
 g_{s,t}(x)=\left(\frac{s}{|x+s\e_1|}\right)^{2t}.
\end{equation}
Since $x\in X_d$ we know that $x_1\ge0$ and $|x|\le1$. Moreover,
\[
 |x+s\e_1|^2
 =(x_1+s)^2+\sum_{j=2}^d x_j^2
 \ge s^2,
\]
and thus $|x+s\e_1|\ge s$. On the other hand,
the triangle inequality and $|\e_1|=1$ give
\[
 |x+s\e_1|\le |x|+s|\e_1|\le1+s.
\]
Combining these estimates, we obtain
\[
 \frac{s}{s+1}\le\frac{s}{|x+s\e_1|}\le1.
\]
By the definition of $g_{s,t}$, this gives
\begin{equation}\label{all:eq:positive}
 \left(\frac{s}{s+1}\right)^{2t}
 \le g_{s,t}(x)
 \le1
 \mbox{ for }x\in X_d.
\end{equation}

We will now show that
\begin{equation}\label{all:eq:operator}
 \begin{aligned}
 \mathcal L_{A_C,t}g_{s,t}(x)
=\sum_{e\in A_C}|x+e+\e_1/s|^{-2t} \mbox{ for }x\in X_d.
 \end{aligned}
\end{equation}
To see this, fix $x\in X_d$ and $e\in A_C$, and set $w=x+e$.
Then $w_1\ge1$. Since $S(s\e_1)=\e_1/s$, applying
\eqref{eq:inv} with $z=w$ and $y=s\e_1$ gives
\begin{equation}
\label{eq:invident}
\begin{split}
 |w|^2|S(w)+s\e_1|^2
 =s^2|w+\e_1/s|^2.
\end{split}
\end{equation}
Since $\phi_e(x)=S(x+e)$,
\begin{align*}
 \mathcal L_{A_C,t}g_{s,t}(x)
 &=\sum_{e\in A_C}
   |x+e|^{-2t}g_{s,t}(\phi_e(x))=\sum_{e\in A_C}
   |x+e|^{-2t}
   \frac{s^{2t}}{|S(x+e)+s\e_1|^{2t}}\\
   &=\sum_{e\in A_C}
   \left(
    \frac{s^2}
         {|x+e|^2|S(x+e)+s\e_1|^2}
   \right)^t\overset{\eqref{eq:invident}}{=}\sum_{e\in A_C}
   \left(\frac{s^2}{s^2|x+e+\e_1/s|^2}\right)^t\\
 &=\sum_{e\in A_C}|x+e+\e_1/s|^{-2t},
\end{align*}
and \eqref{all:eq:operator} has been proven.

Note that if the sum in \eqref{all:eq:operator} is at most \(\kappa g_{s,t}\) on \(X_d\), with
\(0<\kappa<1\), the bounds \eqref{all:eq:positive} satisfy the hypotheses
of Lemma~\ref{lem:positive}. Therefore,
\begin{equation}\label{all:eq:head-conclusion}
 h_{A_C}<t.
\end{equation}

\subsubsection{An upper bound for the contribution of lattice shells}

Put $n=d-1\ge1$.
For $x\in X_d$, let
\begin{equation}
\label{eq:denotex}
 x=(y,x'),\qquad y=x_1,\qquad x'\in\mathbb R^n,
 \qquad r=|x'|.
\end{equation}
Since $X_d=\overline B({\e_1}/2,1/2)$, we have
\[
 x\in X_d
 \quad\Longleftrightarrow\quad
 \left(y-\frac12\right)^2+|x'|^2\le\frac14.
\]
Let
\[
 \mathcal D
 :=\left\{
 \left(x_1,\sqrt{x_2^2+\cdots+x_d^2}\right):
 (x_1,\ldots,x_d)\in X_d
 \right\},
\]
and note that
\begin{equation}
\label{eq:dcal}
\mathcal D=\left\{(y,r)\in\mathbb R^2:
   0\le y\le1,\quad 0\le r,\quad r^2\le y(1-y)
 \right\}.
\end{equation}
To see this let $(y,r)\in\mathcal D$. By definition, there exists
$x'\in\mathbb R^{d-1}$ such that $(y,x')\in X_d$ and $|x'|=r$. Since $X_d=\overline B({\e_1}/2,1/2)$,
\[
 \left(y-\frac12\right)^2+r^2\le\frac14.
\]
Rearranging gives
\[
 r^2
 \le\frac14-\left(y-\frac12\right)^2
 =y-y^2
 =y(1-y),
\]
which implies $0\le y\le1$.

Conversely, suppose that
\[
 0\le y\le1,\qquad r\ge0,\qquad r^2\le y(1-y).
\]
Set $x=(y,r,0,\ldots,0)\in\mathbb R^d$. Then
\[
 \left|x-\frac {\e_1}2\right|^2
 =\left(y-\frac12\right)^2+r^2
 \le\left(y-\frac12\right)^2+y(1-y)
 =\frac14.
\]
Thus $x\in X_d$. Its first coordinate is $y$, and the Euclidean
norm of its remaining coordinates is $r$, so $(y,r)\in\mathcal D$.
This proves \eqref{eq:dcal}.

For integers $k\ge1$ and $q\ge0$, define
\[
 \mathcal S_{k,q}
 :=\{(k,z):z\in\mathbb Z^n,\ |z|^2=q\}.
\]
We call this finite set a \textit{shell}. Note that
$\#\mathcal S_{k,q}=C_n(q)$, and for every
$(k,z)\in\mathcal S_{k,q}$ we have
\[
 \nu(k,z)=k^2+k+q.
\]
Therefore, either the entire shell belongs to $A_C=\{e:\nu(e)<C\}$ or none of it does. We estimate separately the contribution of each shell to
the sum in \eqref{all:eq:operator}.

Now fix $s,t>0$ and integers $k\ge1$, $q\ge0$ with
$C_n(q)>0$, and put $b=1/s$.
For $0\le y\le1$ and $r\ge0$, define
\begin{equation}\label{eq:auxiliary-functions}
 A_{k,q}(y,r):=(k+b+y)^2+q+r^2,
 \qquad B_q(r):=2\sqrt q\,r.
\end{equation}
For $x=(y,x')\in X_d$, these functions are evaluated at
$y=x_1$ and $r=|x'|$. Thus their dependence on $x$ is
explicitly $A_{k,q}(x_1,|x'|)$ and $B_q(|x'|)$.
For $z\in\mathbb Z^n$ with $|z|^2=q$, we have
\begin{align*}
 |x+(k,z)+b\e_1|^2
 &=(k+b+y)^2+|x'+z|^2\\
 &=(k+b+y)^2+r^2+q+2z\cdot x'
 =A_{k,q}(y,r)+2z\cdot x'.
\end{align*}
With $x$, $k$, and $q$ fixed, abbreviate
\[
 A:=A_{k,q}(y,r),\qquad B:=B_q(r),\qquad
 Z(z):=2z\cdot x'.
\]
These abbreviations will be used only in the proof of the
shell estimate below.
Then
\begin{equation}
\label{eq:a+z}
 |x+(k,z)+b\e_1|^{-2t}=(A+Z(z))^{-t}.
\end{equation}
The Cauchy--Schwarz inequality gives
\begin{equation}
\label{eq:zbound}
 |Z(z)|\le2|z||x'|=B.
\end{equation}
Moreover,
\[
 A-B=(k+b+y)^2+(\sqrt q-r)^2>0,
\]
because $k\ge1$, $b>0$, and $y\ge0$. Thus $A>B\ge0$.

For $A>B\ge0$, define
\begin{equation}\label{all:eq:majorant}
 \Phi_{n,t}(A,B)
 :=\left(1-\frac1n\right)A^{-t}
   +\frac{(A-B)^{-t}+(A+B)^{-t}}{2n}.
\end{equation}
We claim that
\begin{equation}\label{all:eq:shell-upper}
 \sum_{\substack{z\in\mathbb Z^n\\|z|^2=q}}
 |x+(k,z)+b\e_1|^{-2t}
 \le C_n(q)\Phi_{n,t}\bigl(A_{k,q}(y,r),B_q(r)\bigr).
\end{equation}
Thus $\Phi_{n,t}\bigl(A_{k,q}(y,r),B_q(r)\bigr)$ bounds the
average contribution of a digit in the shell.

To prove the claim, let $\mathbb E_q$ denote the finite average
\[
 \mathbb E_q[H]
 :=\frac1{C_n(q)}
   \sum_{\substack{z\in\mathbb Z^n\\|z|^2=q}}H(z).
\]
Using this notation and recalling \eqref{eq:a+z}, we see that \eqref{all:eq:shell-upper} can be rewritten
\begin{equation}\label{all:eq:shell-upperEQ}
 \mathbb E_q[(A+Z)^{-t}]\le\Phi_{n,t}(A,B).
\end{equation}

If $B=0$, then $Z(z)=0$ for every $z$ in the sum, and since $A$ does not depend on $z$:
\[
 \mathbb E_q[(A+Z)^{-t}]
 =A^{-t}=\Phi_{n,t}(A,0).
\]
Hence we may assume $B>0$. Let
\[
 \mathcal Z_q:=\{z\in\mathbb Z^n:|z|^2=q\},
\]
and assume $C_n(q)=\#\mathcal Z_q>0$.
For any signs $\varepsilon_1,\ldots,\varepsilon_n\in\{-1,1\}$
and any permutation $\sigma$ of $\{1,\ldots,n\}$,
\[
 \left|(\varepsilon_1z_{\sigma(1)},\ldots,
         \varepsilon_nz_{\sigma(n)})\right|^2
 =\sum_{i=1}^n z_{\sigma(i)}^2
 =\sum_{i=1}^n z_i^2
 =q.
\]
Thus changing coordinate signs or permuting coordinates maps
$\mathcal Z_q$ into itself. These transformations are invertible,
so they give bijections of $\mathcal Z_q$.

To prove the cancellation of odd powers, we use the particular
bijection $z\mapsto-z$. Since $x'$ is fixed and
$Z(z)=2z\cdot x'$, we have
\[
 Z(-z)=2(-z)\cdot x'=-2z\cdot x'=-Z(z).
\]
For every integer $j\ge0$, reindexing the finite sum by this
bijection therefore gives
\begin{align*}
 \sum_{z\in\mathcal Z_q}Z(z)^{2j+1}
 &=\sum_{z\in\mathcal Z_q}Z(-z)^{2j+1}=-\sum_{z\in\mathcal Z_q}Z(z)^{2j+1}.
\end{align*}
Thus,
\begin{equation}
\label{eq:avgz2j1}
 \mathbb E_q[Z^{2j+1}]
 =\frac1{C_n(q)}
   \sum_{z\in\mathcal Z_q}Z(z)^{2j+1}
 =0.
\end{equation}

Similarly, for fixed $i\ne j$, define
\[
 T_i:\mathcal Z_q\longrightarrow\mathcal Z_q,\qquad
 T_i(z_1,\ldots,z_n)
 =(z_1,\ldots,z_{i-1},-z_i,z_{i+1},\ldots,z_n).
\]
Changing a coordinate sign preserves the squared norm, and
$T_i(T_i(z))=z$, so $T_i$ is a bijection of $\mathcal Z_q$.
Moreover, since
\[
 (T_i(z))_i(T_i(z))_j=-z_i z_j,
\]
we have
\[
 \sum_{z\in\mathcal Z_q}z_i z_j
 =\sum_{z\in\mathcal Z_q}(T_i(z))_i(T_i(z))_j
 =-\sum_{z\in\mathcal Z_q}z_i z_j,
\]
and consequently
\begin{equation}
\label{eq:avzizj}
 \mathbb E_q[z_i z_j]
 =\frac1{C_n(q)}\sum_{z\in\mathcal Z_q}z_i z_j
 =0.
\end{equation}

Fix $1\le i<j\le n$, and let
$T_{ij}:\mathcal Z_q\to\mathcal Z_q$ interchange coordinates
$i$ and $j$:
\[
 T_{ij}(z_1,\ldots,z_i,\ldots,z_j,\ldots,z_n)
 =(z_1,\ldots,z_j,\ldots,z_i,\ldots,z_n).
\]
Interchanging coordinates preserves $\sum_{\ell=1}^n z_\ell^2$,
so $T_{ij}$ maps $\mathcal Z_q$ into itself.
Moreover, $T_{ij}(T_{ij}(z))=z$, so it is a bijection.
Since $(T_{ij}(z))_i=z_j$, reindexing gives
\begin{align*}
 \mathbb E_q[z_i^2]
 &=\frac1{C_n(q)}\sum_{z\in\mathcal Z_q}z_i^2=\frac1{C_n(q)}
   \sum_{z\in\mathcal Z_q}(T_{ij}(z))_i^2\\
 &=\frac1{C_n(q)}\sum_{z\in\mathcal Z_q}z_j^2
 =\mathbb E_q[z_j^2].
\end{align*}
Thus these averages have the same value for every coordinate.
Furthermore,
\[
 \sum_{i=1}^n\mathbb E_q[z_i^2]
 =\frac1{C_n(q)}
   \sum_{z\in\mathcal Z_q}\sum_{i=1}^n z_i^2
 =\frac{qC_n(q)}{C_n(q)}
 =q.
\]
Since $\mathbb E_q[z_i^2]=\mathbb E_q[z_j^2]$ for all $i,j=1,\dots,n$ we conclude that 
\begin{equation}
\label{eq:avzi2}
\mathbb E_q[z_i^2]=q/n \mbox{ for all }i=1,\dots,n. 
\end{equation}
We have
\[
 Z(z)^2
 =4\left(\sum_{i=1}^n z_i x_i'\right)
    \left(\sum_{j=1}^n z_j x_j'\right)
 =4\sum_{i,j=1}^n x_i'x_j'z_i z_j.
\]
The vector $x'$ is fixed, so its coordinates are constants
when we average over $z\in\mathcal Z_q$. Therefore,
\begin{align*}
 \mathbb E_q[Z^2]
 &=\frac1{C_n(q)}
   \sum_{z\in\mathcal Z_q}Z(z)^2=\frac4{C_n(q)}
   \sum_{z\in\mathcal Z_q}
   \sum_{i,j=1}^n x_i'x_j'z_i z_j\\
 &=4\sum_{i,j=1}^n x_i'x_j'
   \left(\frac1{C_n(q)}
   \sum_{z\in\mathcal Z_q}z_i z_j\right)\\
 &=4\sum_{i,j=1}^n x_i'x_j'\,\mathbb E_q[z_i z_j]\\
 &=4\sum_{i=1}^n(x_i')^2\,\mathbb E_q[z_i^2]
   +4\sum_{\substack{1\le i,j\le n\\i\ne j}}
      x_i'x_j'\,\mathbb E_q[z_i z_j]\\
 &\overset{\eqref{eq:avzizj}\wedge \eqref{eq:avzi2}}{=}4\sum_{i=1}^n(x_i')^2\frac qn=\frac{4q r^2}{n}=\frac{B^2}{n}.
\end{align*}
Thus, for every $j\ge1$,
\begin{equation}
\label{eq:avgz2j}
 \mathbb E_q[Z^{2j}]
 =\mathbb E_q[Z^2 Z^{2j-2}]
 \overset{\eqref{eq:zbound}}{\le} B^{2j-2}\mathbb E_q[Z^2]
 =\frac{B^{2j}}{n}.
\end{equation}

We now use the binomial expansion
\[
 (1+u)^{-t}
 =\sum_{m=0}^{\infty}
   \frac{(-1)^m(t)_m}{m!}u^m
 \qquad(|u|<1),
\]
where
\[
 (t)_0=1,\qquad
 (t)_m=t(t+1)\cdots(t+m-1)\mbox{ for }m\ge1.
\]
Since $A>B\ge0$ and $|Z(z)|\le B$, we may apply the binomial expansion with
$u=Z(z)/A$ to obtain
\[
 (A+Z(z))^{-t}
 =A^{-t}\left(1+\frac{Z(z)}A\right)^{-t}
 =A^{-t}\sum_{m=0}^{\infty}
   \frac{(-1)^m(t)_m}{m!}\frac{Z(z)^m}{A^m}.
\]
Averaging over $z\in\mathcal Z_q$ gives
\begin{align*}
 \mathbb E_q[(A+Z)^{-t}]
 &=\frac{A^{-t}}{C_n(q)}
   \sum_{z\in\mathcal Z_q}
   \sum_{m=0}^{\infty}
   \frac{(-1)^m(t)_m}{m!A^m}Z(z)^m\\
 &=A^{-t}\sum_{m=0}^{\infty}
   \frac{(-1)^m(t)_m}{m!A^m}
   \left(\frac1{C_n(q)}
         \sum_{z\in\mathcal Z_q}Z(z)^m\right)\\
 &=A^{-t}\sum_{m=0}^{\infty}
   \frac{(-1)^m(t)_m}{m!A^m}\mathbb E_q[Z^m].
\end{align*}
The interchange of the two sums is valid because
$\mathcal Z_q$ is finite and the binomial series converges
absolutely for each $z\in\mathcal Z_q$. The term with $m=0$ equals $1$, since
$\mathbb E_q[1]=1$. We therefore obtain
\[
 \mathbb E_q[(A+Z)^{-t}]
 =A^{-t}\left[
    1+\sum_{j=1}^{\infty}
       \frac{(t)_{2j}}{(2j)!}
       \frac{\mathbb E_q[Z^{2j}]}{A^{2j}}
   \right].
\]
Since $t>0$, every factor in $(t)_{2j}$ is positive.
Consequently, for each $j\ge1$,
\[
 \frac{(t)_{2j}}{(2j)!}
 \frac{\mathbb E_q[Z^{2j}]}{A^{2j}}
 \overset{\eqref{eq:avgz2j}}{\le}
 \frac1n\frac{(t)_{2j}}{(2j)!}
 \left(\frac BA\right)^{2j}.
\]
Therefore, 
\begin{equation}
\label{eq:a+zupbd}
 \mathbb E_q[(A+Z)^{-t}]
 \le A^{-t}\left[
    1+\frac1n\sum_{j=1}^{\infty}
       \frac{(t)_{2j}}{(2j)!}
       \left(\frac BA\right)^{2j}
   \right].
\end{equation}

Since $0\le B/A<1$, the binomial expansion gives
\begin{align*}
 (A-B)^{-t}
 &=A^{-t}\left(1-\frac BA\right)^{-t}=A^{-t}\sum_{m=0}^{\infty}
   \frac{(-1)^m(t)_m}{m!}
   \left(-\frac BA\right)^m\\
 &=A^{-t}\sum_{m=0}^{\infty}
   \frac{(t)_m}{m!}\left(\frac BA\right)^m.
\end{align*}
Similarly,
\[
 (A+B)^{-t}
 =A^{-t}\sum_{m=0}^{\infty}
   \frac{(-1)^m(t)_m}{m!}\left(\frac BA\right)^m.
\]
Both series converge absolutely, therefore
\begin{equation}
\label{eq:a-ba+b}
\begin{split}
 \frac{(A-B)^{-t}+(A+B)^{-t}}2
 &=A^{-t}\sum_{m=0}^{\infty}
   \frac{1+(-1)^m}{2}
   \frac{(t)_m}{m!}\left(\frac BA\right)^m\\
   &=A^{-t}\left[
   1+\sum_{j=1}^{\infty}
      \frac{(t)_{2j}}{(2j)!}
      \left(\frac BA\right)^{2j}
 \right]
 \end{split}
\end{equation}
Thus
\begin{align*}
 \mathbb E_q[(A+Z)^{-t}]
 &\overset{\eqref{eq:a+zupbd}}{\le} A^{-t}\left[
    1+\frac1n\sum_{j=1}^{\infty}
       \frac{(t)_{2j}}{(2j)!}
       \left(\frac BA\right)^{2j}
   \right]\\
   &=A^{-t}\left[
    \left(1-\frac1n\right)+\frac1n+\frac1n\sum_{j=1}^{\infty}
       \frac{(t)_{2j}}{(2j)!}
       \left(\frac BA\right)^{2j}
   \right]\\
 &=\left(1-\frac1n\right)A^{-t}
   +\frac1n A^{-t}\left[
      1+\sum_{j=1}^{\infty}
         \frac{(t)_{2j}}{(2j)!}
         \left(\frac BA\right)^{2j}
     \right]\\
 &\overset{\eqref{eq:a-ba+b}}{=}\left(1-\frac1n\right)A^{-t}
   +\frac{(A-B)^{-t}+(A+B)^{-t}}{2n}\\
 &=\Phi_{n,t}(A,B).
\end{align*}
Thus, \eqref{all:eq:shell-upperEQ}, and equivalently \eqref{all:eq:shell-upper}, has been proven.

Every digit $e=(k,z)\in E_d$ belongs to exactly one shell,
namely $\mathcal S_{k,q}$ with $q=|z|^2$. Moreover,
\[
 e=(k,z)\in A_C
 \quad\Longleftrightarrow\quad
 k^2+k+|z|^2<C.
\]
Consequently, the definition \eqref{all:eq:alphabet} gives
the disjoint decomposition
\begin{equation}
\label{eq:acdecomp}
 A_C
 =\bigsqcup_{\substack{k\ge1,\ q\ge0\\k^2+k+q<C}}
   \mathcal S_{k,q}.
\end{equation}
Thus, recalling that $b=1/s$, we may regroup the finite sum
in \eqref{all:eq:operator} as
\[
 \mathcal L_{A_C,t}g_{s,t}(x)
 =
 \sum_{\substack{k\ge1,\ q\ge0\\k^2+k+q<C}}
 \ \sum_{\substack{z\in\mathbb Z^n\\|z|^2=q}}
 |x+(k,z)+b\e_1|^{-2t}.
\]
For $x=(y,x')\in X_d$, put $r=|x'|$.
For each nonempty shell, \eqref{all:eq:shell-upper} bounds
the inner sum by
$$C_n(q)\Phi_{n,t}\bigl(A_{k,q}(y,r),B_q(r)\bigr),$$ where
\[
 A_{k,q}(y,r)=(k+b+y)^2+q+r^2,
 \qquad B_q(r)=2\sqrt q\,r.
\]
Therefore:
\begin{equation}
\label{eq:lactgstx}
 \mathcal L_{A_C,t}g_{s,t}(x)
 \le
 \sum_{\substack{k\ge1,\ q\ge0\\k^2+k+q<C}}
 C_n(q)\,
 \Phi_{n,t}\!\left(
   (k+b+y)^2+q+r^2,\ 2\sqrt q\,r
 \right).
\end{equation}

Now let $3\le d\le41$, take $t=d/2$, and choose $C$ and $s$ as in
Table~\ref{tab:finite-parameters}. In the following subsections we
will prove that, with $b=1/s$ and $\kappa$ given by
\eqref{eq:head-kappa-choice},
\begin{equation}
\label{eq:longupperbound}
 \sum_{\substack{k\ge1,\ q\ge0\\k^2+k+q<C}}
 C_n(q)\,
 \Phi_{n,t}\!\left(
   (k+b+y)^2+q+r^2,\ 2\sqrt q\,r
 \right)
 \le
 \kappa\left(\frac{s^2}{(s+y)^2+r^2}\right)^t
 \mbox{ for }(y,r)\in\mathcal D.
\end{equation}
To see why \eqref{eq:longupperbound} implies $\mathcal L_{A_C,t}g_{s,t}\le\kappa g_{s,t}$ on $X_d$ and thus suffices, fix
$x=(y,x')\in X_d$ and set $r=|x'|$. By \eqref{eq:dcal},
$(y,r)\in\mathcal D$, so \eqref{eq:longupperbound} applies
to this pair. Moreover, since ${\e_1}=(1,0,\ldots,0)$, we have
$x+s\e_1=(s+y,x')$ and hence
\[
 |x+s\e_1|^2=(s+y)^2+|x'|^2=(s+y)^2+r^2.
\]
Therefore, we obtain
\begin{align*}
 \mathcal L_{A_C,t}g_{s,t}(x)
 &\overset{\eqref{eq:lactgstx}}{\le}
 \sum_{\substack{k\ge1,\ q\ge0\\k^2+k+q<C}}
 C_n(q)\,
 \Phi_{n,t}\!\left(
   (k+b+y)^2+q+r^2,\ 2\sqrt q\,r
 \right)\\
 &\overset{\eqref{eq:longupperbound}}{\le}
 \kappa\left(\frac{s^2}{(s+y)^2+r^2}\right)^t\\
 &=\kappa\left(\frac{s^2}{|x+s\e_1|^2}\right)^t
 =\kappa\left(\frac{s}{|x+s\e_1|}\right)^{2t}
 =\kappa g_{s,t}(x).
\end{align*}
The last equality is the definition \eqref{all:eq:test}.
Since $x\in X_d$ was arbitrary, this proves that
\eqref{eq:longupperbound} implies
$\mathcal L_{A_C,t}g_{s,t}\le\kappa g_{s,t}$ on $X_d$.
Once \eqref{eq:longupperbound} is verified, Lemma~\ref{lem:positive}
gives $h_{A_C}<d/2$.

Finally, the monotonicity properties needed below follow by
differentiation:
\begin{align*}
 \frac{\partial\Phi_{n,t}}{\partial A}
 &=-t\left(1-\frac1n\right)A^{-t-1}
   -\frac{t}{2n}
     \left((A-B)^{-t-1}+(A+B)^{-t-1}\right)<0,\\
 \frac{\partial\Phi_{n,t}}{\partial B}
 &=\frac{t}{2n}
   \left((A-B)^{-t-1}-(A+B)^{-t-1}\right)\ge0.
\end{align*}
Hence $\Phi_{n,t}$ is decreasing in $A$ and nondecreasing
in $B$ on the region $A>B\ge0$.

\subsubsection{Exact verification of \eqref{eq:longupperbound} on rectangles}

We now describe how the Python program in
Appendix~\ref{app:verifier} verifies
\eqref{eq:longupperbound}. For each dimension $3\le d\le41$,
we set $t=d/2$, fix $C$ and $s$ as in
Table~\ref{tab:finite-parameters}, and choose
\begin{equation}\label{eq:head-kappa-choice}
 \kappa=
 \begin{cases}
  49/50,&d=3,\\
  9/10,&4\le d\le41.
 \end{cases}
\end{equation}
The parameters $C,s,\kappa$ are supplied as inputs to the
function \texttt{certify\_head} and remain fixed throughout
the verification. The function subdivides rectangles covering
$\mathcal D$ and proves the required inequality throughout
each accepted rectangle. The exact checks described below
certify the chosen value of $\kappa$.

All computations in this verification use integers and exact
rational numbers. In particular, square roots are bounded above
and below by rational numbers, as follows. The program uses the integers
\[
 Q=10^6,\qquad M=10^8.
\]
For a nonnegative rational number $z$ and $L \in \N$, define
\[
 \sigma_L^-(z)=\frac{\lfloor L\sqrt z\rfloor}{L},
 \qquad
 \sigma_L^+(z)=\frac{\lceil L\sqrt z\rceil}{L}.
\]
These are rational numbers satisfying
\[
 \sigma_L^-(z)\le\sqrt z\le\sigma_L^+(z),
 \qquad
 0\le\sigma_L^+(z)-\sigma_L^-(z)\le\frac1L.
\]
Thus the two numbers give a rational interval containing
$\sqrt z$.

These bounds can be computed without first evaluating $\sqrt z$.
Indeed, write $z=p/v$, where $p\ge0$ and $v\ge1$ are integers,
and set
\[
 N=\left\lfloor\frac{L^2p}{v}\right\rfloor,
 \qquad J=\operatorname{isqrt}(N).
\]
Here $\operatorname{isqrt}(N)$ denotes the largest nonnegative
integer $J$ satisfying $J^2\le N$. Then
\[
 J^2\le\frac{L^2p}{v}<(J+1)^2,
\]
so $J=\lfloor L\sqrt z\rfloor$ and
\[
 \sigma_L^-(z)=\frac JL.
\]
Moreover,
\[
 \sigma_L^+(z)=
 \begin{cases}
  J/L,&vJ^2=L^2p,\\
  (J+1)/L,&vJ^2<L^2p.
 \end{cases}
\]
Only integer division, integer square roots, and integer
comparisons are needed. The program uses $\sigma_Q^+ (q)$ to bound the square roots
$\sqrt q$ associated with the shells. It uses the finer
bounds at scale $M$ for the other square roots below.

Since $y(1-y)\le1/4$ for $0\le y\le1$, we have
\[
 \mathcal D\subseteq K_0:=[0,1]\times[0,1/2].
\]
Starting with $K_0$, the program considers rectangles
\[
 K=[y_0,y_1]\times[r_0,r_1]
\]
with rational endpoints. A rectangle is excluded from further consideration if
\[
 r_0^2>\max_{y\in[y_0,y_1]}y(1-y)=
 \begin{cases}
  1/4,&y_0\le1/2\le y_1,\\
  \max\{y_0(1-y_0),y_1(1-y_1)\},&\text{otherwise}
 \end{cases}.
\]
Indeed, every $(y,r)\in K$ then satisfies
\[
 r^2\ge r_0^2>y(1-y),
\]
and therefore $K\cap\mathcal D=\varnothing$.


\smallskip
\noindent\textbf{A rational upper bound for the sum in \eqref{eq:longupperbound}.}
We bound the left-hand side of \eqref{eq:longupperbound}
throughout a rational rectangle
$K=[y_0,y_1]\times[r_0,r_1]\subseteq K_0$
that has not been excluded.
For each nonempty shell $\mathcal S_{k,q}$ contained in $A_C$, put
\begin{equation}\label{eq:rectangle-auxiliary-bounds}
 \begin{aligned}
 A_{k,q}^-(K)&:=(k+b+y_0)^2+q+r_0^2,\\
 B_q^+(K)&:=2\sigma_Q^+(q)r_1.
 \end{aligned}
\end{equation}
The notation displays both the rectangle $K$ and the shell
indices: the lower bound for $A_{k,q}$ depends on $k,q$,
whereas the upper bound for $B_q$ depends only on $q$.
For fixed $s$ and $Q$, these bounds are constants on $K$.
By \eqref{eq:auxiliary-functions}, for every $(y,r)\in K$,
\[
 \begin{aligned}
 A_{k,q}(y,r)&=(k+b+y)^2+q+r^2\ge A_{k,q}^-(K),\\
 B_q(r)&=2\sqrt q\,r\le B_q^+(K).
 \end{aligned}
\]
Here all coordinates are nonnegative, and
$\sqrt q\le\sigma_Q^+(q)$.

If $A_{k,q}^-(K)>B_q^+(K)$, the monotonicity of $\Phi_{n,t}$ gives
\begin{equation}
\label{eq:monoab-}
 \begin{aligned}
 \Phi_{n,t}\bigl(A_{k,q}(y,r),B_q(r)\bigr)
 &\le\Phi_{n,t}\bigl(A_{k,q}^-(K),B_q(r)\bigr)\\
 &\le\Phi_{n,t}\bigl(A_{k,q}^-(K),B_q^+(K)\bigr).
 \end{aligned}
\end{equation}
Thus \eqref{eq:monoab-} and the definition
\eqref{all:eq:majorant} give a bound for the corresponding
summand on the left-hand side of \eqref{eq:longupperbound}:
\begin{multline}\label{eq:longbeforevk}
 C_n(q)\Phi_{n,t}\bigl(A_{k,q}(y,r),B_q(r)\bigr)
 \le C_n(q)\Phi_{n,t}\bigl(A_{k,q}^-(K),B_q^+(K)\bigr)\\
 =C_n(q)\left(1-\frac1n\right)\bigl(A_{k,q}^-(K)\bigr)^{-t}\\
 +\frac{C_n(q)}{2n}\left[
 \bigl(A_{k,q}^-(K)-B_q^+(K)\bigr)^{-t}
 +\bigl(A_{k,q}^-(K)+B_q^+(K)\bigr)^{-t}
 \right].
\end{multline}
For fixed parameters and $(k,q)$, the right-hand side is
independent of $(y,r)$ and bounds this summand for every
$(y,r)\in K$.

We next bound the three inverse powers by rational numbers.
For all parameter choices below,
\[
 t=d/2,\qquad m_*:=2t=d\in\mathbb N.
\]
For a positive rational number $D$, define
\[
 U_t(D):=
 \begin{cases}
  D^{-m_*/2},&m_*\text{ even},\\
  \bigl(\sigma_M^-(D)\bigr)^{-m_*},
       &m_*\text{ odd},
 \end{cases}
\]
where the second case requires $\sigma_M^-(D)>0$.
The number $U_t(D)$ is rational: if $m_*=2j$ is even,
then $U_t(D)=D^{-j}\in\mathbb Q$. If $m_*$ is odd, let
$
 J=\lfloor M\sqrt D\rfloor.
$
Thus
\[
 \sigma_M^-(D)=\frac JM
\]
is rational. The required condition
$\sigma_M^-(D)>0$ ensures that $J\ge1$, so
\[
 U_t(D)
 =\left(\frac JM\right)^{-m_*}
 =\left(\frac MJ\right)^{m_*}\in\mathbb Q.
\]

Moreover,
\begin{equation}\label{eq:inverse-power-upper}
 D^{-t}\le U_t(D).
\end{equation}
For even $m_*$ this is equality. For odd $m_*$, it follows from
\[
 D^{-t}=(\sqrt D)^{-m_*}
 \le\bigl(\sigma_M^-(D)\bigr)^{-m_*},
\]
since $0<\sigma_M^-(D)\le\sqrt D$.

Suppose that $A_{k,q}^-(K)>B_q^+(K)$ for every nonempty shell in $A_C$.
If $m_*$ is odd, also require
\[
 \sigma_M^-\bigl(A_{k,q}^-(K)-B_q^+(K)\bigr)>0
 \qquad\text{for every such shell}.
\]
Then $U_t$ is well defined at each of the three arguments in
\eqref{eq:longbeforevk}.
Define
\begin{multline}\label{eq:vk-def}
 V_K:=
 \sum_{\substack{k\ge1,\ q\ge0\\
                 k^2+k+q<C,\ C_n(q)>0}}
 C_n(q)\biggl[
 \left(1-\frac1n\right)U_t\bigl(A_{k,q}^-(K)\bigr)
 \\+
 \frac{U_t\bigl(A_{k,q}^-(K)-B_q^+(K)\bigr)+U_t\bigl(A_{k,q}^-(K)+B_q^+(K)\bigr)}{2n}
 \biggr].
\end{multline}
The indices $k,q$ in $A_{k,q}^-(K)$ and $B_q^+(K)$ vary
with the summation indices, while $K$ remains fixed.
Since $s$ and the endpoints of $K$ are rational,
$A_{k,q}^-(K)$ and $B_q^+(K)$ are rational, and so is $V_K$.

Applying \eqref{eq:inverse-power-upper} to the three inverse
powers in \eqref{eq:longbeforevk} bounds each summand in
\eqref{eq:longupperbound} by the corresponding summand in
\eqref{eq:vk-def}; all coefficients are nonnegative because
$n\ge1$. Summing over $(k,q)$ therefore gives
\begin{equation}\label{eq:rectangle-sum-upper}
 \sum_{\substack{k\ge1,\ q\ge0\\k^2+k+q<C}}
 C_n(q)\,
 \Phi_{n,t}\!\left(
   (k+b+y)^2+q+r^2,\ 2\sqrt q\,r
 \right)
 \le V_K
 \mbox{ for }(y,r)\in K.
\end{equation}
Empty shells contribute zero and are omitted from
\eqref{eq:vk-def}. Thus $V_K$ bounds the left-hand side
of \eqref{eq:longupperbound} throughout $K$.

\smallskip
\noindent\textbf{A rational lower bound for the test function $g_{s,t}$.}
For $(y,r)\in K$,
\[
 (s+y)^2+r^2\le(s+y_1)^2+r_1^2.
\]
Therefore, the factor on the right-hand side of
\eqref{eq:longupperbound} satisfies
\begin{equation}\label{eq:rectangle-factor-lower}
 \left(\frac{s^2}{(s+y)^2+r^2}\right)^t
 =\left(\frac{s}{\sqrt{(s+y)^2+r^2}}\right)^{m_*}
 \ge H_K,
\end{equation}
where the rational number $H_K$ is defined by
\[
 H_K:=
 \left(
 \frac{s}{\sigma_M^+((s+y_1)^2+r_1^2)}
 \right)^{m_*}.
\]
Since $H_K>0$, the rational number $V_K/H_K$ bounds the
ratio of the sum on the left-hand side of
\eqref{eq:longupperbound} to the test-function factor
$\bigl(s^2/((s+y)^2+r^2)\bigr)^t$ throughout
$K\cap\mathcal D$. Consequently, it suffices to verify that
\[
 \frac{V_K}{H_K}<\kappa,
 \qquad\text{equivalently}\qquad
 \kappa H_K-V_K>0.
\]

This also explains how a suitable value of $\kappa$ can be
chosen. Suppose that $\mathcal K$ is a finite family of
rectangles covering $\mathcal D$, with well-defined bounds
$V_K$ and $H_K$ for every $K\in\mathcal K$, and put
\[
 R_*:=\max_{K\in\mathcal K}\frac{V_K}{H_K}.
\]
If $R_*<1$, every rational number satisfying
$R_*<\kappa<1$ proves \eqref{eq:longupperbound}; for example,
one could take $\kappa=(1+R_*)/2$. In the implementation,
$\kappa$ is fixed in advance by \eqref{eq:head-kappa-choice},
and the subdivision procedure below verifies
$V_K/H_K<\kappa$ on every accepted rectangle. Successful
termination therefore certifies a finite covering with
$R_*<\kappa<1$.

\smallskip
\noindent\textbf{Subdivision.}
For a rectangle $K=[y_0,y_1]\times[r_0,r_1]$, a subdivision
cuts one coordinate interval at its midpoint, replacing $K$
by two rectangles whose union is $K$. The coordinate is
selected according to the side lengths of $K$:
\[
 \begin{cases}
  \text{bisect }[y_0,y_1],
   &y_1-y_0\ge (r_1-r_0)/2,\\
  \text{bisect }[r_0,r_1],
   &y_1-y_0<(r_1-r_0)/2.
 \end{cases}
\]
Thus equality selects the $y$-interval. The new endpoints
remain rational, and the program applies the tests below
to both resulting rectangles.

\smallskip
\noindent\textbf{Verification procedure.}
Rectangles $K$ with $K\cap\mathcal D=\varnothing$
are discarded using the exclusion test above, since
\eqref{eq:longupperbound} is needed only on $\mathcal D$.
For each rectangle $K$ with $K\cap\mathcal D\ne\varnothing$,
the program proceeds as follows:
\begin{enumerate}
 \item It checks that $A_{k,q}^-(K)>B_q^+(K)$ for every nonempty shell $\mathcal{S}_{k,q}$
 contained in $A_C$; recall \eqref{eq:acdecomp}. If this fails
 for any such shell, subdivision is requested, since
 \eqref{eq:monoab-} cannot then be used.

 \item If the first check passes and $m_*$ is odd, it checks
 that
 \[
  \sigma_M^-\bigl(A_{k,q}^-(K)-B_q^+(K)\bigr)>0
 \]
 for every such shell. If this fails, subdivision is
 requested to avoid division by zero in $U_t$.
 Checking the smallest argument $A_{k,q}^-(K)-B_q^+(K)$ suffices for
 all three arguments $A_{k,q}^-(K)-B_q^+(K)$, $A_{k,q}^-(K)$, and $A_{k,q}^-(K)+B_q^+(K)$,
 because $\sigma_M^-$ is nondecreasing.

 \item If all bounds defining $V_K$ are well defined,
 it computes the rational number
 \[
  \operatorname{gap}(K):=\kappa H_K-V_K.
 \]
 The rectangle is accepted if $\operatorname{gap}(K)>0$;
 otherwise subdivision is requested.
\end{enumerate}
For every accepted rectangle, \eqref{eq:rectangle-sum-upper}
and \eqref{eq:rectangle-factor-lower} imply
\eqref{eq:longupperbound} in $K\cap\mathcal D$.

Starting with $K_0=[0,1]\times[0,1/2]$, the procedure
terminates successfully for all parameter choices below.
Since subdivision preserves coverage and excluded rectangles
are disjoint from $\mathcal D$, the accepted rectangles
form a finite covering of $\mathcal D$.

\subsubsection{Parameter choices and the initial-alphabet bound}
Table~\ref{tab:finite-parameters} lists the parameters used
in the verification. Their roles are:
\begin{itemize}
 \item $C$ determines the finite initial alphabet
 $A_C=\{e\in E_d:\nu(e)<C\}$. It is a cutoff on $\nu(e)$,
 not the number of digits in $A_C$.
 \item $s>0$ determines the test function
 $g_{s,d/2}(x)=(s/|x+s\e_1|)^d$.
 \item $0<\kappa<1$ is the factor in the inequality
 $\mathcal L_{A_C,d/2}g_{s,d/2}\le\kappa g_{s,d/2}$
 that the rectangle checks must establish.
\end{itemize}
\begin{table}[htbp]
\centering
\caption{Choices of $C$, $s$, and $\kappa$ for $3\le d\le41$.}
\label{tab:finite-parameters}
\begin{tabular}{c c c c}
\hline
\(d\)&\(C\)&\(s\)&\(\kappa\)\\
\hline
3&4&\(37/20\)&\(49/50\)\\
\(4,5,6\)&4&\(19/10\)&\(9/10\)\\
\(7,8,9\)&5&\(9/4\)&\(9/10\)\\
\(10,11,12\)&6&\(27/10\)&\(9/10\)\\
13&10&\(17/4\)&\(9/10\)\\
\(14,15\)&12&5&\(9/10\)\\
\(16,17,18\)&13&5&\(9/10\)\\
\(19,20,21,22\)&14&5&\(9/10\)\\
\(23,24\)&15&5&\(9/10\)\\
\(25,\ldots,41\)&50&5&\(9/10\)\\
\hline
\end{tabular}
\end{table}
For these parameters, the rectangle checks and
Lemma~\ref{lem:positive} give
\begin{equation}\label{all:eq:heads}
 \mathcal L_{A_C,d/2}g_{s,d/2}\le\kappa g_{s,d/2}
 \quad\text{on }X_d,\qquad h_{A_C}<d/2.
\end{equation}

The exact verification results are recorded in
Table~\ref{tab:verification-results} in Appendix~\ref{app:verifier}.

\subsubsection{Replacement for digits outside the initial alphabet}
Write
\[
 A_C=\{e^{(1)},\ldots,e^{(m)}\},
 \qquad m=\#A_C.
\]
Having established \eqref{all:eq:heads}, it remains to verify
\eqref{eq:rephyp} for every $k>m$ and every $0<t\le d$.

Fix $k>m$, put $e=e^{(k)}$, and write $j=\nu(e)\ge C$.
It suffices to prove
\begin{equation}\label{eq:finite-replacement-goal}
 \sum_{\substack{f\in E_d\\\nu(f)>j}}
 \left(\frac{|e+u|}{|f+u|}\right)^{2t}\ge1
 \mbox{ for }
 u\in\overline B({\e_1},1),\ 0<t\le d.
\end{equation}
As mentioned earlier the enumeration of $E_d$ is nondecreasing in $\nu$, meaning that
\[
 \ell\le k
 \quad\Longrightarrow\quad
 \nu(e^{(\ell)})\le\nu(e^{(k)})=j.
\]
Therefore,
\[
 \{f\in E_d:\nu(f)>j\}\subseteq T_k.
\] Thus \eqref{eq:finite-replacement-goal} gives
\[
 \sum_{f\in T_k}|f+u|^{-2t}
 \ge
 \sum_{\substack{f\in E_d\\\nu(f)>j}}|f+u|^{-2t}
 \ge |e+u|^{-2t},
\]
which is precisely \eqref{eq:rephyp} for $e=e^{(k)}$.
We establish the lower bound in
\eqref{eq:finite-replacement-goal} by summing over suitable
finite sets of digits $f$.

We organize the verification of
\eqref{eq:finite-replacement-goal} according to the value
$j=\nu(e)\ge C$. Recall that $R_d=2(d+4)$. We treat these values of $j$ in three ranges:
\begin{equation}
\label{eq:range}
 \begin{array}{c|l}
 C\le j<10
 & \text{a finite check keeping the dependence on }u_1,\\
 \max(C,10)\le j<R_d^2
 & \text{a finite check using a bound uniform in }u,\\
 j\ge R_d^2
 & \text{an application of Proposition~\ref{prop:tail}}.
 \end{array}
\end{equation}

 The range $j\ge R_d^2$ is already covered by
Proposition~\ref{prop:tail}. Indeed, for a digit $e$ with
$\nu(e)=j$ in this range,
\[
 \rho_e^2=\nu(e)+\frac14=j+\frac14>R_d^2,
\]
so $\rho_e>R_d$, as required by that proposition.
It therefore gives \eqref{eq:rephyp} for every $0<t\le d$.
Moreover, its proof uses only digits $f$ satisfying
$\rho_f>\rho_e$, hence $\nu(f)>\nu(e)=j$, and so also proves
\eqref{eq:finite-replacement-goal}. It thus remains to treat the two finite ranges in \eqref{eq:range}.

We will treat these ranges separately and to do so we need the following estimate for sums over
shells $\mathcal S_{\ell,q}$ satisfying $\ell^2+\ell+q>j$. Write $u=(v,u')\in\overline B({\e_1},1)$. Then
\begin{equation}\label{all:eq:u-domain}
 0\le v\le2,\qquad |u'|^2\le1-(v-1)^2
 =2v-v^2.
\end{equation}
Fix a nonempty shell
\[
 \mathcal S_{\ell,q}
 =\{(\ell,w):w\in\mathbb Z^n,\ |w|^2=q\},
 \qquad n=d-1,
\]
whose cardinality is $C_n(q)>0$.  Note that
\[
 |(\ell,w)+u|^2
 =(\ell+v)^2+|w+u'|^2
 =(\ell+v)^2+q+2w\cdot u'+|u'|^2.
\]
Consequently, the average of $|(\ell,w)+u|^2$ over the shell $\mathcal S_{\ell,q}$ is
\begin{align*}
 \frac1{C_n(q)}
 \sum_{|w|^2=q}|(\ell,w)+u|^2
 &=(\ell+v)^2+q+|u'|^2
   +\frac{2}{C_n(q)}
       \left(\sum_{|w|^2=q}w\right)\cdot u'\\
 &=(\ell+v)^2+q+|u'|^2,
\end{align*}
where we used that the map $w\mapsto-w$ permutes the vectors satisfying
$|w|^2=q$ and as a result
\[
 \sum_{|w|^2=q}w
 =\sum_{|w|^2=q}(-w)
 =-\sum_{|w|^2=q}w=0.
\]

Since the function $r \to r^{-t}$ is convex on
$(0,\infty)$, Jensen's inequality implies that
\begin{align}
\label{all:eq:firstjensen}
 \frac1{C_n(q)}
 \sum_{|w|^2=q}|(\ell,w)+u|^{-2t}
 &\ge
 \left(
  \frac1{C_n(q)}
  \sum_{|w|^2=q}|(\ell,w)+u|^2
 \right)^{-t}\\
 &=\bigl[(\ell+v)^2+q+|u'|^2\bigr]^{-t}.
\end{align}
Moreover, 
\begin{equation}
\label{eq:prejensen}
 (\ell+v)^2+q+|u'|^2
 \overset{\eqref{all:eq:u-domain}}{\le}(\ell+v)^2+q+2v-v^2
 =\ell^2+q+2(\ell+1)v,
\end{equation}
and since $r\mapsto r^{-t}$ is decreasing, 
\begin{align}
 \sum_{|w|^2=q}|(\ell,w)+u|^{-2t}
 &\overset{\eqref{all:eq:firstjensen}}{\ge} C_n(q)\bigl[(\ell+v)^2+q+|u'|^2\bigr]^{-t}
 \notag\\
 &\overset{\eqref{eq:prejensen}}{\ge} C_n(q)\bigl[\ell^2+q+2(\ell+1)v\bigr]^{-t}.
 \label{all:eq:jensen}
\end{align}
Since $v\le2$, \eqref{all:eq:jensen} also implies
\begin{equation}\label{all:eq:jensen-uniform}
 \sum_{|w|^2=q}|(\ell,w)+u|^{-2t}
 \ge C_n(q)\bigl[(\ell+2)^2+q\bigr]^{-t}.
\end{equation}

\subsubsection{Replacement for the middle range of indices}\label{subsec:far}
We first treat $\max(C,10)\le j<R_d^2$.
Set $W_d=4R_d^2$. Fix a digit $e=(k,z)\in E_d\setminus A_C$, and put $j=\nu(e)$.
Since $j=k^2+k+|z|^2$ and $k\ge1$, we have
\[
 |e+\e_1|^2=(k+1)^2+|z|^2=j+k+1\ge j+2.
\]
Therefore, for every $u\in\overline B({\e_1},1)$:
\begin{equation}
\label{eq:betaj}
 |e+u|
 \ge |e+\e_1|-|u-\e_1|
 \ge |e+\e_1|-1
 \ge\sqrt{j+2}-1=:\beta_j.
\end{equation}
The lower bound $\beta_j$ is independent of $u$ and of any digit $e\in E_d$ satisfying $\nu(e)=j$.

For the chosen integer cutoff $W_d$, define
\[
 \mathcal J_{d,j}
 :=\left\{(\ell,q)\in\mathbb Z_{\ge1}\times\mathbb Z_{\ge0}:
 C_{d-1}(q)>0,\quad j<\ell^2+\ell+q\le W_d\right\}.
\]
We use the shells
\[
 \mathcal S_{\ell,q}
 =\{(\ell,w):w\in\mathbb Z^{d-1},\ |w|^2=q\},
 \qquad (\ell,q)\in\mathcal J_{d,j}
\]
and we note that
\begin{equation}
\label{eq:446decomp}
\bigcup_{(\ell,q)\in\mathcal J_{d,j}}\mathcal S_{\ell,q}
 =\{f\in E_d:j<\nu(f)\le W_d\}.
\end{equation}
For $(\ell,q)\in\mathcal J_{d,j}$, every digit
$f\in\mathcal S_{\ell,q}$ satisfies
$\nu(f)=\ell^2+\ell+q\ge j+1$. Since $\ell\ge1$,
\[
 (\ell+2)^2+q=\nu(f)+3\ell+4\ge(j+1)+7=j+8.
\]
Also,
$\beta_j^2=j+3-2\sqrt{j+2}<j+3$. Consequently,
\begin{equation}\label{eq:betajbound}
 0<\frac{\beta_j^2}{(\ell+2)^2+q}<1.
\end{equation}

Fix a digit $e\in E_d\setminus A_C$ with $\nu(e)=j\ge10$,
a point $u\in\overline B({\e_1},1)$, and an exponent $0<t\le d$.
For each $(\ell,q)\in\mathcal J_{d,j}$, we obtain
\begin{equation}
\begin{aligned}
\label{all:eq:prefar-ratio}
 |e+u|^{2t}
 &\sum_{|w|^2=q}|(\ell,w)+u|^{-2t}
 \overset{\eqref{all:eq:jensen-uniform}}{\ge}
 C_n(q)\frac{|e+u|^{2t}}{\bigl((\ell+2)^2+q\bigr)^t}\\
 &\overset{\eqref{eq:betaj}}{\ge}
 C_n(q)\left(\frac{\beta_j^2}{(\ell+2)^2+q}\right)^t\overset{\eqref{eq:betajbound}}{\ge}
 C_n(q)\left(\frac{\beta_j^2}{(\ell+2)^2+q}\right)^d.
\end{aligned}
\end{equation}
Therefore,
\begin{equation}\label{all:eq:far-ratio}
\begin{aligned}
 |e+u|^{2t}
 \sum_{\substack{f\in E_d\\j<\nu(f)\le W_d}}|f+u|^{-2t}
 &\overset{\eqref{eq:446decomp}}{=}\sum_{(\ell,q)\in\mathcal J_{d,j}}
 |e+u|^{2t}
 \sum_{|w|^2=q}|(\ell,w)+u|^{-2t}\\
&\overset{\eqref{all:eq:prefar-ratio}}{\ge}
 \sum_{\substack{\ell\ge1,\ q\ge0\\
                  j<\ell^2+\ell+q\le W_d}}
 C_n(q)\left(\frac{\beta_j^2}{(\ell+2)^2+q}\right)^d.
\end{aligned}
\end{equation}
The important thing here is that the lower bound in \eqref{all:eq:far-ratio} is independent of $u$ and $t$.

So it suffices to verify that 
\begin{equation}
\label{eq:intermrangeveri}
\sum_{\substack{\ell\ge1,\ q\ge0\\
                  j<\ell^2+\ell+q\le W_d}}
 C_n(q)\left(\frac{\beta_j^2}{(\ell+2)^2+q}\right)^d>1
\end{equation}
for $\max(C,10)\le j<R_d^2$. We use the rational square-root bound
$\sigma_Q^-$ defined earlier, with $Q=10^6$, and put
\[
\underline\beta_j:=\sigma_Q^-(j+2)-1=\frac{\lfloor Q\sqrt{j+2}\rfloor}{Q}-1.
\]
Then,
\[
 \underline\beta_j
 \le\frac{Q\sqrt{j+2}}{Q}-1
 =\sqrt{j+2}-1=\beta_j.
\]
Moreover, if $j\ge10$ then
$\sqrt{j+2}>3$. Hence, since $3Q$ is an integer,
$
 \lfloor Q\sqrt{j+2}\rfloor\ge3Q,
$
and therefore
\[
 \underline\beta_j
 \ge\frac{3Q}{Q}-1=2.
\]
Therefore
\[
0<\underline\beta_j\le\sqrt{j+2}-1=\beta_j.
\]
Define the rational number
\begin{equation}\label{eq:middle-rational-bound}
 L_d(j):=\underline\beta_j^{\,2d}
 \sum_{\substack{\ell\ge1,\ q\ge0\\
                  j<\ell^2+\ell+q\le W_d}}
 \frac{C_n(q)}{\bigl((\ell+2)^2+q\bigr)^d}.
\end{equation}
Using $\underline\beta_j$ in place of $\beta_j$ gives a lower
bound for each summand in \eqref{eq:intermrangeveri}.
Thus its left-hand side is at least $L_d(j)$.

The exact computation in Appendix~\ref{app:verifier} establishes
\begin{equation}\label{eq:far-certificate}
 L_d(j)\ge\frac{\mu_d}{1000}
 \qquad
 \text{for every integer }\max(C,10)\le j<R_d^2,
\end{equation}
where $\mu_d$ is defined in
Appendix~\ref{app:verifier}, \eqref{eq:middle-recorded-integer}.
Table~\ref{tab:verification-results} gives $\mu_d\ge2051$
for every $3\le d\le41$. Therefore, for every required $j$,
\[
 \sum_{\substack{\ell\ge1,\ q\ge0\\
                  j<\ell^2+\ell+q\le W_d}}
 C_n(q)\left(\frac{\beta_j^2}{(\ell+2)^2+q}\right)^d
 \ge L_d(j)\ge\frac{\mu_d}{1000}
 \ge\frac{2051}{1000}>1.
\]
This proves \eqref{eq:intermrangeveri}. Equation
\eqref{all:eq:far-ratio} now gives
\[
 \sum_{\substack{f\in E_d\\j<\nu(f)\le W_d}}
 \left(\frac{|e+u|}{|f+u|}\right)^{2t}>1
 \mbox{ for }u\in\overline B({\e_1},1),\ 0<t\le d.
\]
Adding the nonnegative terms with $\nu(f)>W_d$ proves
\eqref{eq:finite-replacement-goal} throughout the middle range of \eqref{eq:range}.

\subsubsection{Replacement for the first remaining indices}\label{subsec:near}
We now treat the case $C\le j<10$. Fix such an integer $j$.
For each integer $k\ge1$ satisfying $k^2+k\le j$, define
\[
 q_*:=j-k^2-k.
\]
We need only consider those $k$ for which $C_n(q_*)>0$,
since otherwise no digit with first coordinate $k$ satisfies
$\nu(e)=j$. For fixed $j$ and $k$, we have
\[
 \nu(k,z)=j
 \quad\Longleftrightarrow\quad
 k^2+k+|z|^2=j
 \quad\Longleftrightarrow\quad
 |z|^2=q_*.
\]
Thus the digits $e=(k,z)$ with $\nu(e)=j$ form precisely
the shell $\mathcal S_{k,q_*}$.

For these fixed $j$ and $k$,  for every $z\in\mathbb Z^{d-1}$ satisfying $|z|^2=q_*$,
and every $u=(v,u')\in\overline B({\e_1},1)$, we have 
\[
 |z+u'|\ge\max\{|z|-|u'|,0\}
 \ge\max\{\sqrt{q_*}-\sqrt{2v-v^2},0\}.
\]
This follows because by \eqref{all:eq:u-domain}, $0\le v\le2$ and
$|u'|^2\le2v-v^2$.
Consequently,
\begin{equation}\label{all:eq:near-target}
\begin{aligned}
 |e+u|^2
 &=(k+v)^2+|z+u'|^2\\
 &\ge (k+v)^2+
 \max\{\sqrt{q_*}-\sqrt{2v-v^2},0\}^2
 =:b_{j,k}(v).
\end{aligned}
\end{equation}
For fixed $j$ and $k$, this lower bound is independent of $z$
and is positive, since $b_{j,k}(v)\ge k^2\ge1$.

Here we use the finite set of digits $f$ satisfying
$j<\nu(f)\le256$. For every nonempty shell $\mathcal S_{\ell,q}$
with $\ell\ge1$, $q\ge0$, and $j<\ell^2+\ell+q\le256$, we have
\begin{equation}
\label{eq:pre256}
 |e+u|^{2t}
 \sum_{|w|^2=q}|(\ell,w)+u|^{-2t}
\overset{\eqref{all:eq:jensen} \wedge \eqref{all:eq:near-target}}{\ge} C_n(q)
 \left(\frac{b_{j,k}(v)}{\ell^2+q+2(\ell+1)v}\right)^t.
\end{equation}
Therefore, for the fixed $j$ and $k$, the following inequalities hold
for every digit $e=(k,z)$ with $|z|^2=q_*$, every
$u=(v,u')\in\overline B({\e_1},1)$, and every $0<t\le d$:
\begin{equation}\label{all:eq:near-ratio}
\begin{aligned}
 \sum_{\substack{f\in E_d\\j<\nu(f)\le256}}
 \left(\frac{|e+u|}{|f+u|}\right)^{2t}&=
 |e+u|^{2t}
 \sum_{\substack{\ell\ge1,\ q\ge0\\
                  j<\ell^2+\ell+q\le256}}
 \sum_{|w|^2=q}|(\ell,w)+u|^{-2t}\\
 &\overset{\eqref{eq:pre256}}{\ge}
 \sum_{\substack{\ell\ge1,\ q\ge0\\
                  j<\ell^2+\ell+q\le256}}
 C_n(q)
 \left(\frac{b_{j,k}(v)}{\ell^2+q+2(\ell+1)v}\right)^t\\
 &\ge
 \sum_{\substack{\ell\ge1,\ q\ge0\\
                  j<\ell^2+\ell+q\le256}}
 C_n(q)\min\left\{
 1,\frac{b_{j,k}(v)}{\ell^2+q+2(\ell+1)v}
 \right\}^{d}
 =:F_{d,j,k}(v).
\end{aligned}
\end{equation}
Note that as in the middle range, the dependence on the exponent
$t$ has been removed.

For every required $d,j,k$, the exact interval checks in
Appendix~\ref{app:verifier} establish
\begin{equation}\label{eq:near-verified-bound}
 F_{d,j,k}(v)>\frac{1001}{1000}>1
 \mbox{ for }0\le v\le2.
\end{equation}
The program constructs a finite cover of $[0,2]$ by rational
intervals and verifies a rational lower bound greater than
$1001/1000$ throughout each interval. The appendix specifies
these bounds and the subdivision procedure.
Every integer $C\le j<10$ and every possible $k$ is checked;
only negative $q_*$ or empty shells are skipped.
The verification of \eqref{eq:near-verified-bound} for every
$v\in[0,2]$ is needed only for $3\le d\le12$.
Indeed, for $13\le d\le41$, Table~\ref{tab:finite-parameters}
specifies $C\ge10$. Every digit $e\in E_d\setminus A_C$
therefore satisfies $\nu(e)\ge C\ge10$, so there are no digits
in the range $C\le\nu(e)<10$ treated in this subsection.

For every $u\in\overline B({\e_1},1)$, its first coordinate lies in
$[0,2]$. Thus \eqref{all:eq:near-ratio} and
\eqref{eq:near-verified-bound} prove
\eqref{eq:finite-replacement-goal} for all digits with
$C\le\nu(e)<10$ and every $0<t\le d$.
The three ranges now cover every digit outside $A_C$.
Hence \eqref{eq:replacement} holds for every such digit and
every $0<t\le d$.

\subsection{Proof of the full-spectrum theorem}\label{sec:conclusion}
For $3\le d\le41$, choose $C,s,\kappa$ from
Table~\ref{tab:finite-parameters}. Equation~\eqref{all:eq:heads}
gives $h_{A_C}<d/2$. In the preceding subsections we proved
\eqref{eq:finite-replacement-goal} for
$C\le\nu(e)<10$ and
$\max(C,10)\le\nu(e)<R_d^2$.
The remaining range $\nu(e)\ge R_d^2$ is covered by
Proposition~\ref{prop:tail}. Consequently,
\eqref{eq:replacement} holds for every digit outside $A_C$
and every $0<t\le d$.
For $d\ge42$, Subsection~\ref{sec:large} gives $h_{H_d}<d/2$,
and Proposition~\ref{prop:tail} proves
\eqref{eq:replacement} for every digit outside $H_d$
and every $0<t\le d$.

Thus, for every integer $d\ge3$, there is a finite nonempty
initial alphabet $H$ with $h_H<d/2$ such that
\eqref{eq:replacement} holds at every digit outside $H$
for all $0<t\le d$.
For each $t\in(d/2,h_d)$, we have $h_H<t<h_d\le d$, so
Proposition~\ref{prop:greedy} gives an alphabet
$H\subseteq F_t\subseteq E_d$ with $h_{F_t}=t$.
The inclusion \eqref{eq:lower-spectrum} supplies the lower part of
the spectrum, and $E_d$ attains $h_d$.
This proves Theorem~\ref{thm:main}.

For $3\le d\le41$, the program in Appendix~\ref{app:verifier}
verifies the initial-alphabet bound \eqref{all:eq:heads}
and the replacement estimates for $C\le\nu(e)<R_d^2$.

\clearpage
\appendix
\section{Complete exact verification}\label{app:verifier}
The program below implements the finite checks in
Subsection~\ref{sec:finite}. It requires Python 3.8 or later and
uses only integers, \texttt{fractions.Fraction}, and integer
square roots computed by \texttt{math.isqrt}.
Run it without \texttt{-O}, since its assertions perform the
checks; the program rejects optimized execution.

The program first computes the counts $C_n(q)$ from their
recurrence in Subsection~\ref{subsec:lattice-counts}.
It keeps indices up to
\[
 4R_{41}^2=32400,
\]
which includes every squared norm needed in the finite checks.
The recurrence uses only smaller or equal indices, so this
truncation preserves all required counts. A single array is
extended from $C_0$ through $C_{40}$.

For each $3\le d\le41$, the program checks the initial-alphabet
bound, the middle range of replacement indices, and any remaining
indices below $10$. Subsection~\ref{sec:large} covers all $d\ge42$
analytically.

\smallskip
\noindent\textbf{Recorded results.}
Table~\ref{tab:verification-results} records the exact results
reproduced by the program below. For the initial-alphabet check,
$N_{\rm accepted}$ and $N_{\rm excluded}$ count the accepted
and excluded rectangles, respectively, and
\[
 G_d:=\left\lfloor10^{12}
       \min_{K\ {\rm accepted}}\operatorname{gap}(K)\right\rfloor.
\]
Thus $G_d/10^{12}$ is a lower bound for the smallest verified
gap. The last column gives $\mu_d$, defined in
\eqref{eq:middle-recorded-integer}, which yields the
middle-range bound \eqref{eq:far-certificate}.
The conditions $G_d>0$ and $\mu_d>1000$ hold in every listed
dimension and certify the initial-alphabet and middle-range
checks, respectively.

\begin{table}[p]
\centering
\small
\caption{Exact results for the initial-alphabet and middle-range checks.}
\label{tab:verification-results}
\begin{tabular}{r r r r r}
\hline
\(d\)&\(N_{\rm accepted}\)&\(N_{\rm excluded}\)&\(G_d\)&\(\mu_d\)\\
\hline
3&501&33&40977&3331\\
4&34&4&653056573&4474\\
5&8&0&790059689&5285\\
6&5&0&12580625631&5617\\
7&130&10&24160760&5638\\
8&16&1&146894440&5422\\
9&7&0&1180436238&4963\\
10&24&2&1633664271&4298\\
11&9&0&4427049830&3524\\
12&5&0&1168345212&2748\\
13&123&17&254144239&2051\\
14&57&8&343712809&19721\\
15&12&2&1867277753&16684\\
16&8&1&4729344544&48828\\
17&5&0&15834738167&42080\\
18&3&0&3283632644&35167\\
19&3&0&8078201081&115238\\
20&3&0&12209827898&98481\\
21&2&0&9492232385&82014\\
22&2&0&12549146214&66646\\
23&2&0&11032009859&252634\\
24&2&0&9672777943&210721\\
25&2&0&6189122870&22156817045462409\\
26&2&0&5979838080&50990080037259625\\
27&2&0&5387673285&115201993720050593\\
28&2&0&4681663243&255683927392404256\\
29&2&0&3988025762&557797205773951122\\
30&2&0&3359325494&1196803331923860371\\
31&2&0&2811874988&2526791311229176594\\
32&2&0&2345269241&5252020363252884892\\
33&2&0&1952215474&10752029108711938372\\
34&2&0&1623263168&21689362702250060951\\
35&2&0&1348941213&43129190710029601860\\
36&2&0&1120622934&84572893441795204388\\
37&2&0&930793402&163600779238554350975\\
38&2&0&773052791&312309190743089893933\\
39&2&0&642015380&588535511728343266982\\
40&2&0&533177367&1095179500061506771105\\
41&2&0&442785004&2013040006476878852766\\
\hline
\end{tabular}
\end{table}

The output also reports the number of middle-range indices
checked, the target and interval counts and minimum scaled
lower bound for the first remaining indices, and maximum
subdivision depths. For the rectangle and interval checks,
a failed bound triggers subdivision; reaching a preset depth
limit raises an error. Successful completion leaves no
unresolved rectangles or intervals.

\smallskip
\noindent\textbf{Exact arithmetic for the middle range.}
The mathematical reduction uses the rational number $L_d(j)$
in \eqref{eq:middle-rational-bound}. For the computation, put
\[
 D_{\ell,q}:=(\ell+2)^2+q.
\]
The program uses the common denominator scale $T=10^{220}$
and forms
\begin{equation}\label{eq:middle-rounded-bound}
 \widehat L_d(j):=
 \frac{\underline\beta_j^{\,2d}}{T}
 \sum_{(\ell,q)\in\mathcal J_{d,j}}
 \left\lfloor\frac{T C_n(q)}{D_{\ell,q}^{\,d}}\right\rfloor.
\end{equation}
Here $\underline\beta_j=\sigma_Q^-(j+2)-1$ and $Q=10^6$,
as in the main proof. For every summand,
\[
 0\le
 \frac1T\left\lfloor\frac{T C_n(q)}{D_{\ell,q}^{\,d}}\right\rfloor
 \le\frac{C_n(q)}{D_{\ell,q}^{\,d}},
\]
so $0\le\widehat L_d(j)\le L_d(j)$.
The scale $T$ is a computational choice that limits the loss
from this rounding; the geometric estimates do not depend on it.

The integer $\mu_d$ in Table~\ref{tab:verification-results}
is defined by
\begin{equation}\label{eq:middle-recorded-integer}
 \mu_d:=
 \min_{\max(C,10)\le j<R_d^2}
 \left\lfloor1000\widehat L_d(j)\right\rfloor.
\end{equation}
Consequently, for every integer $j$ in that range,
\[
 \frac{\mu_d}{1000}
 \le\frac{\lfloor1000\widehat L_d(j)\rfloor}{1000}
 \le\widehat L_d(j)\le L_d(j),
\]
which proves the meaning of the bound
\eqref{eq:far-certificate}. The program checks
$\widehat L_d(j)>1$ separately for every required $j$.
All these comparisons are exact: the square-root bound has
denominator $Q$, and positive denominators can be cleared
before comparing integers.

The function \texttt{far\_tail} groups the rounded summands
according to $m=\ell^2+\ell+q$ and accumulates their sums
in decreasing order of $m$. This reuses each shell contribution
when checking successive values of $j$ and computes exactly
\eqref{eq:middle-rounded-bound}.

\smallskip
\noindent\textbf{Exact interval bounds for the remaining indices.}
Fix $d,j,k$ as in the argument in \S\ref{subsec:near}.
For a rational interval $I=[v_0,v_1]\subseteq[0,2]$, put
\[
 h_I:=\max_{v\in I}v(2-v),\qquad
 \underline b_{j,k}(I):=(k+v_0)^2+
 \max\{\sigma_Q^-(q_*)-\sigma_M^+(h_I),0\}^2.
\]
The maximum $h_I$ equals $1$ if $1\in I$; otherwise it is the
larger of the two endpoint values. For every $v\in I$,
\[
 \sigma_Q^-(q_*)\le\sqrt{q_*},\qquad
 \sqrt{2v-v^2}\le\sqrt{h_I}\le\sigma_M^+(h_I).
\]
Together with $k+v_0\le k+v$, these inequalities show that
$0<\underline b_{j,k}(I)\le b_{j,k}(v)$.
For this interval computation, put
\[
 \begin{aligned}
 D_{\ell,q}(v)&:=\ell^2+q+2(\ell+1)v,\\
 D_{\ell,q}(I)&:=D_{\ell,q}(v_1).
 \end{aligned}
\]
Since $v\le v_1$, we have
$0<D_{\ell,q}(v)\le D_{\ell,q}(I)$. Therefore the rational number
\[
 F^-_{d,j,k}(I):=
 \sum_{\substack{\ell\ge1,\ q\ge0\\j<\ell^2+\ell+q\le256}}
 C_n(q)\min\left\{
 1,\frac{\underline b_{j,k}(I)}{D_{\ell,q}(I)}
 \right\}^{d}
\]
satisfies
\[
 F^-_{d,j,k}(I)\le F_{d,j,k}(v)
 \qquad\text{for every }v\in I.
\]
Indeed, lowering the numerator and increasing the positive
denominator lowers the ratio; taking its minimum with $1$ and
raising it to the positive integer power $d$ preserve this order.

The program uses $Q=10^6$, $M=10^8$, and the same scale
$T=10^{220}$ as above. For each nonempty shell it adds the integer
\[
 \left\lfloor
 T C_n(q)\min\left\{
 1,\frac{\underline b_{j,k}(I)}{D_{\ell,q}(I)}
 \right\}^{d}
 \right\rfloor
\]
to an accumulated sum denoted by $\operatorname{mass}(I)$.
At every stage, including before all shells have been added,
\[
 0\le\frac{\operatorname{mass}(I)}{T}
 \le F^-_{d,j,k}(I)\le F_{d,j,k}(v)
 \mbox{ for }v\in I.
\]
The program accepts $I$ as soon as
\[
 1000\operatorname{mass}(I)>1001T.
\]
This proves \eqref{eq:near-verified-bound} throughout $I$.
Further summands need not be added, since they are nonnegative.
If all shells have been added without passing the test, the
program bisects $I$ at its midpoint and checks both halves.

For each required $d,j,k$, the initial interval is $[0,2]$.
Every subdivision replaces an interval by two rational intervals
whose union is the original interval. In the reported runs the
procedure terminates successfully, so all final intervals are
accepted and cover $[0,2]$. This proves
\eqref{eq:near-verified-bound} for every $v$, not only at selected
points. The binary-tree count is also checked as a consistency
test. The code raises an error if the subdivision limit is reached.

\begingroup
\fontsize{9}{10.5}\selectfont
\begin{verbatim}
"""Exact certificates for the streamlined full-spectrum proof.

Run with Python 3.8+ without -O. All calculations use integers and
fractions.Fraction. No external packages are required.
Finite dimensions 3,...,41 are checked here. The analytic estimate for
d>=42 and the common pressure/replacement lemmas complete the proof.
"""
if not __debug__:
 raise RuntimeError('Run without -O: certificate assertions are required.')

from fractions import Fraction as F
from math import isqrt

ROOT_SCALE=10**8
Q=10**6
T=10**220
W_NEAR=256
MIN_J_FAR=10
PARAMETERS={
 3:(4,F(37,20),F(49,50)),
 4:(4,F(19,10),F(9,10)),
 5:(4,F(19,10),F(9,10)),
 6:(4,F(19,10),F(9,10)),
 7:(5,F(9,4),F(9,10)),
 8:(5,F(9,4),F(9,10)),
 9:(5,F(9,4),F(9,10)),
 10:(6,F(27,10),F(9,10)),
 11:(6,F(27,10),F(9,10)),
 12:(6,F(27,10),F(9,10)),
}

def sqrt_lo(x,scale=ROOT_SCALE):
 return F(isqrt(scale*scale*x.numerator//x.denominator),scale)
def sqrt_hi(x,scale=ROOT_SCALE):
 J=isqrt(scale*scale*x.numerator//x.denominator)
 if J*J*x.denominator<scale*scale*x.numerator:J+=1
 return F(J,scale)


def certify_head(d,cutoff,s,kappa,counts,exponent=None):
 n=d-1;b=1/s
 ex=d if exponent is None else exponent
 def inv_hi(A):
  if ex%2==0:return A**(-(ex//2))
  return sqrt_lo(A)**(-ex)
 shells=[]
 for k in range(1,isqrt(cutoff)+1):
  for q in range(max(0,cutoff-k*k-k)):
   if counts[q]:shells.append((k,q,counts[q],sqrt_hi(F(q),Q)))
 def bound(cell):
  y0,y1,r0,r1,dep=cell
  dom=F(1,4) if y0<=F(1,2)<=y1 else max(y0*(1-y0),y1*(1-y1))
  if r0*r0>dom:return None
  H=(s/sqrt_hi((s+y1)**2+r1*r1))**ex
  V=F(0)
  for k,q,count,root in shells:
   A=(k+b+y0)**2+q+r0*r0;z=2*root*r1
   if A<=z or (ex%2 and sqrt_lo(A-z)<=0):return F(-1)
   V+=count*(F(n-1,n)*inv_hi(A)+(inv_hi(A-z)+inv_hi(A+z))/(2*n))
  return kappa*H-V
 stack=[(F(0),F(1),F(0),F(1,2),0)]
 accepted=excluded=checked=0;maxdepth=0;minimum=None
 while stack:
  cell=stack.pop();checked+=1
  gap=bound(cell)
  if gap is None:excluded+=1;continue
  if gap>0:
   accepted+=1;maxdepth=max(maxdepth,cell[-1])
   minimum=gap if minimum is None else min(minimum,gap)
   continue
  y0,y1,r0,r1,dep=cell
  if dep>=28:raise RuntimeError(('head failed',d,cell))
  if y1-y0 >= (r1-r0)/2:
   mid=(y0+y1)/2
   stack.extend([(y0,mid,r0,r1,dep+1),(mid,y1,r0,r1,dep+1)])
  else:
   mid=(r0+r1)/2
   stack.extend([(y0,y1,r0,mid,dep+1),(y0,y1,mid,r1,dep+1)])
 assert checked==2*(accepted+excluded)-1
 assert minimum>0
 return accepted,excluded,checked,maxdepth,minimum.numerator*10**12//minimum.denominator


def far_tail(d,cutoff,counts):
 R=2*(d+4);W=4*R*R
 weights=[0]*(W+1)
 for ell in range(1,isqrt(W)+1):
  base=ell*ell+ell
  if base>W:break
  for q in range(W-base+1):
   if counts[q]:weights[base+q]+=T*counts[q]//((ell+2)**2+q)**d
 tails=[0]*(W+1);total=0
 for j in range(W,-1,-1):tails[j]=total;total+=weights[j]
 target=T*Q**(2*d);mu=None
 for j in range(max(cutoff,MIN_J_FAR),R*R):
  J=isqrt(Q*Q*(j+2));lhs=(J-Q)**(2*d)*tails[j]
  assert lhs>target,(d,j)
  scaled=1000*lhs//target
  mu=scaled if mu is None else min(mu,scaled)
 assert mu>1000
 return mu,R*R-max(cutoff,MIN_J_FAR)

def near_tail(d,cutoff,counts,stop=MIN_J_FAR,tau=None):
 tau=F(d) if tau is None else tau
 witnesses=[]
 for ell in range(1,isqrt(W_NEAR)+1):
  base=ell*ell+ell
  for q in range(max(0,W_NEAR-base+1)):
   if counts[q]:witnesses.append((base+q,ell*ell+q,2*(ell+1),counts[q]))
 totalaccepted=totalchecked=0;minscaled=None;cases=0;maxdepth=0
 for j in range(cutoff,stop):
  witness=[(a,b,c) for nu,a,b,c in witnesses if nu>j]
  for k in range(1,isqrt(j)+1):
   qtarget=j-k*k-k
   if qtarget<0 or counts[qtarget]==0:continue
   root=sqrt_lo(F(qtarget),Q)
   cases+=1
   stack=[(F(0),F(2),0)]
   while stack:
    v0,v1,dep=stack.pop();totalchecked+=1
    hmax=F(1) if v0<=1<=v1 else max(v0*(2-v0),v1*(2-v1))
    hroot=sqrt_hi(hmax)
    diff=max(root-hroot,F(0))
    beta=(k+v0)**2+diff*diff
    rn=beta.numerator*v1.denominator
    bd=beta.denominator
    if tau.denominator==1:
     power=tau.numerator
     num=T*rn**power;bdpow=bd**power
    mass=0
    for base,slope,count in witness:
     dd=base*v1.denominator+slope*v1.numerator
     if rn>=bd*dd:mass+=T*count
     elif tau.denominator==1:
      mass+=count*num//(bdpow*dd**power)
     else:
      assert tau.denominator==2
      L=isqrt(ROOT_SCALE**2*rn//(bd*dd))
      mass+=T*count*L**tau.numerator//ROOT_SCALE**tau.numerator
     if 1000*mass>1001*T:break
    if 1000*mass>1001*T:
     totalaccepted+=1;maxdepth=max(maxdepth,dep)
     scaled=1000*mass//T
     minscaled=scaled if minscaled is None else min(minscaled,scaled)
     continue
    if dep>=24:raise RuntimeError(('near tail failed',d,j,k,v0,v1))
    mid=(v0+v1)/2
    stack.extend([(v0,mid,dep+1),(mid,v1,dep+1)])
 assert totalchecked==2*totalaccepted-cases
 assert minscaled is None or minscaled>=1001
 return cases,totalaccepted,totalchecked,maxdepth,minscaled



# One procedure now covers every finite dimension 3,...,41.
PARAMETERS[13]=(10,F(17,4),F(9,10))
PARAMETERS[14]=(12,F(5),F(9,10))
CUTOFF_15_24=[12,13,13,13,14,14,14,14,15,15]
for d in range(15,25):
 PARAMETERS[d]=(CUTOFF_15_24[d-15],F(5),F(9,10))
for d in range(25,42):
 PARAMETERS[d]=(50,F(5),F(9,10))

MAX_D=41
MAX_R=2*(MAX_D+4)
MAX_INDEX=4*MAX_R*MAX_R
counts=[0]*(MAX_INDEX+1);counts[0]=1
for n in range(1,MAX_D):
 new=counts.copy()
 for j in range(1,isqrt(MAX_INDEX)+1):
  jj=j*j
  for q in range(jj,MAX_INDEX+1):new[q]+=2*counts[q-jj]
 counts=new
 d=n+1
 if d<3:continue
 cutoff,s,kappa=PARAMETERS[d]
 print('HEAD',d,cutoff,s,kappa,certify_head(d,cutoff,s,kappa,counts),flush=True)
 print('FAR',d,far_tail(d,cutoff,counts),flush=True)
 print('NEAR',d,near_tail(d,cutoff,counts),flush=True)
print('ALL FINITE DIMENSIONS 3 THROUGH 41 CERTIFIED EXACTLY.',flush=True)
\end{verbatim}
\endgroup
\label{app:end}

\end{document}